\documentclass{article}

\usepackage{amsmath}
\usepackage{graphicx}
\usepackage{xcolor}
\usepackage{tikz}
\usetikzlibrary{arrows.meta}
\usepackage{amssymb}
\usepackage{amsthm}
\usepackage{enumerate}
\usepackage{geometry}
\usepackage{setspace}
\usepackage{authblk}
\usepackage{mathtools,mathrsfs}
\usepackage{needspace}
\usepackage{hyperref}
\usepackage{bookmark}

\allowdisplaybreaks[4]

\numberwithin{equation}{section}
\numberwithin{figure}{section}

\hypersetup{
  hidelinks,
  pdftitle={Steady Prandtl Boundary Layers with Strong Injection},
  pdfauthor={Chen Gao, Chuankai Zhao}
}

\newtheorem{theorem}{Theorem}[section]
\newtheorem{lemma}[theorem]{Lemma}

\newtheorem{proposition}[theorem]{Proposition}
\newtheorem{corollary}[theorem]{Corollary}
\newtheorem{remark}[theorem]{Remark}

\begin{document}

\rmfamily

\title{Steady Prandtl Boundary Layers with Strong Injection}

\author[1]{Chen Gao\thanks{Email: \href{mailto:gaochen@amss.ac.cn}{\texttt{gaochen@amss.ac.cn}}}}
\author[2]{Chuankai Zhao\thanks{Corresponding Author. Email: \href{mailto:chuankaizhao@amss.ac.cn}{\texttt{chuankaizhao@amss.ac.cn}}}}
% \author[1]{Chen Gao\thanks{Corresponding Author. Email: gaochen@amss.ac.cn}}
% \author[2]{Chuankai Zhao\thanks{Email: chuankaizhao@amss.ac.cn}}

\affil[1]{\small School of Mathematical Sciences, University of Science and Technology of China, Hefei 230026, China}
\affil[2]{\small School of Mathematics, Statistics and Mechanics, Beijing University of Technology, Beijing 100124, China}

\date{}

\maketitle

\begin{abstract}
Schlichting and Gersten predicted that strong injection gives rise
to a thin mixing layer along the streamline separating the injected
fluid from the outer flow. We study this phenomenon for the
two-dimensional steady Prandtl equations near a nondegenerate
stagnation point under a favorable pressure gradient. For a wall
injection velocity \(\varepsilon^{-1}v_0(x)\), the dividing streamline
lies at a distance of order \(\varepsilon^{-1}\) from the wall.
To leading order, its height depends on the entire upstream injection
profile, whereas the mixing layer has a characteristic width of order
one determined by the outer velocity alone. In the compressed normal
coordinate, the limiting tangential velocity is continuously
differentiable across the streamline. Its second normal derivative
has a jump whose magnitude depends on \(v_0\) only through \(v_0(0)\).
We show that a Gaussian tail describes the viscous transition between
the two one-sided values. Using weighted energy estimates, we justify
the matched asymptotic expansion of the tangential velocity and its
first two normal derivatives uniformly from the wall to infinity.
This answers the question of Oleinik and Samokhin for this class of
flows.


\end{abstract}

\section{Introduction}
\label{sec:introduction}

Suction and blowing through a porous wall are two classical means
of controlling a boundary layer. Suction can delay separation, while
blowing can reduce the wall shear stress and is used in transpiration
cooling \cite[Chapter~11]{Schlichting}. The stronger the blowing, the thicker the
layer of injected fluid along the wall.

In this paper, we study the flow near a stagnation point when the
injection velocity tends to infinity. For fixed \(X>0\), we consider
the two-dimensional steady Prandtl equations
\begin{equation}\label{P1}
\begin{gathered}
 u^\varepsilon u^\varepsilon_x+v^\varepsilon u^\varepsilon_y-u^\varepsilon_{yy}
 =U(x)U_x(x),\\
 u^\varepsilon_x+v^\varepsilon_y=0,
\end{gathered}
\qquad 0<x\le X,\quad y>0,
\end{equation}
with the boundary conditions
\begin{equation}\label{BC1}
\begin{gathered}
 u^\varepsilon(x,0)=0,\qquad
 u^\varepsilon(0,y)=0,\qquad
 v^\varepsilon(x,0)=\varepsilon^{-1}v_0(x),\\
 u^\varepsilon(x,y)\to U(x)
 \qquad (y\to\infty).
\end{gathered}
\end{equation}
Here \(u^\varepsilon\) and \(v^\varepsilon\) are the tangential and
normal velocities, respectively, and \(U\) is the outer velocity.
We assume that \(U(0)=0\), \(U_x>0\) and \(v_0>0\), and keep \(U\)
and \(v_0\) fixed as \(\varepsilon\to 0\).

At an impermeable wall, a viscous boundary layer brings the tangential
velocity to zero. Under strong injection, the inviscid
flow in the injected region is rotational and its tangential
velocity vanishes at the wall. The favorable pressure gradient turns
the injected fluid downstream. Schlichting and Gersten
\cite[Section~11.2.3, Fig.~11.6]{Schlichting} predicted a thin mixing
layer along the streamline separating this fluid from the outer flow.

For a linear outer velocity and constant \(v_0\), Schlichting and Gersten
\cite[Section~5.1.3]{Schlichting} described the jump in the second
normal derivative of the limiting tangential velocity and its smoothing
by viscosity. They also observed \cite[Section~11.2.3]{Schlichting},
citing Gersten and Gross \cite{GerstenGross1974}, that the equation for
the free shear layer is independent of the injection velocity.
How then does a change in \(v_0\) away from the stagnation point
affect the mixing layer downstream?

For strong injection, Filimonov \cite{Filimonov1967} derived an
asymptotic formula for the wall shear stress and later studied the
position of the dividing streamline in a binary mixture
\cite{Filimonov1972}. Oleinik and Samokhin
\cite[p.~499]{OleinikSamokhin} pointed out that the formal expansions
for strong injection had yet to be justified. In Open Problem~8
\cite[p.~501]{OleinikSamokhin} they asked for an asymptotic expansion
of the solution of \eqref{P1}--\eqref{BC1} as \(\varepsilon\to 0\).

In the classical flat-plate problem the incoming tangential velocity
is positive for \(y>0\). Oleinik \cite[Section~3]{Oleinik1968}
proved local existence and uniqueness for suitable monotone data and,
for an impermeable plate under a nonpositive pressure gradient, global
existence in \(x\) \cite[Section~2.1]{OleinikSamokhin}. Wang and
Zhang \cite{WangZhang} proved smoothness up to the wall for \(x>0\)
under a smooth favorable pressure gradient.

For other geometries, Fei, Gao, Lin and Tao \cite{FeiGaoLinTao}
constructed periodic Prandtl boundary layers on a disk for small
perturbations of a constant tangential boundary velocity. Gao and
Xin \cite{GaoXin} obtained a global solution in an infinitely long
convergent channel and determined its behavior at both ends. For a
wedge with \(U(x)\sim ax^m\), \(m>0\), Gao, Zhang and Zhao
\cite{GaoZhangZhao} proved local existence and uniqueness for a class
of normal velocities vanishing at the vertex.

In \eqref{BC1} the tangential velocity vanishes at \(x=0\), while
the injection velocity is large even there. For symmetric
boundary layers near a stagnation point, Oleinik and Samokhin
\cite[Theorems~3.2.9--3.2.11]{OleinikSamokhin} proved local existence
and uniqueness in a monotone class and obtained an expansion as
\(x\to 0\) for fixed injection velocity. The interval of existence
depends on the data. Here we seek estimates uniform as
\(\varepsilon\to 0\) on a fixed interval \([0,X]\).

For fixed \(U\), two injection profiles with the same \(v_0(0)\)
can give dividing streamlines a distance of order \(\varepsilon^{-1}\)
apart at a fixed \(x>0\). Measured from the respective streamlines,
the leading profiles of \(\varepsilon^{-2}u^\varepsilon_{yy}\) coincide.
We derive this Gaussian transition and justify the expansion through
two normal derivatives in the original coordinates.

Throughout the paper we assume that, for some \(\kappa_0,\nu_0>0\),
\begin{equation*}\tag{A}\label{ass:main}
 U,v_0\in C^{18}([0,X]),\qquad U(0)=0,\qquad
 U_x(x)\ge\kappa_0,\quad v_0(x)\ge\nu_0
 \quad (0\le x\le X).
\end{equation*}
We write \(U(x)=xV(x)\), with \(V(0)=U_x(0)=a\), and set
\(b=v_0(0)\).

\subsection{The compressed flow and the dividing streamline}

Conservation of mass determines the flux below the dividing streamline
of height \(y_*^\varepsilon(x)\),
\[
 \int_0^{y_*^\varepsilon(x)}u^\varepsilon(x,y)\,\mathrm dy
 =\varepsilon^{-1}\int_0^x v_0(s)\,\mathrm ds
 \qquad (x>0).
\]
Following Schlichting and Gersten \cite[Section~11.2.3]{Schlichting}, we set
\begin{equation}\label{eq:compressed}
 \tilde x=x,\qquad
 \tilde y=\varepsilon y,\qquad
 \tilde u^\varepsilon(\tilde x,\tilde y)=u^\varepsilon(x,y),\qquad
 \tilde v^\varepsilon(\tilde x,\tilde y)=\varepsilon v^\varepsilon(x,y).
\end{equation}
The injection velocity is now \(v_0(\tilde x)\), and \eqref{P1} becomes
\begin{equation}\label{eq:compressed-system}
\begin{cases}
 \tilde u^\varepsilon\tilde u^\varepsilon_{\tilde x}
 +\tilde v^\varepsilon\tilde u^\varepsilon_{\tilde y}
 -\varepsilon^2\tilde u^\varepsilon_{\tilde y\tilde y}
 =U(\tilde x)U_x(\tilde x),\\
 \tilde u^\varepsilon_{\tilde x}
 +\tilde v^\varepsilon_{\tilde y}=0.
\end{cases}
\end{equation}

\Needspace{6\baselineskip}
Let \((\tilde u^0,\tilde v^0)\) denote the formal inviscid limit in
\eqref{eq:compressed-system}. We use the superscripts \(-\) and \(+\)
below and above the dividing streamline, respectively.
Along a streamline issuing from \(x=\alpha\) on the wall,
\((\tilde u^{0,-})^2-U^2\) is constant. At fixed \(x\), conservation
of mass gives \(-\tilde u^{0,-}\partial_\alpha\tilde y=v_0(\alpha)\).
Thus for \(x>\alpha\),
\begin{equation}\label{eq:Y-alpha}
 \tilde u^{0,-}(x,\tilde y)=\sqrt{U^2(x)-U^2(\alpha)},\qquad
 \tilde y=\int_\alpha^x
 \frac{v_0(s)}{\sqrt{U^2(x)-U^2(s)}}\,\mathrm ds .
\end{equation}
Letting \(\alpha\to0\) and using \(s=xt\) to evaluate the limit as \(x\to0\), we get
\begin{equation}\label{eq:ystar-inviscid-intro}
 \tilde y_*^0(x)=\int_0^x
 \frac{v_0(s)}{\sqrt{U^2(x)-U^2(s)}}\,\mathrm ds
 \quad (x>0),\qquad
 \tilde y_*^0(0)=\frac{\pi b}{2a}.
\end{equation}
Above the dividing streamline, \(\tilde u^{0,+}=U(x)\). Below it,
expanding \eqref{eq:Y-alpha} at \(\alpha=0\) for fixed \(x>0\) gives
\[
 U(x)-\tilde u^{0,-}(x,\tilde y)
 =\frac{a^2U(x)}{2b^2}(\tilde y_*^0(x)-\tilde y)^2
 +O_x\bigl((\tilde y_*^0(x)-\tilde y)^3\bigr).
\]
Hence the jump depends on \(v_0\) only through \(b=v_0(0)\). At \(\tilde y=\tilde y_*^0(x)\),
\begin{equation}\label{eq:physical-interface-intro}
\begin{gathered}
 \tilde u^{0,-}=\tilde u^{0,+}=U(x),\qquad
 \partial_{\tilde y}\tilde u^{0,-}
 =\partial_{\tilde y}\tilde u^{0,+}=0,\\
 \partial_{\tilde y\tilde y}\tilde u^{0,-}
 =-\frac{a^2}{b^2}U(x),\qquad
 \partial_{\tilde y\tilde y}\tilde u^{0,+}=0.
\end{gathered}
\end{equation}

Thus the second normal derivative cannot converge uniformly across the streamline for \(x>0\).

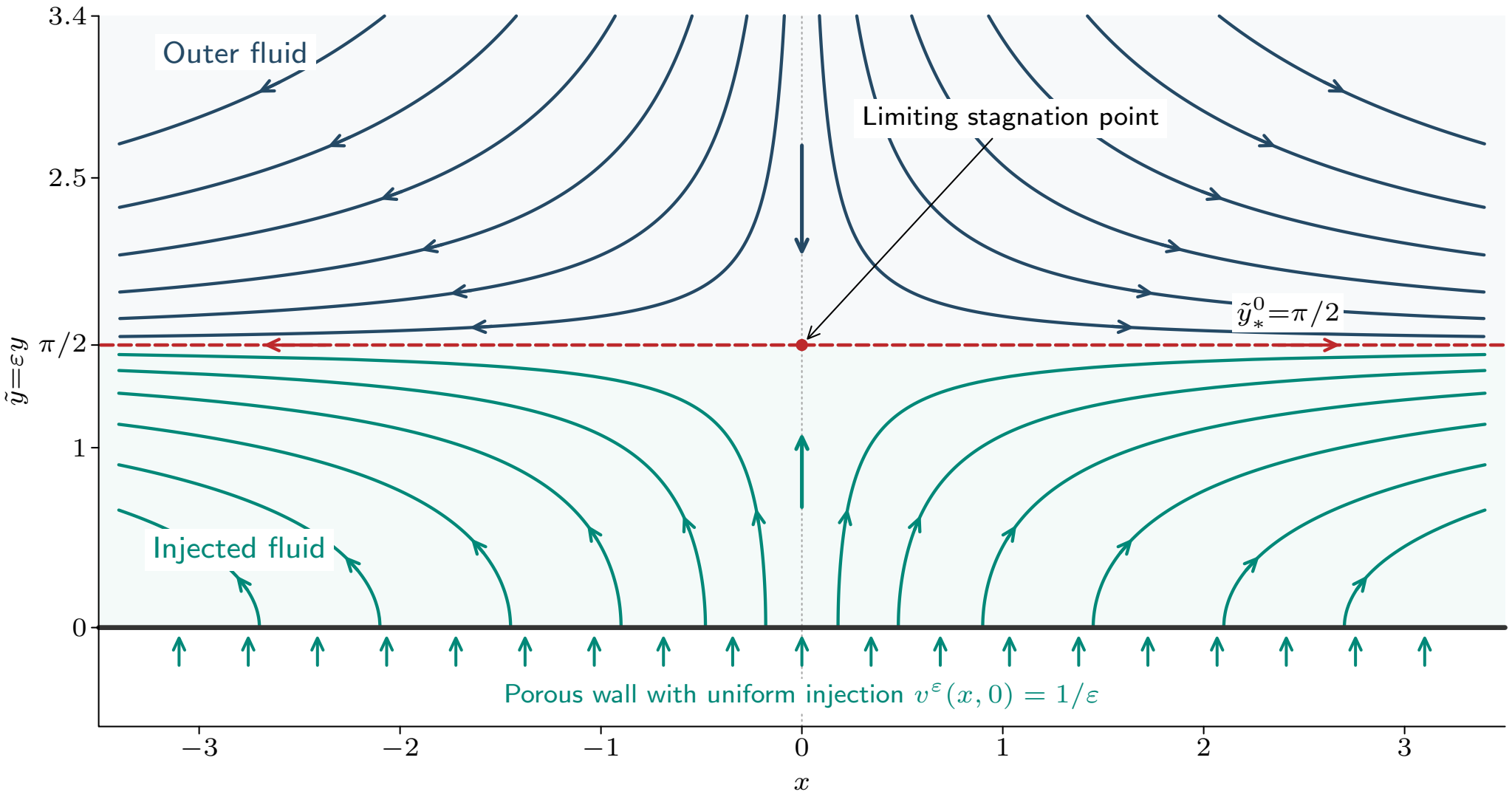
\begin{figure}[!htbp]
\centering
% Streamlines of the explicit inviscid solution above.
\definecolor{outerflow}{RGB}{36,73,101}
\definecolor{injectedflow}{RGB}{0,136,120}
\definecolor{dividingline}{RGB}{189,41,44}
\resizebox{.85\linewidth}{!}{%
\begin{tikzpicture}[
  x=1.87cm,y=1.674cm,line cap=round,line join=round,
  every node/.style={font=\scriptsize,inner sep=1pt},
  streamline/.style={line width=.84pt},
  flowarrow/.style={-{Straight Barb[length=3.2pt,width=3pt,round]}},
  flowlabel/.style={fill=white,inner sep=2pt,font=\sffamily\footnotesize}
]
  \pgfmathsetmacro{\ydiv}{pi/2}
  \path[use as bounding box] (-3.99,-1.02) rectangle (3.57,3.53);
  \fill[injectedflow!4.5] (-3.5,0) rectangle (3.5,\ydiv);
  \fill[outerflow!3.5] (-3.5,\ydiv) rectangle (3.5,3.4);
  \draw[black!35,densely dotted] (0,-.55) -- (0,3.4);

  % Reflect the streamlines on the right across x=0.
  \foreach \side in {-1,1}{
    \begin{scope}[xscale=\side]
      % Injected fluid: x cos(tilde y) = a, with a the point of injection.
      \foreach \foot in {.18,.48,.90,1.45,2.10,2.70}{
        \pgfmathsetmacro{\endangle}{acos(\foot/3.4)}
        \draw[injectedflow,streamline]
          plot[domain=0:\endangle,samples=70,variable=\ang,smooth]
          ({\foot/cos(\ang)},{rad(\ang)});
        \pgfmathsetmacro{\tipangle}{.43*\endangle}
        \draw[injectedflow,streamline,flowarrow]
          ({\foot/cos(\tipangle-4)},{rad(\tipangle-4)})
          -- ({\foot/cos(\tipangle)},{rad(\tipangle)});
      }
      % Outer fluid: x (tilde y - pi/2) = c.
      \foreach \flux in {.16,.50,1,1.70,2.60,3.80}{
        \pgfmathsetmacro{\xstart}{\flux/(3.4-\ydiv)}
        \draw[outerflow,streamline]
          plot[domain=0:1,samples=70,variable=\t,smooth]
          ({\xstart+(3.4-\xstart)*\t*\t},
           {\ydiv+\flux/(\xstart+(3.4-\xstart)*\t*\t)});
        \pgfmathsetmacro{\xtip}{\xstart+.47*(3.4-\xstart)}
        \draw[outerflow,streamline,flowarrow]
          ({\xtip-.10},{\ydiv+\flux/(\xtip-.10)})
          -- (\xtip,{\ydiv+\flux/\xtip});
      }
      \draw[dividingline,line width=.90pt,dash pattern=on 3.3pt off 1.5pt]
        (0,\ydiv) -- (3.5,\ydiv);
      \draw[dividingline,streamline,flowarrow] (2.37,\ydiv) -- (2.67,\ydiv);
    \end{scope}
  }
  % Symmetry axis and porous wall.
  \draw[injectedflow,line width=1pt,flowarrow] (0,.67) -- (0,1.07);
  \draw[outerflow,line width=1pt,flowarrow] (0,2.68) -- (0,2.08);
  \draw[black!80,line width=1.3pt] (-3.5,0) -- (3.5,0);
  \foreach \k in {-9,...,9}
    \draw[injectedflow,line width=.78pt,flowarrow]
      ({3.1*\k/9},-.21) -- ({3.1*\k/9},-.05);
  \node[text=injectedflow,font=\sffamily\scriptsize,fill=white] at (0,-.38)
    {Porous wall with uniform injection \(v^\varepsilon(x,0)=1/\varepsilon\)};

  % Axes and labels in the compressed coordinates.
  \draw (-3.5,3.4) -- (-3.5,-.55) -- (3.5,-.55);
  \foreach \k in {-3,...,3}
    \draw (\k,-.55) -- ++(0,-.04) node[below] {\(\k\)};
  \foreach \ytick/\valueLabel in {0/0,1/1,\ydiv/{\pi/2},2.5/2.5,3.4/3.4}
    \draw (-3.5,\ytick) -- ++(-.035,0) node[left] {\(\valueLabel\)};
  \node at (0,-.87) {\(x\)};
  \node[rotate=90] at (-3.91,1.425) {\(\tilde y{=}\varepsilon y\)};
  \node[flowlabel,text=outerflow] at (-2.82,3.20) {Outer fluid};
  \node[flowlabel,text=injectedflow] at (-2.80,.43) {Injected fluid};
  \node[fill=white,text=black] at (2.42,1.75) {\(\tilde y_*^0{=}\pi/2\)};
  \node[fill=white,font=\sffamily\scriptsize,inner sep=2pt] (stagnation)
    at (1.04,2.83) {Limiting stagnation point};
  \draw[flowarrow,shorten >=2pt] (stagnation) -- (0,\ydiv);
  \fill[dividingline] (0,\ydiv) circle[radius=1.6pt];
\end{tikzpicture}%
}
\caption{Symmetric inviscid flow for \(U=x\), \(v_0=1\). The dashed line is \(\tilde y=\pi/2\).}
\label{fig:inviscid-streamlines}
\end{figure}

For \(U(x)=x\) and \(v_0=1\), we have
\(\tilde y=\arccos(\alpha/x)\) below the dividing streamline and
\[
 (\tilde u^0,\tilde v^0)=
 \begin{cases}
 (x\sin\tilde y,\cos\tilde y),&0\le\tilde y\le\pi/2,\\
 (x,\pi/2-\tilde y),&\tilde y\ge\pi/2 .
 \end{cases}
\]
Here \(\partial_{\tilde y\tilde y}\tilde u^0\) jumps from \(-x\) to \(0\) at \(\tilde y=\pi/2\)
(see Figure~\ref{fig:inviscid-streamlines}).

\Needspace{12\baselineskip}
\subsection{The second-order approximation in von Mises coordinates}

The height of the dividing streamline is unknown, but the flux
below it is fixed by the wall data. We use the flux as a normal coordinate.
Since \(U\) vanishes linearly at the stagnation point, we normalize
the flux and the tangential velocity by \(\tilde x\). For \(\tilde x>0\), set
\begin{equation}\label{eq:vm}
 \xi=\tilde x,\qquad
 \psi=
 \int_0^{\tilde y}
 \frac{\tilde u^\varepsilon(\xi,s)}{\xi}\,\mathrm ds,
 \qquad
 \omega^\varepsilon(\xi,\psi)
 =
 \left(
 \frac{\tilde u^\varepsilon(\xi,\tilde y)}{\xi}
 \right)^2.
\end{equation}
For \(\tilde u^\varepsilon>0\) in the interior, the continuity equation
and the boundary condition at the wall give
\begin{equation}\label{eq:psi-y}
 \psi_{\tilde y}=\sqrt{\omega^\varepsilon},\qquad
 \xi\partial_\xi\psi=v_0-\tilde v^\varepsilon-\psi
 \quad\text{at fixed }\tilde y .
\end{equation}
Thus \eqref{eq:compressed-system} becomes
\begin{equation}\label{eq:omega}
 \xi(\omega^\varepsilon)_\xi
 +(v_0(\xi)-\psi)(\omega^\varepsilon)_\psi
 -\varepsilon^2\sqrt{\omega^\varepsilon}\,(\omega^\varepsilon)_{\psi\psi}
 +2\omega^\varepsilon
 -\frac{2U(\xi)U_x(\xi)}{\xi}=0
\end{equation}
in \(\Omega_X=\{(\xi,\psi):0<\xi<X,\ \psi>0\}\).
Equation \eqref{eq:omega} at \(\xi=0\) determines the trace
\(\bar\omega^\varepsilon\). The boundary conditions are
\begin{equation}\label{eq:omega-bc}
 \omega^\varepsilon(\xi,0)=0,\qquad
 \omega^\varepsilon(\xi,\psi)\to V^2(\xi)\quad(\psi\to\infty),
 \qquad
 \omega^\varepsilon(0,\psi)=\bar{\omega}^\varepsilon(\psi).
\end{equation}
By conservation of mass, the dividing streamline lies at
\begin{equation}\label{eq:psistar}
 \psi^{\ast}(\xi)=\frac1\xi\int_0^\xi v_0(s)\,\mathrm ds
 \quad(\xi>0),
 \qquad
 \psi^{\ast}(0)=b.
\end{equation}
For \(0\le\psi\le\psi^\ast(\xi)\), let \(\xi^\ast=\xi^\ast(\xi,\psi)\)
be the point of injection \(\alpha\) in \eqref{eq:Y-alpha}. Then
\begin{equation}\label{eq:xistar}
 \int_0^{\xi^\ast}v_0(s)\,\mathrm ds
 =\xi\bigl(\psi^\ast(\xi)-\psi\bigr).
\end{equation}
The subscripts \(n\) and \(p\) denote outer and inner profiles,
respectively. By \eqref{eq:Y-alpha}, the leading outer profile is
\begin{equation}\label{eq:wnminus}
 \omega_n^0(\xi,\psi)=
 \begin{cases}
 \displaystyle V^2(\xi)-\frac{U^2(\xi^\ast)}{\xi^2},
      &0\le\psi\le\psi^\ast(\xi),\\[4pt]
 V^2(\xi),&\psi>\psi^\ast(\xi).
 \end{cases}
\end{equation}
At \(\xi=0\) the continuous extension is
\(\omega_n^0(0,\psi)=a^2-a^2\bigl(\max\{b-\psi,0\}\bigr)^2/b^2\).
The lower and upper branches \(\omega_n^{0,-}\) and \(\omega_n^{0,+}\)
agree to first order at \(\psi=\psi^\ast(\xi)\), while
\begin{equation}\label{eq:intro-Bpm}
 \partial_{\psi\psi}\omega_n^{0,+}
 (\xi,\psi^{\ast}(\xi))=0,
 \qquad
 \partial_{\psi\psi}\omega_n^{0,-}
 (\xi,\psi^{\ast}(\xi))
 =
 -\frac{2a^2}{b^2}.
\end{equation}

Away from this streamline, the coefficient of \(\varepsilon^2\) in the
outer expansion satisfies
\[
 \xi\partial_\xi\omega_n^2+(v_0-\psi)\partial_\psi\omega_n^2
 +2\omega_n^2
 =\sqrt{\omega_n^0}\,\partial_{\psi\psi}\omega_n^0.
\]
Above the streamline, \(\omega_n^{2,+}=0\).
Below it, \eqref{eq:xistar}--\eqref{eq:wnminus} give
\(\partial_{\psi\psi}\omega_n^{0,-}
=-2(UU_x/v_0)'(\xi^\ast)/v_0(\xi^\ast)\), which is constant
along the characteristic issuing from \(\xi^\ast\).
Integration with zero wall data gives
\begin{equation}\label{eq:order-two-outer-explicit-intro}
 \omega_n^{2,-}(\xi,\psi)
 =\frac{\partial_{\psi\psi}\omega_n^{0,-}(\xi,\psi)}{\xi^2}
 \int_{\xi^\ast}^{\xi}\sqrt{U^2(\rho)-U^2(\xi^\ast)}\,\mathrm d\rho .
\end{equation}
At \(\xi=0\) we take the continuous limit after setting \(\rho=\xi r\).

To resolve the transition, set \(\eta=(\psi-\psi^\ast(\xi))/\varepsilon\).
Since \(\xi(\psi^\ast)'=v_0-\psi^\ast\), the transport operator becomes
\(\xi\partial_\xi-\eta\partial_\eta\), with \(\partial_\xi\) taken at
fixed \(\eta\), and \(\varepsilon^2\partial_{\psi\psi}=\partial_{\eta\eta}\).
By \eqref{eq:intro-Bpm} the branches first differ at quadratic order,
so we seek an inner approximation \(V^2+\varepsilon^2\omega_p^2\). At order \(\varepsilon^2\),
\eqref{eq:omega} gives
\begin{equation}\label{eq:wf2-intro}
 \xi\partial_\xi\omega_p^2
 -\eta\partial_\eta\omega_p^2
 +2\omega_p^2
 -V(\xi)\partial_{\eta\eta}\omega_p^2=0.
\end{equation}

Differentiating \eqref{eq:wf2-intro} twice in \(\eta\) gives a heat
equation for \(\partial_{\eta\eta}\omega_p^2\) in the variables
\((\xi,\xi\eta)\) with diffusivity \(U(\xi)\). In the \(\eta\)-variable
the Gaussian kernel therefore has variance
\begin{equation}\label{eq:Theta-intro}
 \Theta(\xi)=\frac{2}{\xi^2}\int_0^\xi U(s)\,\mathrm ds
 \quad(\xi>0),\qquad \Theta(0)=a,\qquad \xi\Theta'+2\Theta=2V.
\end{equation}
Setting \(\xi^\ast=0\) on the dividing streamline, we obtain from \eqref{eq:intro-Bpm} and
\eqref{eq:order-two-outer-explicit-intro}
\(\omega_n^{2,-}=-a^2\Theta/b^2\). Thus the matching conditions are
\[
 \omega_p^2(\xi,\eta)
 +\frac{a^2}{b^2}\bigl(\eta^2+\Theta(\xi)\bigr)\to 0
 \quad(\eta\to-\infty),\qquad
 \omega_p^2(\xi,\eta)\to 0
 \quad(\eta\to+\infty).
\]
The injection profile \(v_0\) determines the center \(\psi^\ast(\xi)\)
of the layer. It does not appear in \eqref{eq:wf2-intro} and enters
the matching condition as \(\eta\to-\infty\) only through \(b=v_0(0)\).
The matched profile has the explicit representation
\begin{gather}
\label{eq:wf2-explicit-intro}
\omega_p^2(\xi,\eta)
 =
 -\frac{a^2}{b^2\sqrt{2\pi\Theta(\xi)}}
 \int_\eta^\infty
 (z-\eta)^2\exp\!\left(-\frac{z^2}{2\Theta(\xi)}\right)
 \,\mathrm dz,\\
\label{eq:wf2-second-explicit-intro}
\partial_{\eta\eta}\omega_p^2(\xi,\eta)
 =
 -\frac{2a^2}{b^2\sqrt{2\pi\Theta(\xi)}}
 \int_\eta^\infty
 \exp\!\left(-\frac{z^2}{2\Theta(\xi)}\right)\,\mathrm dz.
\end{gather}
The Gaussian tail in \eqref{eq:wf2-second-explicit-intro} interpolates
between the two curvatures in \eqref{eq:intro-Bpm}.

To combine the two approximations, fix an even function
\(\chi\in C_c^\infty(\mathbb R)\) with
\(0\le\chi\le1\), equal to one on \([-1,1]\) and zero outside
\([-2,2]\). The second-order composite is
\begin{equation}\label{eq:second-composite-intro}
\begin{aligned}
 \omega_{\mathrm{app},2}^\varepsilon(\xi,\psi)
 ={}&\omega_n^0(\xi,\psi)
 +\varepsilon^2\bigl[1-\chi(\varepsilon^{1/3}\eta)\bigr]
                  \omega_n^2(\xi,\psi)\\
 &+\varepsilon^2\chi(\varepsilon^{1/3}\eta)
 \left[\omega_p^2(\xi,\eta)
                 +\frac{a^2}{b^2}\bigl(\max\{-\eta,0\}\bigr)^2\right].
\end{aligned}
\end{equation}
The last term cancels the common quadratic part, so the composite is
\(C^2\) across the streamline. For small \(\varepsilon\) it vanishes
linearly at the wall, is positive for \(\psi>0\) and equals \(V^2\)
for \(\psi\ge\psi^\ast+2\varepsilon^{2/3}\).

In the following theorem, \(\|\cdot\|_\infty\) denotes the supremum
over \(0\le\xi\le X\), \(\psi\ge0\), with continuous traces at
\(\xi=0\) and one-sided limits of the weighted products at the wall.

\begin{theorem}[Asymptotics in modified von Mises coordinates]
\label{thm:main-omega-leading}
Under Assumption~\ref{ass:main}, there exist \(\varepsilon_0,C>0\)
depending only on \(X,U,v_0\) such that for \(0<\varepsilon\le\varepsilon_0\),
problem \eqref{P1}--\eqref{BC1} admits a solution \((u^\varepsilon,v^\varepsilon)\)
which is classical for \(0<x\le X\), \(y>0\). Its transform \(\omega^\varepsilon\)
satisfies \eqref{eq:omega-bc} and
\begin{gather}
 \|\omega^\varepsilon-\omega_n^0\|_\infty
 \le C\varepsilon,\label{eq:main-w0}\\
 \|\partial_\psi\omega^\varepsilon-\partial_\psi\omega_n^0\|_\infty
 \le C\varepsilon,\label{eq:main-w1}\\
\label{eq:main-w2}
 \left\|
 \sqrt{\omega^\varepsilon}\,\partial_{\psi\psi}\omega^\varepsilon
 -\sqrt{\omega_n^0}\,\partial_{\psi\psi}\omega_n^0
 -V(\xi)\left[
   \partial_{\eta\eta}\omega_p^2(\xi,\eta)
   +\frac{2a^2}{b^2}\mathbf1_{\{\psi<\psi^\ast(\xi)\}}
 \right]\right\|_\infty\le C\varepsilon.
\end{gather}
In \eqref{eq:main-w2} the sum of the two comparison terms extends
continuously to \(\psi=\psi^\ast(\xi)\) with value \(-a^2V(\xi)/b^2\).
For the composite \eqref{eq:second-composite-intro}, we have
\begin{equation}\label{eq:main-second-composite}
\begin{aligned}
 \|\omega^\varepsilon-\omega_{\mathrm{app},2}^\varepsilon\|_\infty
 +\|\partial_\psi\omega^\varepsilon
           -\partial_\psi\omega_{\mathrm{app},2}^\varepsilon\|_\infty
 &\le C\varepsilon,\\
 \|\sqrt{\omega^\varepsilon}\,\partial_{\psi\psi}\omega^\varepsilon
 -\sqrt{\omega_{\mathrm{app},2}^\varepsilon}\,
                    \partial_{\psi\psi}\omega_{\mathrm{app},2}^\varepsilon\|_\infty
 &\le C\varepsilon.
\end{aligned}
\end{equation}
\end{theorem}

\subsection{Asymptotics in the original coordinates}

We now return to the original coordinates. At a given physical point
the exact and approximate velocities generally correspond to different
values of \(\psi\). For the exact solution,
\(\partial_{\tilde y}=\sqrt{\omega^\varepsilon}\partial_\psi\) gives
\begin{equation}\label{eq:intro-recovery}
 \partial_{\tilde y}\tilde u^\varepsilon
 =
 \frac{\xi}{2}(\omega^\varepsilon)_\psi,
 \qquad
 \partial_{\tilde y\tilde y}\tilde u^\varepsilon
 =
 \frac{\xi}{2}
 \sqrt{\omega^\varepsilon}\,(\omega^\varepsilon)_{\psi\psi}.
\end{equation}
For each \((x,y)\), define the second-order approximation by
\begin{equation}\label{eq:second-map-intro}
 u_{\mathrm{app},2}^\varepsilon(x,y)
 =x\sqrt{\omega_{\mathrm{app},2}^\varepsilon(x,\psi)},\qquad
 \varepsilon y=\int_0^\psi
 \frac{\mathrm dq}{\sqrt{\omega_{\mathrm{app},2}^\varepsilon(x,q)}}.
\end{equation}
The integral increases strictly from zero to infinity and thus
determines \(\psi\) uniquely. Differentiating gives
\begin{equation}\label{eq:second-physical-derivatives-intro}
\begin{aligned}
 \partial_yu_{\mathrm{app},2}^\varepsilon(x,y)
 &=\frac{\varepsilon x}{2}
        \partial_\psi\omega_{\mathrm{app},2}^\varepsilon(x,\psi),\\
 \partial_{yy}u_{\mathrm{app},2}^\varepsilon(x,y)
 &=\frac{\varepsilon^2x}{2}
        \sqrt{\omega_{\mathrm{app},2}^\varepsilon(x,\psi)}
        \,\partial_{\psi\psi}\omega_{\mathrm{app},2}^\varepsilon(x,\psi).
\end{aligned}
\end{equation}
All three comparison functions depend only on \(U,v_0,\varepsilon\)
and the fixed cutoff \(\chi\).

\Needspace{9\baselineskip}
\begin{theorem}[Uniform absolute errors in the original coordinates]
\label{cor:physical-main}
For the solution of Theorem~\ref{thm:main-omega-leading} and the
approximation \(u_{\mathrm{app},2}^\varepsilon\) defined by
\eqref{eq:second-map-intro}, we have
\begin{gather}
\label{eq:physical-zero-original-intro}
\sup_{0\le x\le X,\ y\ge0}
 \left|u^\varepsilon(x,y)-u_{\mathrm{app},2}^\varepsilon(x,y)\right|
 \le C\varepsilon,\\
\label{eq:physical-first-original-intro}
\sup_{0\le x\le X,\ y\ge0}
 \left|\partial_yu^\varepsilon(x,y)
       -\partial_yu_{\mathrm{app},2}^\varepsilon(x,y)\right|
 \le C\varepsilon^2,\\
\label{eq:physical-second-original-intro}
\sup_{0\le x\le X,\ y\ge0}
 \left|\partial_{yy}u^\varepsilon(x,y)
       -\partial_{yy}u_{\mathrm{app},2}^\varepsilon(x,y)\right|
 \le C\varepsilon^3.
\end{gather}
\end{theorem}

\Needspace{15\baselineskip}
\begin{remark}[The mixing layer]\label{rem:mixing-layer}
For fixed \(x>0\), the jump in \eqref{eq:physical-interface-intro}
corresponds to a change of order \(\varepsilon^2\) in
\(u^\varepsilon_{yy}\) across the mixing layer. The error estimate
\eqref{eq:physical-second-original-intro} therefore resolves this transition.

The dividing streamline lies at
\(y_*^\varepsilon=\tilde y_*^0/\varepsilon+O(\varepsilon)\), with
\(\tilde y_*^0\) given by \eqref{eq:ystar-inviscid-intro}.
By \eqref{eq:Theta-intro}, the characteristic width of the layer in
the original normal coordinate is, to leading order,
\[
 \ell(x)=\frac{\sqrt{\Theta(x)}}{V(x)}
 =\frac{\sqrt{2\int_0^x U(s)\,\mathrm ds}}{U(x)}
 \quad (x>0),
 \qquad
 \ell(0)=\frac{\sqrt{\Theta(0)}}{V(0)}=\frac1{\sqrt a}.
\]
It depends only on \(U\). Differentiation gives
\[
 U(x)(\ell^2)'(x)+2U_x(x)\ell^2(x)=2.
\]
Since \(\partial_{\tilde y}\tilde v^0=-U_x\) above the dividing
streamline, the second term describes compression in the normal
direction. The right-hand side accounts for viscous diffusion.
For \(U(x)=ax\) the two effects balance and \(\ell(x)=1/\sqrt a\).

For fixed \(L>0\), uniformly for
\(0\le x\le X\) and \(|\sigma|\le L\),
\begin{equation}\label{eq:gaussian-transition}
 \begin{gathered}
 \varepsilon^{-2}\partial_{yy}u^\varepsilon
 \left(x,\frac{\tilde y_*^0(x)}{\varepsilon}+\sigma\right)
 =-\frac{a^2U(x)}{b^2\sqrt{2\pi}}
 \int_{\sigma/\ell(x)}^\infty e^{-z^2/2}\,\mathrm dz
 +O_L(\varepsilon),\\
 \varepsilon^{-2}\partial_{yy}u^\varepsilon(x,y_*^\varepsilon(x))
 =-\frac{a^2U(x)}{2b^2}+O(\varepsilon).
 \end{gathered}
\end{equation}
Thus the leading value of the scaled second derivative on the
dividing streamline is the mean of the two one-sided values in
\eqref{eq:physical-interface-intro}.
\end{remark}

\Needspace{10\baselineskip}
\begin{remark}[Velocity deficit on the dividing streamline]
\label{rem:streamline-deficit}
Set \(u_*^\varepsilon(x)=u^\varepsilon(x,y_*^\varepsilon(x))\).
For \(x>0\), the streamline condition gives
\(v^\varepsilon(x,y_*^\varepsilon(x))=u_*^\varepsilon(x)(y_*^\varepsilon)'(x)\).
Thus \eqref{P1} and \eqref{eq:gaussian-transition} yield
\[
 \frac{\mathrm d}{\mathrm dx}\bigl[U^2-(u_*^\varepsilon)^2\bigr]
 =-2\partial_{yy}u^\varepsilon(x,y_*^\varepsilon(x))
 =\varepsilon^2\frac{a^2}{b^2}U(x)+O(\varepsilon^3).
\]
Integrating from \(0\) to \(x\) and using \(U(0)=u_*^\varepsilon(0)=0\), we obtain
\[
 U^2(x)-(u_*^\varepsilon(x))^2
 =\varepsilon^2\frac{a^2}{b^2}\int_0^x U(s)\,\mathrm ds
 +O(\varepsilon^3 x).
\]
For each fixed \(x>0\), the relative velocity deficit therefore satisfies
\[
 1-\frac{u_*^\varepsilon(x)}{U(x)}
 =\frac{\varepsilon^2 a^2}{4b^2}\ell^2(x)+O_x(\varepsilon^3).
\]
\end{remark}

\Needspace{12\baselineskip}
\par\smallskip\noindent\textit{Outline of the proof.}
The second-order approximation \eqref{eq:second-composite-intro}
captures the transition across the dividing streamline. To make
the residual small enough for the nonlinear stability estimates,
we carry the matching through order eight. The higher derivatives
in \eqref{ass:main} enter the construction of the outer profiles.

We first consider the stagnation-point flow with \(U(x)=ax\) and \(v_0(x)=b\). For a solution independent
of \(\xi\), \eqref{eq:omega} reduces to the same ordinary differential
equation as at \(\xi=0\) for general \(U,v_0\). This model exhibits
the mixing layer and supplies the stagnation trace for the general
problem.

The first inner correction is given by \eqref{eq:wf2-explicit-intro}
at \(\xi=0\). To see how the subsequent corrections are determined,
put \(s=b-\psi>0\). Since
\[
 (-s\partial_s+2)(s^2\log s)=-s^2,
\]
the quadratic term in the source of the second-order outer equation
produces a term proportional to \(s^2\log s\). Successive pairs of
normal derivatives give a logarithm at order four and a pole at order
six. Both contribute to the fourth-order inner profile, since
\[
 \varepsilon^4\log s=\varepsilon^4\bigl(\log\varepsilon+\log(-\eta)\bigr),
 \qquad
 \varepsilon^6s^{-2}=\varepsilon^4\eta^{-2}.
\]

\Needspace{4\baselineskip}
Near the wall the approximate solution vanishes linearly in \(\psi\)
and the diffusion coefficient degenerates. We first derive an energy
estimate for the quotient of the remainder by the approximate solution.
The favorable pressure gradient gives a positive term controlling the
weighted \(L^2\) norm of this quotient. A second energy estimate for
the remainder controls its weighted second derivative. Together these
estimates allow us to solve the nonlinear problem by contraction.

For general \(U,v_0\), two additional difficulties arise.
The first concerns the matching along the dividing streamline.
The outer expansion still contains only even powers of \(\varepsilon\).
On the lower side, however, the inviscid profile can have a cubic
term in \(s=\psi^\ast(\xi)-\psi\), and the second-order outer profile
can have a linear term. Since \(s=-\varepsilon\eta\), both contribute
at order \(\varepsilon^3\) to the inner expansion.

The first unmatched terms \(s^9\) and \(\varepsilon^{10}s^{-6}\)
balance at \(s\asymp\varepsilon^{2/3}\). Neither contains a logarithm.
Joining the two expansions at this scale gives a residual of order
\(\varepsilon^6\) in the matching region.

The second difficulty is that the coefficient of \(\partial_\xi\)
in \eqref{eq:omega} vanishes at \(\xi=0\). We set \(t=\log\xi\)
and subtract the stagnation trace of the remainder. The width of
the matching region gives a gain of \(\varepsilon^{1/3}\) in
\(L^2_\psi\). This absorbs the logarithmic loss in integrating the
difference of the residuals with respect to \(\mathrm dt=\mathrm d\xi/\xi\).

We prescribe the stagnation remainder at \(t=-M\) and use the
multipliers from the stagnation problem with an exponential weight
in time. Estimating the commutators arising from time differentiation
gives bounds on unit time intervals independent of \(M\). These
bounds yield a contraction for small \(\varepsilon\). For fixed
\(\varepsilon\), the difference from the stagnation remainder decays
like \(e^t\) as \(t\to-\infty\), allowing us to pass to the limit
as \(M\to\infty\).

Finally, we compare the eighth-order
approximation with \eqref{eq:second-composite-intro}. The higher-order
corrections contribute at most \(O(\varepsilon)\) to the weighted second
derivative in \eqref{eq:main-second-composite}. Combining this
comparison with the stability estimates gives
Theorem~\ref{thm:main-omega-leading}. To prove
Theorem~\ref{cor:physical-main}, we also compare the two inverse
von Mises transformations. At a fixed physical point the flux
coordinates differ by \(O(\varepsilon^2)\). Since the transition takes
place on the scale \(\varepsilon\) in \(\psi\), this displacement
contributes \(O(\varepsilon)\) to the error in
\(\varepsilon^{-2}\partial_{yy}u^\varepsilon\).

The rest of this paper is organized as follows. In
Section~\ref{sec:reduced} we construct the matched expansion for the
stagnation-point flow, and in Section~\ref{sec:reduced-stability}
we prove its nonlinear stability. Sections~\ref{sec:global-construction}
and~\ref{sec:stability} treat the corresponding construction and
stability estimates for general \(U\) and \(v_0\).
In Section~\ref{sec:recovery} we return to the original coordinates
and complete the proofs of Theorems~\ref{thm:main-omega-leading}
and~\ref{cor:physical-main}. Appendix~\ref{app:outer-profiles}
gives the asymptotic expansions of the outer profiles near the
dividing streamline.

\section{The stagnation trace: matched construction through order eight}
\label{sec:reduced}

For \(U(x)=ax\) and \(v_0(x)=b\), a profile independent of \(\xi\)
satisfies the same equation as the trace at \(\xi=0\) for general
data with \(U_x(0)=a\) and \(v_0(0)=b\):
\begin{equation}\label{eq:reduced-main}
 (b-\psi)(\bar{\omega}^\varepsilon)_\psi
 -\varepsilon^2\sqrt{\bar{\omega}^\varepsilon}\,(\bar{\omega}^\varepsilon)_{\psi\psi}
 +2\bar{\omega}^\varepsilon-2a^2=0,
 \qquad \psi>0,
\end{equation}
with
\begin{equation}\label{eq:reduced-main-bc}
 \bar{\omega}^\varepsilon(0)=0,\qquad
 \bar{\omega}^\varepsilon(\psi)\to a^2
 \quad(\psi\to+\infty).
\end{equation}
The inviscid branches meet with equal slope at \(\psi=b\).
The jump in curvature determines the first inner profile.
We compute the terms through order eight on both sides of this streamline.

\subsection{Outer and inner equations}

For the outer expansion write
\begin{gather}
\label{eq:reduced-outer-series}
 \bar{\omega}_{\mathrm{out}}^\varepsilon
 \sim\sum_{j\ge0}\varepsilon^{2j}\bar{\omega}_n^{2j,\pm},\\
\label{eq:sqrt-expand-revised}
 \sqrt{\bar{\omega}_{\mathrm{out}}^\varepsilon}
 \sim\sum_{j\ge0}\varepsilon^{2j}\bar\Sigma_{2j}^{\pm}.
\end{gather}
Here
\[
 \bar\Sigma_0^\pm=\sqrt{\bar{\omega}_n^{0,\pm}},
 \qquad
 \bar\Sigma_2^\pm=\frac{\bar{\omega}_n^{2,\pm}}{2\bar\Sigma_0^\pm},
 \qquad
 \bar\Sigma_4^\pm=
 \frac{\bar{\omega}_n^{4,\pm}}{2\bar\Sigma_0^\pm}
 -\frac{(\bar{\omega}_n^{2,\pm})^2}{8(\bar\Sigma_0^\pm)^3},
\]
and the higher coefficients follow from the Taylor expansion of the
square root. We omit \(\pm\) when an equation holds on both branches
or the branch is clear. The outer operator is
\[
 \mathcal L_{\mathrm{out}} h=(b-\psi)h_\psi+2h.
\]
At order \(2j\), \(j\ge1\),
\begin{equation}\label{eq:outer-recursion-general}
 \mathcal L_{\mathrm{out}}\bar{\omega}_n^{2j,\pm}
 =
 \sum_{\ell=0}^{j-1}
 \bar\Sigma_{2\ell}^{\pm}
 \partial_{\psi\psi}
 \bar{\omega}_n^{2(j-1-\ell),\pm}.
\end{equation}
On the lower branch we also write the profiles as functions of
\(s=b-\psi>0\), so that \(\partial_\psi=-\partial_s\). In particular,
\[
 \mathcal L_{\mathrm{out}}=-s\partial_s+2
\]
and
\begin{equation}\label{eq:Lout-monomial}
 \mathcal L_{\mathrm{out}}\!\left[s^\alpha(\log s)^q\right]
 =
 (2-\alpha)s^\alpha(\log s)^q
 -q\,s^\alpha(\log s)^{q-1}.
\end{equation}
Thus \(\alpha=2\) is the unique outer resonance.  In particular, an
\(s^2\)-term in the source produces an \(s^2\log s\)-term in the
solution.  The wall condition selects the lower coefficient globally:
\begin{equation}\label{eq:outer-integral-lower}
 \bar{\omega}_n^{2j,-}(s)
 =
 s^2\int_s^b
 \frac{F_{2j}^-(\tau)}{\tau^3}\,\mathrm d\tau,
 \qquad
 \mathcal L_{\mathrm{out}}\bar{\omega}_n^{2j,-}=F_{2j}^-.
\end{equation}
On \(\psi>b\) the leading profile is constant. The higher equations
are successively homogeneous, and decay excludes the solution
proportional to \((\psi-b)^2\).

In terms of \(\eta=(\psi-b)/\varepsilon\) and
\(W(\eta)=\bar\omega^\varepsilon(b+\varepsilon\eta)\), the trace equation becomes
\begin{equation}\label{eq:inner-main}
 -\eta W_\eta+2W-\sqrt W\,W_{\eta\eta}=2a^2.
\end{equation}
Write \(W=a^2+q\) and set
\[
 \mathcal L_{\mathrm{in}} h=-\eta h_\eta+2h-ah_{\eta\eta}.
\]
Then
\begin{equation}\label{eq:inner-nonlinear-form}
 \mathcal L_{\mathrm{in}} q=
 \bigl(\sqrt{a^2+q}-a\bigr)q_{\eta\eta}.
\end{equation}
For smooth, rapidly decreasing \(h\), integration by parts gives
\[
 \langle\mathcal L_{\mathrm{in}} h,h\rangle_{L^2(\mathbb{R})}
 =
 \frac52\left\lVert h\right\rVert_{L^2(\mathbb{R})}^2
 +a\left\lVert h_\eta\right\rVert_{L^2(\mathbb{R})}^2.
\]

For the Gaussian integrals below, write
\[
 \gamma_\theta(z)=\frac{1}{\sqrt{2\pi\theta}}
             \exp\!\left(-\frac{z^2}{2\theta}\right),
 \qquad \theta>0.
\]
For \(s=-\varepsilon\eta>0\), \(p\in\mathbb Z\) and \(q\ge0\) integral,
\begin{equation}\label{eq:matched-degree-rule}
 \varepsilon^{2j}s^{2p}(\log s)^q
 =
 \varepsilon^{2(j+p)}\eta^{2p}
 \sum_{\ell=0}^{q}
 \binom q\ell
 (\log\varepsilon)^\ell
 (\log(-\eta))^{q-\ell}.
\end{equation}
For \(p<0\) the inner order is lower than the outer order.
Thus both \(\varepsilon^6s^{-2}\) and \(\varepsilon^8s^{-4}\) contribute
to the fourth-order inner profile.

\subsection{The second-order Gaussian transition}

Solving \(\mathcal L_{\mathrm{out}}\bar\omega_n^0=2a^2\) gives
\[
 \bar{\omega}_n^{0,+}(\psi)=a^2\quad(\psi>b),
 \qquad
 \bar{\omega}_n^{0,-}(\psi)
 =
 a^2-\frac{a^2(b-\psi)^2}{b^2}
 \quad(0<\psi\le b).
\]
Hence
\begin{gather}
\label{eq:order0-der}
 (\bar{\omega}_n^{0,+})_\psi=0,
 \qquad
 (\bar{\omega}_n^{0,-})_\psi
 =\frac{2a^2}{b^2}(b-\psi),\\
\label{eq:order0-der2}
 (\bar{\omega}_n^{0,+})_{\psi\psi}=0,
 \qquad
 (\bar{\omega}_n^{0,-})_{\psi\psi}
 =-\frac{2a^2}{b^2}.
\end{gather}
Thus the inviscid trace is \(C^1\), but not \(C^2\), at \(\psi=b\).

By \eqref{eq:order0-der2}, the source in the second-order outer
equation vanishes for \(\psi>b\), so \(\bar\omega_n^{2,+}\equiv0\).
For \(s=b-\psi>0\),
\[
 \bar\Sigma_0
 =\sqrt{\bar{\omega}_n^{0,-}}
 =a-\frac{a}{2b^2}s^2-\frac{a}{8b^4}s^4+O(s^6),
 \qquad
 (\bar{\omega}_n^{0,-})_{\psi\psi}=-\frac{2a^2}{b^2}.
\]
Therefore
\[
 \mathcal L_{\mathrm{out}}\bar{\omega}_n^{2,-}
 =
 -\frac{2a^3}{b^2}
 +\frac{a^3}{b^4}s^2+O(s^4).
\]
The resonant identity
\(\mathcal L_{\mathrm{out}}(s^2\log s)=-s^2\) gives
\begin{gather}
\label{eq:order2-left}
\begin{aligned}
 \bar{\omega}_n^{2,-}(s)={}&
 -\frac{a^3}{b^2}
 -\frac{a^3}{b^4}s^2\log s
 +\alpha_2s^2
 -\frac{a^3}{8b^6}s^4\\
 &-\frac{a^3}{32b^8}s^6
 -\frac{5a^3}{384b^{10}}s^8
 -\frac{7a^3}{1024b^{12}}s^{10}
 +O(s^{12}),
 \qquad s\to 0.
\end{aligned}\\
\label{eq:order2-left-dd}
 (\bar{\omega}_n^{2,-})_{\psi\psi}(s)
 =
 -\frac{2a^3}{b^4}\log s
 +\left(-\frac{3a^3}{b^4}+2\alpha_2\right)
 +O(s^2\log s).
\end{gather}
The wall integral \eqref{eq:outer-integral-lower} fixes the finite
part \(\alpha_2\).

In the lower overlap, the quadratic part of \(\bar\omega_n^0\)
and the constant part of \(\varepsilon^2\bar\omega_n^{2,-}\) sum to
\(-\varepsilon^2 a^2(\eta^2+a)/b^2\). On the upper side the correction
vanishes. Hence the inner coefficient satisfies

\begin{equation}\label{eq:U2-eq}
 \mathcal L_{\mathrm{in}}\bar{\omega}_p^2=0,
\end{equation}
with
\begin{equation}\label{eq:U2-match}
 \bar{\omega}_p^2(\eta)\to0\quad(\eta\to+\infty),
 \qquad
 \bar{\omega}_p^2(\eta)
 +\frac{a^2}{b^2}\eta^2+\frac{a^3}{b^2}
 \to0\quad(\eta\to-\infty).
\end{equation}

\begin{proposition}[Explicit leading inner transition]
\label{prop:U2}
The unique matched solution of
\eqref{eq:U2-eq}--\eqref{eq:U2-match} is
\begin{equation}\label{eq:U2-explicit}
 \bar{\omega}_p^2(\eta)
 =
 -\frac{a^2}{b^2}
 \int_\eta^\infty
 (z-\eta)^2\gamma_a(z)\,\mathrm dz.
\end{equation}
In particular,
\begin{equation}\label{eq:U2-second-explicit}
 (\bar{\omega}_p^2)_{\eta\eta}(\eta)
 =
 -\frac{2a^2}{b^2}
 \int_\eta^\infty\gamma_a(z)\,\mathrm dz,
\end{equation}
so the curvature increases from \(-2a^2/b^2\) to \(0\).
For \(T_2=-a^2(\eta^2+a)/b^2\) and \(0\le k\le6\),
\begin{equation}\label{eq:r2-weight}
 |\partial_\eta^k(\bar\omega_p^2-T_2)(-\eta)|
 +|\partial_\eta^k\bar\omega_p^2(\eta)|
 \le C_k e^{-c\eta^2},\qquad \eta>1 .
\end{equation}
\end{proposition}

\begin{proof}
Differentiating \eqref{eq:U2-explicit} twice gives
\eqref{eq:U2-second-explicit}. Integration by parts using
\(a\gamma_a'(z)=-z\gamma_a(z)\) gives \eqref{eq:U2-eq}.
On the left, extending the integral to the whole line gives
\(T_2\). The omitted Gaussian tail and the integral on the right
satisfy \eqref{eq:r2-weight}. The difference \(z\) of two matched
solutions tends to zero at both ends and satisfies \(\mathcal L_{\rm in}z=0\).
At a positive maximum, \(2z-az''>0\), a contradiction.
Applying the same argument to \(-z\) gives uniqueness.

\end{proof}

\subsection{The fourth-order logarithmic term}

At fourth order the outer equation is
\[
\mathcal L_{\mathrm{out}}\bar{\omega}_n^4=\bar\Sigma_0(\bar{\omega}_n^2)_{\psi\psi}+\bar\Sigma_2(\bar{\omega}_n^0)_{\psi\psi}.
\]
Using \eqref{eq:order2-left-dd}, its lower-side source satisfies
\[
\mathcal L_{\mathrm{out}}\bar{\omega}_n^{4,-}
=-\frac{2a^4}{b^4}\log s+\widetilde C_0
+O(s^2\log s).
\]
Since \(\mathcal L_{\mathrm{out}}(\log s)=2\log s-1\), one obtains
\begin{equation}\label{eq:w4-structure}
\begin{aligned}
\bar{\omega}_n^{4,-}(s)={}&
-\frac{a^4}{b^4}\log s+\alpha_4\\
&+s^2\left[-\frac{a^4}{b^6}(\log s)^2
 +\beta_{4,1}\log s+\beta_{4,0}\right]\\
 &+s^4\left[\gamma_{4,1}\log s+\gamma_{4,0}\right]\\
 &+s^6\sum_{q=0}^2c_{4,6,q}(\log s)^q
 +s^8\sum_{q=0}^2c_{4,8,q}(\log s)^q\\
 +O\bigl(s^{10}(1+\left|\log s\right|)^2\bigr),
\qquad s\to0^+.
\end{aligned}
\end{equation}
Combining the logarithms in \eqref{eq:order2-left} and
\eqref{eq:w4-structure} gives, for \(s=-\varepsilon\eta\),
\begin{equation}\label{eq:switchback-core}
 -\varepsilon^2\frac{a^3}{b^4}s^2\log s
 -\varepsilon^4\frac{a^4}{b^4}\log s
 =-\varepsilon^4\frac{a^3}{b^4}(\eta^2+a)
       \bigl(\log\varepsilon+\log(-\eta)\bigr).
\end{equation}
The fourth-order inner term therefore has the form
\[
\varepsilon^4\bigl((\log\varepsilon)\bar{\omega}_p^{4,1}(\eta)+\bar{\omega}_p^{4,0}(\eta)\bigr).
\]
Comparing powers of \(\varepsilon\) and \(\log\varepsilon\) yields
\begin{gather}
\label{eq:V4-eq}
\mathcal L_{\mathrm{in}} \bar{\omega}_p^{4,1}=0,\\
\label{eq:U4-eq}
\mathcal L_{\mathrm{in}} \bar{\omega}_p^{4,0}=\frac1{2a}\bar{\omega}_p^2(\bar{\omega}_p^2)_{\eta\eta}.
\end{gather}

Matching the quadratic terms as \(\eta\to-\infty\) in the homogeneous equation gives
\begin{equation}\label{eq:W41-proportional}
 \bar{\omega}_p^{4,1}=\frac{a}{b^2}\bar{\omega}_p^2.
\end{equation}

Comparison of the constant terms in the fourth-order outer equation gives
\begin{equation}\label{eq:alpha4-finite-part}
 \alpha_4=a\alpha_2-\frac{3a^4}{2b^4}.
\end{equation}
The coefficients needed at inner orders six and eight are
\begin{equation}\label{eq:w4-higher-coefficients}
 \beta_{4,1}=\frac{2a\alpha_2}{b^2}-\frac{a^4}{2b^6},
 \qquad
 \gamma_{4,1}=-\frac{3a^4}{8b^8},
 \qquad
 \gamma_{4,0}=\frac{3a\alpha_2}{8b^4}
 -\frac{5a^4}{32b^8}.
\end{equation}
Indeed, \(\mathcal L_{\mathrm{out}}(s^2\log s)=-s^2\).
The coefficient of \(s^2\) without a logarithm in the source is
\(a^4/(2b^6)-2a\alpha_2/b^2=-\beta_{4,1}\).
Comparing \(s^4\log s\) and \(s^4\) gives the two remaining
coefficients in \eqref{eq:w4-higher-coefficients}.
The integral \eqref{eq:outer-integral-lower} fixes \(\beta_{4,0}\)
and the higher terms. The matching conditions are
\begin{equation}\label{eq:U4-right-match}
\bar{\omega}_p^{4,1}(\eta)\to0,\qquad
\bar{\omega}_p^{4,0}(\eta)\to0
\qquad(\eta\to+\infty).
\end{equation}
On the left,
\begin{gather}
\label{eq:V4-left-match}
\bar{\omega}_p^{4,1}(\eta)
+\frac{a^3}{b^4}\eta^2+\frac{a^4}{b^4}\to0
\qquad(\eta\to-\infty),\\
\label{eq:U4-left-match}
\begin{aligned}
\bar{\omega}_p^{4,0}(\eta)
&+\frac{a^3}{b^4}\eta^2\log(-\eta)
-\alpha_2\eta^2
+\frac{a^4}{b^4}\log(-\eta)
-\alpha_4
\to0
\qquad(\eta\to-\infty).
\end{aligned}
\end{gather}
The second derivative of the fourth-order outer coefficient has a pole:
\begin{equation}\label{eq:w4dd-structure}
(\bar{\omega}_n^{4,-})_{\psi\psi}(s)
=\frac{a^4}{b^4}s^{-2}
-\frac{2a^4}{b^6}(\log s)^2+O(\log s).
\end{equation}
We use the same Gaussian integral for the inhomogeneous equations
at orders four, six and eight. For a smooth decaying source \(f\), set
\begin{equation}\label{eq:reduced-Gaussian-inverse}
 h(\eta)=\int_0^1 u\int_{\mathbb R}
 f\left(\frac{\eta+\sqrt{a(1-u^2)}\,y}{u}\right)
          \gamma_1(y)\,\mathrm dy\,\mathrm du.
\end{equation}
With \(u=e^{-\tau}\), the inner integral solves the evolution
equation with generator \(a\partial_{\eta\eta}+\eta\partial_\eta\)
and initial value \(f\). Integration against \(e^{-2\tau}\) gives
\(\mathcal L_{\mathrm{in}}h=f\).

Suppose \(f\) and its derivatives through order \(k\) are bounded,
decay like a Gaussian on the right and satisfy, for \(\eta<-2\),
\[
 |f^{(j)}(\eta)|\le C_j|\eta|^{-N-j}(1+\log|\eta|)^m,
 \qquad 0\le j\le k,\quad N>0 .
\]
The same bounds hold for \(h\). Indeed, the inner integral is
the convolution of \(f(\cdot/u)\) with a Gaussian of variance
\(a(1-u^2)\). For \(\eta<-2\), localize smoothly to
\(|r-\eta|\le|\eta|/2\), with cutoff one on \(|r-\eta|\le|\eta|/4\).
On this part,
\[
 u^{-j}|f^{(j)}(r/u)|
 \le C_j u^N|\eta|^{-N-j}(1+\log|\eta|+|\log u|)^m .
\]
On the complement the Gaussian gives exponential decay. For
\(u\le1/2\) we transfer the derivatives to the kernel and the cutoff.
For \(u\ge1/2\) we use the bounds on the derivatives of the source.
The same argument gives Gaussian decay as \(\eta\to+\infty\).

For a prescribed left expansion \(T\), extend it smoothly from
\(\eta<-2\) to vanish for \(\eta>-1\). Apply
\eqref{eq:reduced-Gaussian-inverse} to the source minus
\(\mathcal L_{\mathrm{in}}T\) and add back \(T\). Uniqueness
follows as in Proposition~\ref{prop:U2}. For the profiles below we
have \(N=18\), \(m\le3\) and \(k\ge6\) in the estimates of \(h-T\).
Writing \(\langle z\rangle=(1+z^2)^{1/2}\), we obtain, for
\(0\le M\le8\) and \(0\le j\le6\),
\[
 \|\langle\eta\rangle^M\partial_\eta^j(h-T)\|_{L^2(-\infty,-2)}
 +\|\partial_\eta^j h\|_{L^2(-2,2)}
 +\|\langle\eta\rangle^M\partial_\eta^j h\|_{L^2(1,\infty)}
 \le C_{j,M}.
\]

\begin{proposition}[Fourth-order switchback profiles]\label{prop:fourth-switchback}
There exist solutions \(\bar\omega_p^{4,1}\) and \(\bar\omega_p^{4,0}\)
of \eqref{eq:V4-eq}--\eqref{eq:U4-eq} satisfying the matching conditions
\eqref{eq:U4-right-match}--\eqref{eq:U4-left-match}.
By \eqref{eq:W41-proportional}, the left tail of
\(\bar\omega_p^{4,1}\) is \(T_{4,1}=(a/b^2)T_2\) up to a Gaussian error.
Set \(N_\ast=8\) throughout this section and put
\begin{equation}\label{eq:T40-tail}
\begin{aligned}
T_{4,0}^{(N_\ast)}(\eta)={}&
-\frac{a^3}{b^4}(\eta^2+a)\log(-\eta)
+\alpha_2\eta^2+\alpha_4\\
&+\sum_{k=1}^{N_\ast}d_{4,k}\eta^{-2k},
\qquad \eta<-2.
\end{aligned}
\end{equation}
The first inverse-power coefficient is
\begin{equation}\label{eq:d41-value}
 d_{4,1}=\frac{a^5}{4b^4}.
\end{equation}
The successive coefficients \(d_{4,k}\) are determined by matching
powers of \(\eta^{-2}\). For \(\eta<-2\) we have
\begin{equation}\label{eq:r4-weight}
 \left|\partial_\eta^j
  (\bar\omega_p^{4,0}-T_{4,0}^{(N_\ast)})\right|
 \le C_j|\eta|^{-18-j},\qquad 0\le j\le10 .
\end{equation}
\end{proposition}

\begin{proof}
The identity
\[
\mathcal L_{\mathrm{in}}\bigl((\eta^2+a)\log(-\eta)\bigr)
=-\eta^2-4a+a^2\eta^{-2},
\qquad \eta<0,
\]
and \eqref{eq:alpha4-finite-part} cancel the polynomial terms
in \eqref{eq:U4-eq}. The term left on the right is
\(a^5 b^{-4}\eta^{-2}\) up to a Gaussian error. Since
\[
 \mathcal L_{\mathrm{in}}(\eta^{-2k})
 =2(k+1)\eta^{-2k}-2ak(2k+1)\eta^{-2k-2},
\]
we obtain \eqref{eq:d41-value} and
\[
 2(k+1)d_{4,k}=2a(k-1)(2k-1)d_{4,k-1},\qquad 2\le k\le9 .
\]
After cancellation through \(k=8\), the source consists of a multiple
of \(\eta^{-18}\) and a Gaussian error. Thus
\eqref{eq:reduced-Gaussian-inverse} gives \eqref{eq:r4-weight}.
For the eighth-order equation we also retain
\(d_{4,9}=16\cdot17\,a d_{4,8}/20\). Subtracting
\(d_{4,9}\eta^{-18}\) improves the bound to \(C_j|\eta|^{-20-j}\).
\end{proof}

\subsection{The first pole at order six}

At order six,
\begin{equation*}
\mathcal L_{\mathrm{out}}\bar{\omega}_n^6
=\bar\Sigma_0(\bar{\omega}_n^4)_{\psi\psi}
+\bar\Sigma_2(\bar{\omega}_n^2)_{\psi\psi}
+\bar\Sigma_4(\bar{\omega}_n^0)_{\psi\psi}.
\end{equation*}
By \eqref{eq:w4dd-structure} only the first product contributes
to \(s^{-2}\) and \((\log s)^2\) at power zero. Their respective
coefficients in the source are \(a^5/b^4\) and \(-2a^5/b^6\).
Applying \eqref{eq:Lout-monomial} gives
\begin{equation}\label{eq:w6-structure}
\begin{aligned}
 \bar{\omega}_n^{6,-}(s)={}&\frac{a^5}{4b^4}s^{-2}
 +\sum_{q=0}^2\alpha_{6,q}(\log s)^q
 +s^2\sum_{q=0}^3\beta_{6,q}(\log s)^q\\
 &+s^4\sum_{q=0}^4c_{6,4,q}(\log s)^q
 +O\bigl(s^6(1+\left|\log s\right|)^5\bigr),
\qquad
\alpha_{6,2}=-\frac{a^5}{b^6}.
\end{aligned}
\end{equation}
The integral \eqref{eq:outer-integral-lower} determines all these coefficients.

With \(s=-\varepsilon\eta\), the leading term becomes
\begin{equation}\label{eq:six-pole-absorption}
\varepsilon^6\frac{a^5}{4b^4}s^{-2}
=\varepsilon^4\frac{a^5}{4b^4}\eta^{-2}.
\end{equation}
Thus the pole is already present in the fourth-order profile.
Indeed, \eqref{eq:r4-weight} gives
\[
 \bar\omega_p^{4,0}+\frac{a^3}{b^4}(\eta^2+a)\log(-\eta)
 -\alpha_2\eta^2-\alpha_4
 =\frac{a^5}{4b^4}\eta^{-2}+O(|\eta|^{-4}).
\]
The quadratic logarithm in \eqref{eq:w6-structure} gives three terms
\[
\varepsilon^6\bigl((\log\varepsilon)^2\bar{\omega}_p^{6,2}(\eta)
+(\log\varepsilon)\bar{\omega}_p^{6,1}(\eta)+\bar{\omega}_p^{6,0}(\eta)\bigr).
\]
The equations are
\begin{gather}
\label{eq:V62-eq}
\mathcal L_{\mathrm{in}} \bar{\omega}_p^{6,2}=0,\\
\label{eq:V6-eq}
\mathcal L_{\mathrm{in}} \bar{\omega}_p^{6,1}
=\frac1{2a}\bigl(\bar{\omega}_p^2(\bar{\omega}_p^{4,1})_{\eta\eta}
+\bar{\omega}_p^{4,1}(\bar{\omega}_p^2)_{\eta\eta}\bigr),\\
\label{eq:U6-eq}
\mathcal L_{\mathrm{in}} \bar{\omega}_p^{6,0}=
\frac1{2a}\bigl(\bar{\omega}_p^2(\bar{\omega}_p^{4,0})_{\eta\eta}
+\bar{\omega}_p^{4,0}(\bar{\omega}_p^2)_{\eta\eta}\bigr)
-\frac1{8a^3}(\bar{\omega}_p^2)^2(\bar{\omega}_p^2)_{\eta\eta}.
\end{gather}
Put \(L_\eta=\log(-\eta)\). The terms obtained directly by matching at order six are
\begin{equation}\label{eq:U6-direct-tails}
\begin{aligned}
 T_{6,2}^{\rm dir}(\eta)={}&
 -\frac{a^4}{b^6}\eta^2-\frac{a^5}{b^6},\\
 T_{6,1}^{\rm dir}(\eta)={}&
 -2\left(\frac{a^4}{b^6}\eta^2+\frac{a^5}{b^6}\right)L_\eta
 +\beta_{4,1}\eta^2+\alpha_{6,1},\\
 T_{6,0}^{\rm dir}(\eta)={}&
 -\frac{a^3}{8b^6}\eta^4
 -\left(\frac{a^4}{b^6}\eta^2+\frac{a^5}{b^6}\right)L_\eta^2\\
 &+(\beta_{4,1}\eta^2+\alpha_{6,1})L_\eta
 +\beta_{4,0}\eta^2+\alpha_{6,0}.
\end{aligned}
\end{equation}
The quartic term comes from
\(-a^3s^4/(8b^6)\) in \eqref{eq:order2-left}.

\begin{proposition}[Sixth-order pole transfer]\label{prop:sixth-pole-absorption}
Equations \eqref{eq:V62-eq}--\eqref{eq:U6-eq} admit solutions
vanishing as \(\eta\to+\infty\) with leading terms
\eqref{eq:U6-direct-tails} as \(\eta\to-\infty\).
The difference \(\bar\omega_p^{6,2}-T_{6,2}^{\rm dir}\) decays at
a Gaussian rate on the left. For \(q=0,1\), let \(T_{6,q}^{(N_\ast)}\)
denote the expansion of \(\bar\omega_p^{6,q}\) at \(-\infty\)
through the power \(\eta^{-2N_\ast}\). Then
\begin{equation}\label{eq:T6-tail-class}
 T_{6,q}^{(N_\ast)}-T_{6,q}^{\rm dir}
 \in\operatorname{span}\{\eta^{-2k}L_\eta^m:1\le k\le N_\ast,\ 0\le m\le2\}.
\end{equation}
For \(\eta<-2\) and \(0\le j\le8\),
\begin{equation}\label{eq:r6-weight}
 |\partial_\eta^j(\bar\omega_p^{6,q}-T_{6,q}^{(N_\ast)})|
 \le C_j|\eta|^{-18-j}(1+L_\eta).
\end{equation}
\end{proposition}

\begin{proof}
By \eqref{eq:U6-direct-tails} and Proposition~\ref{prop:U2},
\(\bar\omega_p^{6,2}=(a^2/b^4)\bar\omega_p^2\).
For \(q=0,1\) the nonnegative powers cancel by
\eqref{eq:matched-degree-rule}, since \(\varepsilon^6\eta^{2p}\)
corresponds to \(\varepsilon^{6-2p}s^{2p}\) and
\(\partial_\eta=\varepsilon\partial_\psi\).
In \eqref{eq:U6-eq} the fourth-order remainder is multiplied
by a bounded second derivative or differentiated twice and multiplied
by a quadratic. In either case \eqref{eq:r4-weight} gives
\(O(|\eta|^{-18-j})\) after \(j\le8\) derivatives.

At power \(\eta^{-2k}\) the equation for the polynomial \(P\) in
\eqref{eq:T6-tail-class} has left side \(2(k+1)P-P'\).
The sources have no logarithms at negative powers. For \(q=0\)
the term \(-a^4(\eta^2+a)L_\eta^2/b^6\) in the direct tail
gives \(a^6/(2b^6)\) as the coefficient of \(\eta^{-2}L_\eta\)
in the solution. Its successors obey the same relation as
\(d_{4,k}\), so the last is \(225225a^{13}/(8b^6)\) at \(k=8\).
The remaining source
\(F_{6,0}^{(N_\ast)}=\mathcal L_{\rm in}(\bar\omega_p^{6,0}-T_{6,0}^{(N_\ast)})\)
therefore satisfies
\[
 F_{6,0}^{(N_\ast)}
 =16\cdot17\,\frac{225225a^{14}}{8b^6}\eta^{-18}\log(-\eta)
                         +O(|\eta|^{-18}).
\]
After \(j\) derivatives the bound gains a factor \(|\eta|^{-j}\). For \(q=1\) there
is no logarithm in the remainder bound. Applying
\eqref{eq:reduced-Gaussian-inverse} proves \eqref{eq:r6-weight}.
\end{proof}

\subsection{Matching at order eight}

The outer equation is
\begin{equation}\label{eq:outer-order8}
 \mathcal L_{\mathrm{out}}\bar{\omega}_n^{8,\pm}
 =\bar\Sigma_0^\pm(\bar{\omega}_n^{6,\pm})_{\psi\psi}
 +\bar\Sigma_2^\pm(\bar{\omega}_n^{4,\pm})_{\psi\psi}
 +\bar\Sigma_4^\pm(\bar{\omega}_n^{2,\pm})_{\psi\psi}
 +\bar\Sigma_6^\pm(\bar{\omega}_n^{0,\pm})_{\psi\psi},
\end{equation}
where
\[
 \bar\Sigma_6^\pm
 =\frac{\bar{\omega}_n^{6,\pm}}{2\bar\Sigma_0^\pm}
 -\frac{\bar{\omega}_n^{2,\pm}\bar{\omega}_n^{4,\pm}}
 {4(\bar\Sigma_0^\pm)^3}
 +\frac{(\bar{\omega}_n^{2,\pm})^3}{16(\bar\Sigma_0^\pm)^5}.
\]
On the upper branch the source in \eqref{eq:outer-order8} vanishes,
so \(\bar{\omega}_n^{8,+}\equiv0\).

Using \(\bar\Sigma_0^-=a-as^2/(2b^2)+O(s^4)\) and
\(\bar\Sigma_2^-=-a^2/(2b^2)+O(s^2\log s)\) in
\eqref{eq:outer-order8} gives
\begin{equation}\label{eq:F8-singular}
 \begin{aligned}
 F_8^-(s)={}&
 \frac{3a^6}{2b^4}s^{-4}
 +\frac{2a^6}{b^6}s^{-2}\log s\\
 &+\left(-\frac{7a^6}{2b^6}-a\alpha_{6,1}\right)s^{-2}
 +O\bigl((1+\left|\log s\right|)^3\bigr).
 \end{aligned}
\end{equation}
The first product in \eqref{eq:outer-order8} supplies the terms
in \(s^{-4}\) and \(s^{-2}\log s\). The four contributions to
the coefficient of \(s^{-2}\) are, in order,
\[
 -\frac{11a^6}{4b^6}-a\alpha_{6,1},\qquad
 -\frac{a^6}{2b^6},\qquad 0,\qquad -\frac{a^6}{4b^6}.
\]
Since \(\mathcal L_{\mathrm{out}}(s^{-2}\log s)=4s^{-2}\log s-s^{-2}\),
the singular part is
\begin{equation}\label{eq:w8-pole-block}
 P_8^-(s)
 =\bar p_{8,4}s^{-4}+\bar p_{8,2,1}s^{-2}\log s+\bar p_{8,2,0}s^{-2},
\end{equation}
with
\begin{equation}\label{eq:w8-pole-coefficients}
 \bar p_{8,4}=\frac{a^6}{4b^4},\qquad
 \bar p_{8,2,1}=\frac{a^6}{2b^6},\qquad
 \bar p_{8,2,0}=-\frac{3a^6}{4b^6}-\frac{a\alpha_{6,1}}4.
\end{equation}
Integrating the remaining terms in \eqref{eq:outer-integral-lower} gives
\begin{equation}\label{eq:w8-structure}
 \bar{\omega}_n^{8,-}(s)
 =P_8^-(s)+\sum_{q=0}^3\alpha_{8,q}(\log s)^q
 +O\bigl(s^2(1+\left|\log s\right|)^4\bigr).
\end{equation}

Under \(s=-\varepsilon\eta\), the three poles in \eqref{eq:w8-pole-block} give
\begin{equation}\label{eq:order8-pole-transfer}
 \begin{aligned}
 \varepsilon^8\bar p_{8,4}s^{-4}
 &=\varepsilon^4\bar p_{8,4}\eta^{-4},\\
 \varepsilon^8\bar p_{8,2,1}s^{-2}\log s
 &=\varepsilon^6\bar p_{8,2,1}\eta^{-2}
 \bigl(\log\varepsilon+\log(-\eta)\bigr),\\
 \varepsilon^8\bar p_{8,2,0}s^{-2}
 &=\varepsilon^6\bar p_{8,2,0}\eta^{-2}.
 \end{aligned}
\end{equation}
The first identity fixes the next inverse-power coefficient in the
fourth-order constant tail:
\begin{equation}\label{eq:d42-value}
 d_{4,2}=\bar p_{8,4}=\frac{a^6}{4b^4}.
\end{equation}
This agrees with the fourth-order equation, which also gives
\begin{equation}\label{eq:d43-value}
 d_{4,3}=\frac52a d_{4,2}=\frac{5a^7}{8b^4}.
\end{equation}
The term \(\varepsilon^4d_{4,3}\eta^{-6}=\varepsilon^{10}d_{4,3}s^{-6}\)
enters the overlap remainder. The last two identities in
\eqref{eq:order8-pole-transfer} fix the terms of order \(\eta^{-2}\)
in the sixth-order tails. Comparing powers in
\eqref{eq:V6-eq} and \eqref{eq:U6-eq} gives \(a \bar p_{8,2,1}\) for
both the coefficient of \(\eta^{-4}\) in \(\bar\omega_p^{6,1}\)
and that of \(\eta^{-4}L_\eta\) in \(\bar\omega_p^{6,0}\).
The source in \eqref{eq:U6-eq} contributes
\(-a(22d_{4,2}+6a d_{4,1})/(2b^2)=-7a^7/(2b^6)\)
at this order. Hence the coefficient of \(\eta^{-4}\) without a
logarithm in \(\bar\omega_p^{6,0}\) is
\[
 a \bar p_{8,2,0}-\frac23 a \bar p_{8,2,1}-\frac{7a^7}{12b^6}
 =-\frac{5a^7}{3b^6}-\frac{a^2\alpha_{6,1}}4 .
\]
Thus
\begin{equation}\label{eq:order8-to-order6-tails}
 \begin{aligned}
 T_{6,1}^{(N_\ast)}(\eta)={}&T_{6,1}^{\rm dir}(\eta)
 +\bar p_{8,2,1}\eta^{-2}
 +\frac{a^7}{2b^6}\eta^{-4}\\
 &
 +O(\eta^{-6}(1+\left|\log(-\eta)\right|)^2),\\
 T_{6,0}^{(N_\ast)}(\eta)={}&T_{6,0}^{\rm dir}(\eta)+
 \bar p_{8,2,1}\eta^{-2}\log(-\eta)
 +\bar p_{8,2,0}\eta^{-2}\\
 &
 +\frac{a^7}{2b^6}\eta^{-4}\log(-\eta)
 +\left(-\frac{5a^7}{3b^6}-\frac{a^2\alpha_{6,1}}4\right)\eta^{-4}\\
 &
 +O(\eta^{-6}(1+\left|\log(-\eta)\right|)^2).
 \end{aligned}
\end{equation}
The eighth-order inner term is
\[
 \varepsilon^8\sum_{q=0}^3(\log\varepsilon)^q\bar{\omega}_p^{8,q}(\eta).
\]
Collecting the powers of \(\log\varepsilon\) in
\eqref{eq:inner-nonlinear-form} gives the exact equations
\begin{gather}
\label{eq:W83-eq}
 \mathcal L_{\mathrm{in}}\bar{\omega}_p^{8,3}=0,\\
\label{eq:W82-eq}
 \mathcal L_{\mathrm{in}}\bar{\omega}_p^{8,2}
 =\frac1{2a}\Bigl(
 \bar{\omega}_p^2(\bar{\omega}_p^{6,2})_{\eta\eta}
 +\bar{\omega}_p^{6,2}(\bar{\omega}_p^2)_{\eta\eta}
 +\bar{\omega}_p^{4,1}(\bar{\omega}_p^{4,1})_{\eta\eta}
 \Bigr),\\
\label{eq:W81-eq}
 \begin{aligned}
 \mathcal L_{\mathrm{in}}\bar{\omega}_p^{8,1}={}&\frac1{2a}\Bigl(
 \bar{\omega}_p^2(\bar{\omega}_p^{6,1})_{\eta\eta}
 +\bar{\omega}_p^{6,1}(\bar{\omega}_p^2)_{\eta\eta}
 +\bar{\omega}_p^{4,1}(\bar{\omega}_p^{4,0})_{\eta\eta}
 +\bar{\omega}_p^{4,0}(\bar{\omega}_p^{4,1})_{\eta\eta}\Bigr)\\
 &-\frac1{8a^3}\Bigl(
 (\bar{\omega}_p^2)^2(\bar{\omega}_p^{4,1})_{\eta\eta}
 +2\bar{\omega}_p^2\bar{\omega}_p^{4,1}(\bar{\omega}_p^2)_{\eta\eta}\Bigr),
 \end{aligned}\\
\label{eq:W80-eq}
 \begin{aligned}
 \mathcal L_{\mathrm{in}}\bar{\omega}_p^{8,0}={}&\frac1{2a}\Bigl(
 \bar{\omega}_p^2(\bar{\omega}_p^{6,0})_{\eta\eta}
 +\bar{\omega}_p^{6,0}(\bar{\omega}_p^2)_{\eta\eta}
 +\bar{\omega}_p^{4,0}(\bar{\omega}_p^{4,0})_{\eta\eta}\Bigr)\\
 &-\frac1{8a^3}\Bigl(
 (\bar{\omega}_p^2)^2(\bar{\omega}_p^{4,0})_{\eta\eta}
 +2\bar{\omega}_p^2\bar{\omega}_p^{4,0}(\bar{\omega}_p^2)_{\eta\eta}\Bigr)
 +\frac1{16a^5}(\bar{\omega}_p^2)^3(\bar{\omega}_p^2)_{\eta\eta}.
 \end{aligned}
\end{gather}
The profiles vanish on the right. On the left,
\eqref{eq:matched-degree-rule} gives
\begin{align}
T_{8,3}^{\rm dir}={}&\beta_{6,3}\eta^2+\alpha_{8,3},\notag\\
T_{8,2}^{\rm dir}={}&
 \eta^2(3\beta_{6,3}L_\eta+\beta_{6,2})
 +3\alpha_{8,3}L_\eta+\alpha_{8,2},\notag\\
T_{8,1}^{\rm dir}={}&\gamma_{4,1}\eta^4
 +\eta^2(3\beta_{6,3}L_\eta^2
 +2\beta_{6,2}L_\eta+\beta_{6,1})\notag\\*
&+3\alpha_{8,3}L_\eta^2
 +2\alpha_{8,2}L_\eta+\alpha_{8,1},\notag\\
T_{8,0}^{\rm dir}={}&-\frac{a^3}{32b^8}\eta^6
 +\eta^4(\gamma_{4,1}L_\eta+\gamma_{4,0})\notag\\*
&+\eta^2(\beta_{6,3}L_\eta^3
 +\beta_{6,2}L_\eta^2+\beta_{6,1}L_\eta+\beta_{6,0})\notag\\*
&+\alpha_{8,3}L_\eta^3+\alpha_{8,2}L_\eta^2
 +\alpha_{8,1}L_\eta+\alpha_{8,0}.
\label{eq:U8-direct-tails}
\end{align}
The powers \(\eta^6,\eta^4,\eta^2,1\) come respectively from
the regular parts of the outer profiles of orders two, four, six and eight.

\Needspace{10\baselineskip}
\begin{proposition}[Eighth-order matched profiles]
\label{prop:eighth-matched}
For \(0\le q\le3\), equations \eqref{eq:W83-eq}--\eqref{eq:W80-eq}
have unique solutions vanishing as \(\eta\to+\infty\) whose
expansions \(T_{8,q}^{(N_\ast)}\) at \(-\infty\) through the power
\(\eta^{-2N_\ast}\) satisfy
\begin{equation}\label{eq:T8-tail-class}
 T_{8,q}^{(N_\ast)}-T_{8,q}^{\rm dir}
 \in\operatorname{span}\{\eta^{-2k}L_\eta^m:1\le k\le N_\ast,\ 0\le m\le3\}.
\end{equation}
For \(\eta<-2\) and \(0\le j\le6\),
\begin{equation}\label{eq:r8-weight}
 |\partial_\eta^j(\bar\omega_p^{8,q}-T_{8,q}^{(N_\ast)})|
 \le C_j|\eta|^{-18-j}(1+L_\eta)^3 .
\end{equation}
\end{proposition}

\begin{proof}
The two terms with denominator \(8a^3\) in \eqref{eq:W80-eq}
require one further coefficient \(d_{4,9}\), computed in the proof
of Proposition~\ref{prop:fourth-switchback}.
Since \(\bar\omega_p^2\sim-a^2(\eta^2+a)/b^2\), the
\(d_{4,9}\eta^{-18}\) correction contributes
\[
 -\frac{a}{8b^4}(18\cdot19+4)d_{4,9}\eta^{-16}
 =-\frac{173a}{4b^4}d_{4,9}\eta^{-16}
\]
at the last retained power. The fourth remainder starts at order
\(-20\) and contributes at most order \(-18\), with the corresponding
gain under differentiation. A sixth remainder of order \(-18\) is
multiplied by the bounded second derivative of the quadratic profile.
When both derivatives fall on the remainder, the multiplier is quadratic.
Either product is of order at most \(-18\), up to logarithms.
Insert these tails and \eqref{eq:d42-value}--\eqref{eq:order8-to-order6-tails}
in the four sources. The identity
\[
 \begin{aligned}
 \mathcal L_{\mathrm{in}}\bigl(\eta^\alpha(\log(-\eta))^m\bigr)
 ={}&(2-\alpha)\eta^\alpha(\log(-\eta))^m
 -m\eta^\alpha(\log(-\eta))^{m-1}\\
 &-a\alpha(\alpha-1)\eta^{\alpha-2}(\log(-\eta))^m\\
 &-am(2\alpha-1)\eta^{\alpha-2}(\log(-\eta))^{m-1}\\
 &-am(m-1)\eta^{\alpha-2}(\log(-\eta))^{m-2}
 \end{aligned}
\]
matches the nonnegative power \(2p\) to outer order \(8-2p\)
by \(s=-\varepsilon\eta\) and \eqref{eq:matched-degree-rule}. At each
negative power, descending in logarithmic degree fixes the coefficients
through \(\eta^{-16}\). The \(j\)-th derivative of the remaining source
is \(O(|\eta|^{-18-j}(1+L_\eta)^3)\) for \(0\le j\le6\), so
\eqref{eq:reduced-Gaussian-inverse}
gives a solution satisfying \eqref{eq:r8-weight}. The maximum principle
of Proposition~\ref{prop:U2} makes this matched solution unique.
\end{proof}

\subsection{The eighth-order composite trace and its residual}
\label{subsec:trace-composite}

Let
\begin{equation}\label{eq:outer-sums-8}
 \bar W_-^{[8]}:=\sum_{j=0}^4\varepsilon^{2j}\bar{\omega}_n^{2j,-},
 \qquad
 \bar W_+^{[8]}:=a^2.
\end{equation}
For the inner sum put
\begin{equation}\label{eq:inner-sum-8}
\begin{aligned}
 \bar W_0^{[8]}(\eta;\varepsilon)={}&a^2+\varepsilon^2\bar{\omega}_p^2\\
 &+\varepsilon^4\bigl[
  (\log\varepsilon)\bar{\omega}_p^{4,1}+\bar{\omega}_p^{4,0}\bigr]\\
 &+\varepsilon^6\bigl[
  (\log\varepsilon)^2\bar{\omega}_p^{6,2}
  +(\log\varepsilon)\bar{\omega}_p^{6,1}+\bar{\omega}_p^{6,0}\bigr]\\
 &+\varepsilon^8\bigl[
  (\log\varepsilon)^3\bar{\omega}_p^{8,3}
  +(\log\varepsilon)^2\bar{\omega}_p^{8,2}
  +(\log\varepsilon)\bar{\omega}_p^{8,1}+\bar{\omega}_p^{8,0}\bigr].
\end{aligned}
\end{equation}
Use the cutoff \(\chi\) of \eqref{eq:second-composite-intro} and set
\(\delta_\varepsilon=\varepsilon^{2/3}\). The three weights are
\begin{equation}\label{eq:trace-partition}
 \chi_0=\chi\left(\frac{\psi-b}{\delta_\varepsilon}\right),\qquad
 \chi_\pm=(1-\chi_0)\mathbf1_{\{\pm(\psi-b)>0\}} .
\end{equation}
They are smooth since \(\chi_0=1\) for \(|\psi-b|\le\delta_\varepsilon\),
and they sum to one. Define
\begin{equation}\label{eq:wba-def}
 \bar{\omega}_{\mathrm{app}}^\varepsilon(\psi)
 =
 \chi_-(\psi)\bar W_-^{[8]}(\psi)
 +\chi_0(\psi)
 \bar W_0^{[8]}\!\left(\frac{\psi-b}{\varepsilon};\varepsilon\right)
 +\chi_+(\psi)\bar W_+^{[8]}(\psi).
\end{equation}
The lower outer branch supplies the wall value and the upper branch
the far-field value.

\begin{lemma}[Eighth-order overlap matching]
\label{lem:trace-overlap-eight}
On \(\delta_\varepsilon\le\pm(\psi-b)\le2\delta_\varepsilon\), set
\(\Delta_\pm=\bar W_\pm^{[8]}-\bar W_0^{[8]}\), with
\(\eta=(\psi-b)/\varepsilon\). Then
\begin{equation}\label{eq:trace-overlap-eight}
 \left|\partial_\psi^k\Delta_\pm\right|
 \le C_k\varepsilon^6\delta_\varepsilon^{-k},
 \qquad 0\le k\le4.
\end{equation}
The same estimate holds after multiplication by any fixed polynomial
weight in \(\psi\).
\end{lemma}

\begin{proof}
On the lower strip \(s\asymp\varepsilon^{2/3}\) and
\(-\eta=s/\varepsilon\asymp\varepsilon^{-1/3}\).
By \eqref{eq:matched-degree-rule} the nonnegative powers agree
through inner order eight. The pole at order six and the three
poles at order eight cancel by \eqref{eq:six-pole-absorption}
and \eqref{eq:order8-pole-transfer}, including both parts of
\(\log s=\log\varepsilon+L_\eta\).
The first unmatched regular terms are
 \[
 \begin{aligned}
  &-\frac{5a^3}{384b^{10}}\varepsilon^2s^8,
  \qquad
  \varepsilon^4s^6\sum_{q=0}^2c_{4,6,q}(\log s)^q,\\
  &\varepsilon^6s^4\sum_{q=0}^4c_{6,4,q}(\log s)^q,
  \qquad
  \varepsilon^8O\bigl(s^2(1+|\log s|)^4\bigr).
 \end{aligned}
 \]
Their orders in \(\varepsilon\) are \(22/3,8,26/3,28/3\), respectively,
up to logarithms. In the opposite direction, the first unmatched
terms of the inner expansion are
\[
 \varepsilon^4 d_{4,3}\eta^{-6}
 +O\!\left(\varepsilon^4|\eta|^{-8}
 +(\varepsilon^6|\eta|^{-4}+\varepsilon^8|\eta|^{-2})(1+|\log\varepsilon|)^3\right).
\]
Only the first term reaches order six. By \eqref{eq:d43-value} it is
\[
 \frac{5a^7}{8b^4}\varepsilon^{10}s^{-6},
\]
with no logarithm.

These comparisons hold after up to four differentiations.
Indeed, near \(s=0\), \(\bar\Sigma_0^-\) is analytic and nonzero.
Splitting \eqref{eq:outer-integral-lower} at a fixed \(s_0\in(0,b)\)
and integrating the convergent series termwise gives the stated
outer expansions with a loss of \(s^{-1}\) per derivative.
For the inner tails \eqref{eq:r4-weight}, \eqref{eq:r6-weight}
and \eqref{eq:r8-weight} give the same loss, since
\(\varepsilon^{-1}|\eta|^{-1}=s^{-1}\).
The Gaussian errors on either strip absorb every fixed power of
\(\varepsilon^{-1}\), and \(\psi\) stays bounded there.
\end{proof}

\begin{lemma}[Structure of the eighth-order composite trace]
\label{lem:reduced-principal}\label{lem:wba-struct}
For sufficiently small \(\varepsilon\),
\begin{gather}
\label{eq:principal0}
 \bar{\omega}_{\mathrm{app}}^\varepsilon=\bar{\omega}_n^0+O(\varepsilon^2),\\
\label{eq:principal1}
 (\bar{\omega}_{\mathrm{app}}^\varepsilon)_\psi=(\bar{\omega}_n^0)_\psi+O(\varepsilon),
\end{gather}
and, on every fixed inner scale,
\begin{equation}\label{eq:principal2}
 (\bar{\omega}_{\mathrm{app}}^\varepsilon)_{\psi\psi}
 =
 (\bar{\omega}_p^2)_{\eta\eta}(\eta)
 +O_M(\varepsilon^2\left|\log\varepsilon\right|),
 \qquad
 \eta=\frac{\psi-b}{\varepsilon},\quad \left|\eta\right|\le M.
\end{equation}
Moreover,
\begin{gather}
\label{eq:wba-pos}
 c_0\psi\le\bar{\omega}_{\mathrm{app}}^\varepsilon(\psi)\le C_0\psi,
 \qquad 0<\psi<1,\\
\label{eq:wba-away}
 c_1\le\bar{\omega}_{\mathrm{app}}^\varepsilon(\psi)\le C_1,
 \qquad \psi\ge1,\\
\label{eq:wba-diff-small}
 \left\lVert \sqrt{\bar{\omega}_{\mathrm{app}}^\varepsilon}(\bar{\omega}_{\mathrm{app}}^\varepsilon)_{\psi\psi}\right\rVert_{L^\infty(0,\infty)}
 \le C.
\end{gather}
\end{lemma}

\begin{proof}
Away from the wall and the dividing streamline we differentiate
the outer expansions, using \eqref{eq:w6-structure} and
\eqref{eq:w8-structure} down to \(s=\delta_\varepsilon\).
In the inner region we first subtract the common quadratic term.
For \(\eta<0\) this gives
\[
 \varepsilon(\bar\omega_p^2)'-(\bar\omega_n^0)_\psi
 =\varepsilon\big[(\bar\omega_p^2)' +2a^2\eta/b^2\big].
\]
The bracket is bounded by the Gaussian formula. On \(\eta>0\)
the outer derivative is zero. At order \(2j=4,6,8\) the polynomial
degree is at most \(2j-2\), so the higher first derivatives are bounded by
\(C\varepsilon^{2j-1}\langle\eta\rangle^{2j-3}
(1+|\log\varepsilon|+\log\langle\eta\rangle)^3= o(\varepsilon)\)
for \(|\eta|\le2\varepsilon^{-1/3}\). The undifferentiated difference
is \(O(\varepsilon^2)\) by the same subtraction. At fixed \(|\eta|\le M\)
the fourth-order contribution to the curvature is
\(O_M(\varepsilon^2|\log\varepsilon|)\). On the two strips,
\eqref{eq:trace-overlap-eight} controls the terms in which derivatives
fall on the cutoff.

At the wall,
\[
 \bar{\omega}_n^{0,-}(\psi)=\frac{2a^2}{b}\psi+O(\psi^2).
\]
Near the wall the zeroth profile is \(\psi\) times a positive analytic
factor. The four sources in \eqref{eq:outer-recursion-general}
have analytic factors multiplying \(\sqrt\psi,1,\sqrt\psi,1\),
respectively. Indeed, differentiating \(\psi^{3/2}\) times an
analytic function twice gives \(\psi^{-1/2}\) times an analytic
function, whereas two derivatives of \(\psi\) times an analytic
function stay bounded. The wall integral adds one power of \(\psi\).
The second and sixth profiles thus have a factor \(\psi^{3/2}\);
the fourth and eighth have a factor \(\psi\).

Thus \(\bar\omega_{\mathrm{app}}^\varepsilon/\psi\) is analytic in
\((\sqrt\psi,\varepsilon^2)\) near the wall and positive at \((0,0)\).
The product
\(\sqrt{\bar\omega_{\mathrm{app}}^\varepsilon}
(\bar\omega_{\mathrm{app}}^\varepsilon)_{\psi\psi}\)
is analytic in the same variables. This proves \eqref{eq:wba-pos}
near zero and gives a uniform \(O(\varepsilon^{10})\) wall residual
by cancellation through order eight. Away from zero positivity
follows from \eqref{eq:principal0}. The outer expansions,
\eqref{eq:U2-second-explicit} and the differentiated inner tails
bound the second derivative there, with \eqref{eq:trace-overlap-eight}
controlling the cutoff terms.
\end{proof}

The reduced residual is
\begin{equation}\label{eq:Rbar-def-revised}
 \bar{\mathcal R}_{\mathrm{app}}
 =
 (b-\psi)(\bar{\omega}_{\mathrm{app}}^\varepsilon)_\psi
 -\varepsilon^2\sqrt{\bar{\omega}_{\mathrm{app}}^\varepsilon}(\bar{\omega}_{\mathrm{app}}^\varepsilon)_{\psi\psi}
 +2\bar{\omega}_{\mathrm{app}}^\varepsilon-2a^2.
\end{equation}

\begin{proposition}[Residual of the eighth-order composite trace]
\label{prop:reduced-residual}
The profile \(\bar{\omega}_{\mathrm{app}}^\varepsilon\) satisfies
\begin{gather}
\label{eq:reduced-residual-pointwise}
 \left\lVert \bar{\mathcal R}_{\mathrm{app}}\right\rVert_{L^\infty(0,\infty)}
 \le C\varepsilon^6,\\*
\label{eq:reduced-residual}
 \sum_{j=0}^3
 \left\lVert (\bar{\omega}_{\mathrm{app}}^\varepsilon)^{-1/4}
 \bar{\mathcal R}_{\mathrm{app}}\left\langle \psi\right\rangle^{j}\right\rVert_{L^2(0,\infty)}
 \le C\varepsilon^6.
\end{gather}
\end{proposition}

\begin{proof}
Let
\[
 \mathcal N_\varepsilon(W)
 =
 (b-\psi)W_\psi-\varepsilon^2\sqrt W\,W_{\psi\psi}
 +2W-2a^2.
\]
Writing the three pieces in \eqref{eq:wba-def} as \(W_\nu\) with cutoffs
\(\chi_\nu\), a direct calculation gives
\begin{align}\label{eq:trace-residual-decomposition}
 \mathcal N_\varepsilon(\bar{\omega}_{\mathrm{app}}^\varepsilon)
 ={}&
 \sum_\nu\chi_\nu\mathcal N_\varepsilon(W_\nu)
 +(b-\psi)\sum_\nu(\chi_\nu)_\psi W_\nu\\*
 &-\varepsilon^2\sqrt{\bar{\omega}_{\mathrm{app}}^\varepsilon}
 \sum_\nu\left[
  2(\chi_\nu)_\psi(W_\nu)_\psi
  +(\chi_\nu)_{\psi\psi}W_\nu\right]\notag\\*
 &-\varepsilon^2\sum_\nu\chi_\nu
 \left(\sqrt{\bar{\omega}_{\mathrm{app}}^\varepsilon}-\sqrt{W_\nu}\right)
 (W_\nu)_{\psi\psi}.\notag
\end{align}
The upper branch solves the equation exactly. Near the wall the
residual is \(O(\varepsilon^{10})\) by the preceding proof. For
\(\delta_\varepsilon\le s\le s_0<\min\{1,b\}\), the most singular
term at order ten comes from differentiating \(\bar p_{8,4}s^{-4}\)
twice. It is \(-20a\bar p_{8,4}\varepsilon^{10}s^{-6}\).
In fact,
 \begin{equation}\label{eq:lower-outer-pure-residual}
  \left|\mathcal N_\varepsilon(\bar W_-^{[8]})\right|
  \le C\varepsilon^{10}s^{-6}
  \le C\varepsilon^6.
 \end{equation}
To see the uniform bound, expand in \(\varepsilon^2/s^2\).
For \(1\le j\le4\) the coefficients
\(s^{2j}\bar\omega_n^{2j,-}\) are \(O(s^2)\), whereas the
\(s^{2j}(\bar\omega_n^{2j,-})_{\psi\psi}\) are bounded.
The latter coefficient for \(j=4\) is \(O(s^2)\).
Thus in \(\sqrt{\bar W_-^{[8]}}(\bar W_-^{[8]})_{\psi\psi}\)
the terms from degree four on are \(O(s^2(\varepsilon^2/s^2)^4)\) in total.
The expansion converges uniformly since \(\varepsilon^2/s^2\le\varepsilon^{2/3}\)
and \(\bar\omega_n^{0,-}\) stays positive.
Multiplication by \(\varepsilon^2\) gives \(O(\varepsilon^{10}s^{-6})\).
The remaining compact outer intervals give \(O(\varepsilon^{10})\).

For \(|\eta|\le2\varepsilon^{-1/3}\) and \(k=0,2\), the Gaussian formula
gives \(|\partial_\eta^k\bar\omega_p^2|\le C\langle\eta\rangle^{2-k}\).
For \(2\le j\le4\) the tails give
\[
 \left|\partial_\eta^k\sum_{q=0}^{j-1}(\log\varepsilon)^q
        \bar\omega_p^{2j,q}\right|
 \le C\langle\eta\rangle^{2-k}
       (\langle\eta\rangle^2+|\log\varepsilon|)^{j-1}.
\]
In \eqref{eq:inner-nonlinear-form} each product of total order ten
contains one twice differentiated factor and at least one other
factor. Retaining \(\langle\eta\rangle^2\) from the latter leaves
at most three powers of \(\langle\eta\rangle^2+|\log\varepsilon|\).
The higher terms sum geometrically since
\(\varepsilon^2(\langle\eta\rangle^2+|\log\varepsilon|)=o(1)\).
After cancellation through order eight we obtain
\[
 |\mathcal N_\varepsilon(\bar W_0^{[8]})|
 \le C\varepsilon^{10}\langle\eta\rangle^2
       (\langle\eta\rangle^2+|\log\varepsilon|)^3
 \le C\varepsilon^{22/3}.
\]

On either strip, \(\sum_\nu\chi_\nu'=0\) reduces the transport
term to \((b-\psi)\chi_\pm'\Delta_\pm\). By
\eqref{eq:trace-overlap-eight} this is \(O(\varepsilon^6)\), while
\[
 \varepsilon^2|2\chi_\pm'\Delta_\pm'+\chi_\pm''\Delta_\pm|
 \le C\varepsilon^8\delta_\varepsilon^{-2}=C\varepsilon^{20/3}.
\]
All three profiles on their respective strips are bounded away
from zero with bounded second derivatives. Thus the last line of
\eqref{eq:trace-residual-decomposition} is \(O(\varepsilon^8)\).
This proves \eqref{eq:reduced-residual-pointwise}.

The polynomial weights are bounded on the support of the residual,
and \(\psi^{-1/2}\) is integrable at the wall. Summing the contributions
from the wall, the two strips, the remaining lower outer region and
the inner region, in this order, we obtain
\[
 C\varepsilon^{10}+C\varepsilon^6\delta_\varepsilon^{1/2}
 +C\varepsilon^{10}\left(\int_{\delta_\varepsilon}^{s_0}s^{-12}\,\mathrm ds\right)^{1/2}
 +C\varepsilon^{22/3}\delta_\varepsilon^{1/2}
 \le C\varepsilon^{19/3}.\qedhere
\]
\end{proof}

\section{Stability of the stagnation profile}
\label{sec:reduced-stability}

Let \(\bar r=\bar r^\varepsilon=\bar\omega^\varepsilon-\bar\omega_{\mathrm{app}}^\varepsilon\).
Subtracting \eqref{eq:Rbar-def-revised} from \eqref{eq:reduced-main} gives
\begin{equation}\label{eq:reduced-error}
 (b-\psi)\bar r_\psi+2\bar r
 -\varepsilon^2\sqrt{\bar\omega_{\mathrm{app}}^\varepsilon}\,\bar r_{\psi\psi}
 -\varepsilon^2\frac{(\bar\omega_{\mathrm{app}}^\varepsilon)_{\psi\psi}}
 {2\sqrt{\bar\omega_{\mathrm{app}}^\varepsilon}}\bar r
 =\bar F(\bar r),
 \qquad \bar r(0)=\bar r(\infty)=0 .
\end{equation}
Here \(\bar R=\bar{\mathcal R}_{\mathrm{app}}\) is the residual in
\eqref{eq:Rbar-def-revised}, and
\begin{equation}\label{eq:reduced-F}
\begin{aligned}
 \bar F(f)={}&-\bar R+\varepsilon^2
       \bigl(\sqrt{\bar\omega_{\mathrm{app}}^\varepsilon+f}-\sqrt{\bar\omega_{\mathrm{app}}^\varepsilon}\bigr)f_{\psi\psi}\\
 &+\varepsilon^2\left(\sqrt{\bar\omega_{\mathrm{app}}^\varepsilon+f}-\sqrt{\bar\omega_{\mathrm{app}}^\varepsilon}
             -\frac{f}{2\sqrt{\bar\omega_{\mathrm{app}}^\varepsilon}}\right)(\bar\omega_{\mathrm{app}}^\varepsilon)_{\psi\psi}.
\end{aligned}
\end{equation}
For \(0\le j\le3\) set
\begin{equation}\label{eq:X-def}
\begin{aligned}
 \|f\|_{X_j}
 & = \|(\bar\omega_{\mathrm{app}}^\varepsilon)^{-1}f\langle\psi\rangle^j\|_2
 +\varepsilon\|(\bar\omega_{\mathrm{app}}^\varepsilon)^{-1/4}f_\psi\langle\psi\rangle^j\|_2\\
 &\quad+\varepsilon^2\|(\bar\omega_{\mathrm{app}}^\varepsilon)^{1/4}f_{\psi\psi}\langle\psi\rangle^j\|_2,
 \qquad \|f\|_{\mathcal X_\varepsilon}=\sum_{j=0}^3\|f\|_{X_j}.
\end{aligned}
\end{equation}
Here and below in this section all norms are taken over \(0<\psi<\infty\). By
\eqref{eq:wba-pos}--\eqref{eq:wba-away}, replacing \(\bar\omega_{\mathrm{app}}^\varepsilon\) by
\(\rho=\min\{\psi,1\}\) gives equivalent norms.

\begin{proposition}\label{prop:reduced-linear}
Suppose that \(\bar r\in\mathcal X_\varepsilon\) solves
\eqref{eq:reduced-error} with right-hand side \(\bar G\)
in place of \(\bar F(\bar r)\). Then
\begin{equation}\label{eq:reduced-linear}
 \|\bar r\|_{\mathcal X_\varepsilon}
 \le C\sum_{j=0}^3\|(\bar\omega_{\mathrm{app}}^\varepsilon)^{-1/4}\bar G\langle\psi\rangle^j\|_2 .
\end{equation}
\end{proposition}

\begin{proof}
Put \(\bar H=\bar r/\bar\omega_{\mathrm{app}}^\varepsilon\). By \eqref{eq:Rbar-def-revised},
\begin{equation}\label{eq:reduced-H}
 \bar B\bar H_\psi+\bar A\bar H-\varepsilon^2(\bar\omega_{\mathrm{app}}^\varepsilon)^{3/2}\bar H_{\psi\psi}=\bar G,
\end{equation}
where, with primes denoting \(\psi\)-derivatives,
\[
\begin{aligned}
 \bar B&=(b-\psi)\bar\omega_{\mathrm{app}}^\varepsilon-2\varepsilon^2\sqrt{\bar\omega_{\mathrm{app}}^\varepsilon}\,(\bar\omega_{\mathrm{app}}^\varepsilon)',\\
 \bar A&=2a^2+\bar R-\tfrac12\varepsilon^2\sqrt{\bar\omega_{\mathrm{app}}^\varepsilon}\,(\bar\omega_{\mathrm{app}}^\varepsilon)'' .
\end{aligned}
\]
Take \(\mu=(1+\psi/L_0)^{2j}\) with \(L_0\) large and write
\(\|g\|_\mu^2=\int\mu |g|^2\,\mathrm d\psi\).
Multiplying \eqref{eq:reduced-H} by \(\mu\bar H\) and integrating by
parts gives
\[
 \varepsilon^2\int\mu (\bar\omega_{\mathrm{app}}^\varepsilon)^{3/2}|\bar H'|^2+\int\mu K_j(\psi)\bar H^2
 =\int\mu\bar G\bar H ,
\]
where
\begin{equation}\label{eq:reduced-energy-coefficient}
\begin{aligned}
 K_j(\psi)={}&a^2+\tfrac12\bar R+\tfrac32 \bar\omega_{\mathrm{app}}^\varepsilon
 -\tfrac34\varepsilon^2\sqrt{\bar\omega_{\mathrm{app}}^\varepsilon}\,(\bar\omega_{\mathrm{app}}^\varepsilon)''
 +\frac{\varepsilon^2|(\bar\omega_{\mathrm{app}}^\varepsilon)'|^2}{8\sqrt{\bar\omega_{\mathrm{app}}^\varepsilon}}\\
 &-\frac{j}{L_0+\psi}\bigl((b-\psi)\bar\omega_{\mathrm{app}}^\varepsilon+\varepsilon^2\sqrt{\bar\omega_{\mathrm{app}}^\varepsilon}\,(\bar\omega_{\mathrm{app}}^\varepsilon)'\bigr)
 -\frac{j(2j-1)\varepsilon^2 (\bar\omega_{\mathrm{app}}^\varepsilon)^{3/2}}{(L_0+\psi)^2}.
\end{aligned}
\end{equation}
At zero, Cauchy--Schwarz gives \(\bar r'(\psi)=\bar r'(0)+O(\psi^{1/4})\).
Thus \(\bar H=O(1)\) and \(\bar H'=O(\psi^{-3/4})\) by the wall expansion.
The boundary terms vanish there and along a sequence at infinity
by weighted integrability. By Lemma~\ref{lem:wba-struct} and
\eqref{eq:reduced-residual-pointwise},
\(K_j(\psi)\ge a^2/2+\varepsilon^2|(\bar\omega_{\mathrm{app}}^\varepsilon)'|^2/(8\sqrt{\bar\omega_{\mathrm{app}}^\varepsilon})\)
for small \(\varepsilon\). Differentiating \(\bar r=\bar\omega_{\mathrm{app}}^\varepsilon\bar H\) gives
\begin{equation}\label{eq:reduced-ratio-energy}
 \|\bar H\|_\mu+\varepsilon\|(\bar\omega_{\mathrm{app}}^\varepsilon)^{-1/4}(\bar\omega_{\mathrm{app}}^\varepsilon)'\bar H\|_\mu
 +\varepsilon\|(\bar\omega_{\mathrm{app}}^\varepsilon)^{-1/4}\bar r'\|_\mu
 \le C\|(\bar\omega_{\mathrm{app}}^\varepsilon)^{-1/4}\bar G\|_\mu .
\end{equation}

Set \(Q=\bar G+\tfrac12\varepsilon^2\sqrt{\bar\omega_{\mathrm{app}}^\varepsilon}\,(\bar\omega_{\mathrm{app}}^\varepsilon)''\bar H\).
Since \((\bar\omega_{\mathrm{app}}^\varepsilon)'\ge c>0\) near the wall and \(\bar\omega_{\mathrm{app}}^\varepsilon\ge c>0\) elsewhere,
\eqref{eq:wba-diff-small} and \eqref{eq:reduced-ratio-energy} give
\(\|(\bar\omega_{\mathrm{app}}^\varepsilon)^{-1/4}Q\|_\mu\le C\|(\bar\omega_{\mathrm{app}}^\varepsilon)^{-1/4}\bar G\|_\mu\).
Multiplying \((b-\psi)\bar r'+2\bar r-\varepsilon^2\sqrt{\bar\omega_{\mathrm{app}}^\varepsilon}\,\bar r''=Q\)
by \(-\varepsilon^2(\mu\bar r')'\) gives
\begin{equation}\label{eq:reduced-second-energy}
\begin{aligned}
 &\varepsilon^4\|(\bar\omega_{\mathrm{app}}^\varepsilon)^{1/4}\bar r''\|_\mu^2+
 \varepsilon^2\int\mu\left(\tfrac32-\frac{j(b-\psi)}{L_0+\psi}\right)|\bar r'|^2
 +\tfrac{\varepsilon^2 b}2|\bar r'(0)|^2\\
 &\qquad=-\varepsilon^2\int Q(\mu\bar r')'
 -\varepsilon^4\int\sqrt{\bar\omega_{\mathrm{app}}^\varepsilon}\,\mu'\bar r'\bar r'' .
\end{aligned}
\end{equation}
Since the wall term is nonnegative and \(|\mu'|\le6\mu/L_0\),
we apply Cauchy's inequality and \eqref{eq:reduced-ratio-energy}
to bound the right-hand side by
\[
 \tfrac12\varepsilon^4\|(\bar\omega_{\mathrm{app}}^\varepsilon)^{1/4}\bar r''\|_\mu^2+
 C\|(\bar\omega_{\mathrm{app}}^\varepsilon)^{-1/4}\bar G\|_\mu^2 .
\]
Absorbing the first term and summing over \(j\) gives \eqref{eq:reduced-linear}.
\end{proof}

We next estimate \(\bar F\). For \(g\) on the half-line we use
\[
\begin{aligned}
 \|g\|_{L^\infty(1,\infty)}^2
 &\le2\|g\|_{L^2(1,\infty)}\|g'\|_{L^2(1,\infty)},\\
 \|g\|_{L^\infty(0,1)}^2
 &\le C\|\psi^{-1/4}g\|_{L^2(0,1)}
 \bigl(\|\psi^{-1/4}g\|_{L^2(0,1)}
       +\|\psi^{1/4}g'\|_{L^2(0,1)}\bigr).
\end{aligned}
\]
To prove the second inequality, we integrate \((g^2)'=2gg'\) from
a point where \(g^2\) does not exceed its average. Applying these
inequalities to \(f'\) near zero and to \(f,(1+\psi)f'\) on
\((1,\infty)\), and using \(f(0)=0\), we obtain
\begin{equation}\label{eq:reduced-H-pointwise}
 \|f/\rho\|_\infty+\|(1+\psi)f'\|_\infty
 \le C\varepsilon^{-3/2}\|f\|_{X_1}.
\end{equation}
We also use
\begin{equation}\label{eq:hardy-app}
 \|\psi^{-5/4}f\|_{L^2(0,1)}
 \le\tfrac43\|\psi^{-1/4}f'\|_{L^2(0,1)},\qquad f(0)=0.
\end{equation}
Integrating \(-\tfrac23(\psi^{-3/2})'f^2\) by parts gives
\(-\tfrac23|f(1)|^2\) at the upper endpoint. The term at zero vanishes by
\(|f(\psi)|\le C\psi^{3/4}\|\psi^{-1/4}f'\|_{L^2(0,\psi)}\).
Dropping the nonpositive boundary term and applying Cauchy--Schwarz
yields \eqref{eq:hardy-app}.

For \(\|f\|_{\mathcal X_\varepsilon}\le M\varepsilon^6\), put
\(\bar H=f/\bar\omega_{\mathrm{app}}^\varepsilon\). Then \(|\bar H|\le1/2\) by \eqref{eq:reduced-H-pointwise}.
Rationalizing \eqref{eq:reduced-F} gives
\begin{equation}\label{eq:reduced-rational}
\begin{aligned}
 (\bar\omega_{\mathrm{app}}^\varepsilon)^{-1/4}(\bar F(f)+\bar R)
 & =\frac{\bar H}{1+\sqrt{1+\bar H}}\,
        \varepsilon^2 (\bar\omega_{\mathrm{app}}^\varepsilon)^{1/4}f''\\
 &\quad-\frac{\varepsilon\sqrt{\bar\omega_{\mathrm{app}}^\varepsilon}\,(\bar\omega_{\mathrm{app}}^\varepsilon)''\bar H}{2(1+\sqrt{1+\bar H})^2}\,
       \varepsilon (\bar\omega_{\mathrm{app}}^\varepsilon)^{-1/4}\bar H .
\end{aligned}
\end{equation}
By \eqref{eq:X-def} and Hardy's inequality \eqref{eq:hardy-app},
the \(L^2\) norms of
\(\varepsilon^2(\bar\omega_{\mathrm{app}}^\varepsilon)^{1/4}f''\) and
\(\varepsilon(\bar\omega_{\mathrm{app}}^\varepsilon)^{-1/4}\bar H\),
each multiplied by \(\langle\psi\rangle^j\), are bounded by
\(C\|f\|_{X_j}\). By \eqref{eq:wba-diff-small}, their coefficients
in \eqref{eq:reduced-rational} vanish at \(\bar H=0\) and have bounded
derivatives with respect to \(\bar H\). Thus for \(f,g\) in the ball,
\eqref{eq:reduced-H-pointwise} gives
\begin{align}
 \sum_{j=0}^3\|(\bar\omega_{\mathrm{app}}^\varepsilon)^{-1/4}(\bar F(f)+\bar R)\langle\psi\rangle^j\|_2
 &\le C\varepsilon^{-4}\|f\|_{\mathcal X_\varepsilon}^2,\label{eq:reduced-nonlinear}\\
 \sum_{j=0}^3\|(\bar\omega_{\mathrm{app}}^\varepsilon)^{-1/4}(\bar F(f)-\bar F(g))\langle\psi\rangle^j\|_2
 &\le C\varepsilon^{-4}(\|f\|_{\mathcal X_\varepsilon}+\|g\|_{\mathcal X_\varepsilon})
             \|f-g\|_{\mathcal X_\varepsilon}.\label{eq:reduced-nonlinear-lip}
\end{align}

\begin{proposition}\label{thm:reduced-main}
For sufficiently small \(\varepsilon\), the problem
\eqref{eq:reduced-main}--\eqref{eq:reduced-main-bc} has a solution
\(\bar\omega^\varepsilon=\bar\omega_{\mathrm{app}}^\varepsilon+\bar r^\varepsilon\)
satisfying
\begin{gather}
 \|\bar r^\varepsilon\|_{\mathcal X_\varepsilon}\le C\varepsilon^6,
 \label{eq:reduced-bound}\\*
 \|\bar r^\varepsilon/\bar\omega_{\mathrm{app}}^\varepsilon\|_\infty+\|(1+\psi)\bar r^\varepsilon_\psi\|_\infty
 \le C\varepsilon^4,\qquad
 \|\sqrt{\bar\omega_{\mathrm{app}}^\varepsilon}\,\bar r^\varepsilon_{\psi\psi}\|_\infty\le C\varepsilon .
 \label{eq:reduced-pointwise-final}
\end{gather}
\end{proposition}

\begin{proof}
Given \(\|f\|_{\mathcal X_\varepsilon}\le M\varepsilon^6\), we first solve
the linear problem with source \(\bar F(f)\) and homogeneous Dirichlet
data on \((d,N)\), where \(0<d<b<N\).
The boundary terms in \eqref{eq:reduced-second-energy} have nonnegative
factors \(b-d\) and \(N-b\), so \eqref{eq:reduced-linear} holds
uniformly and the homogeneous kernel is trivial.
Classical ODE theory gives a solution on each interval. Passing to
a local weak limit as \(d\to 0\) and \(N\to\infty\), we
obtain a solution on the half-line with the same bound.
By Proposition~\ref{prop:reduced-linear},
\eqref{eq:reduced-residual} and \eqref{eq:reduced-nonlinear}, the image
has norm at most \(C\varepsilon^6+CM^2\varepsilon^8\).
Taking \(M\) sufficiently large and then \(\varepsilon\) sufficiently
small, we obtain a contraction of the closed ball into itself
with Lipschitz constant at most \(CM\varepsilon^2\) by \eqref{eq:reduced-nonlinear-lip}.
For its fixed point \(\bar r\), \eqref{eq:reduced-H-pointwise}
gives the first estimate in \eqref{eq:reduced-pointwise-final}
and \(\bar\omega^\varepsilon\ge \bar\omega_{\mathrm{app}}^\varepsilon/2\). Subtracting the two equations gives
\[
 \varepsilon^2\sqrt{\bar\omega_{\mathrm{app}}^\varepsilon+\bar r}\,\bar r''
 =(b-\psi)\bar r'+2\bar r+\bar R
 -\varepsilon^2(\sqrt{\bar\omega_{\mathrm{app}}^\varepsilon+\bar r}-\sqrt{\bar\omega_{\mathrm{app}}^\varepsilon})(\bar\omega_{\mathrm{app}}^\varepsilon)'' .
\]
The right-hand side is \(O(\varepsilon^4)\) by
\eqref{eq:reduced-residual-pointwise} and \eqref{eq:wba-diff-small}.
It follows that the weighted second derivative is \(O(\varepsilon^2)\).
The equation also implies that \(\bar r''\) is continuous for \(\psi>0\).
\end{proof}

\section{The approximation for general data}
\label{sec:global-construction}

For general \(U,v_0\) the outer expansion still contains only even
powers of \(\varepsilon\). The cubic term of the inviscid profile and
the linear term of the order-\(\varepsilon^2\) outer profile can now
contribute to the inner expansion at order three.

\subsection{The outer profiles}

To follow the dividing streamline, put
\begin{equation}\label{eq:z-Dxi}
 z=\psi-\psi^\ast(\xi),\qquad
 \mathscr D_\xi=\partial_\xi+(\psi^\ast)'(\xi)\partial_\psi .
\end{equation}
Thus \(\mathscr D_\xi\) differentiates at fixed \(z\). Below the
streamline we also use \(s=-z\), with \(\partial_\psi=-\partial_s\).
Since
\(\xi(\psi^\ast)'=v_0-\psi^\ast\),
\begin{equation}\label{eq:T-adapted}
 \xi\partial_\xi+(v_0-\psi)\partial_\psi
 =\xi\mathscr D_\xi-z\partial_\psi .
\end{equation}
Let \(A(x)=\int_0^x v_0(r)\,\mathrm dr\) and \(K(r)=U(A^{-1}(r))^2\).
Below the dividing streamline, \eqref{eq:xistar}--\eqref{eq:wnminus}
give \(\omega_n^{0,-}=V^2-K(-\xi z)/\xi^2\). With \(c_2=-a^2/b^2\),
\begin{equation}\label{eq:global-cubic-coefficient}
\begin{aligned}
 \omega_n^{0,-}&=V^2+c_2z^2+c_3(\xi)z^3+O(\xi^2z^4),\\
 c_3(\xi)&=\xi\left(\frac{aU''(0)}{b^3}
                  -\frac{a^2v_0'(0)}{b^4}\right).
\end{aligned}
\end{equation}
Since diffusion carries a factor \(\varepsilon^2\), the odd outer
equations through order seven successively have zero source and data.
Let \(\Sigma_{2j}^\pm\) denote the coefficients in the expansion
\eqref{eq:sqrt-expand-revised} with \(\omega_n^{2j,\pm}\) in place of
\(\bar\omega_n^{2j,\pm}\). The four even corrections satisfy
\begin{equation}\label{eq:global-outer-hierarchy}
 (\xi\mathscr D_\xi-z\partial_\psi+2)\omega_n^{2j,\pm}
 =\sum_{\ell=0}^{j-1}\Sigma_{2\ell}^\pm
       \partial_{\psi\psi}\omega_n^{2j-2-2\ell,\pm}.
\end{equation}
Here \(1\le j\le4\). Above the streamline, \(\omega_n^{0,+}=V^2\)
is independent of \(\psi\), so we take all four corrections to be zero.
Write \(S_n^{2j}\) for the lower right-hand side. Along a
characteristic \(\xi z\) is constant, so the zero wall value gives
\begin{equation}\label{eq:outer-characteristic-formula}
 \omega_n^{2j,-}(\xi,\psi)
 =\int_{\xi^\ast/\xi}^1 u\,S_n^{2j}
       \left(\xi u,\psi^\ast(\xi u)+z/u\right)\,\mathrm du,\qquad
 \xi^\ast=A^{-1}(-\xi z).
\end{equation}
At fixed \(-b<z<0\) the lower limit tends to \(-z/b\).
The integral at \(\xi=0\) is precisely \eqref{eq:outer-integral-lower}
after the substitution \(s=-z/u\). Thus, successively,
\begin{equation}\label{eq:global-outer-exact-trace}
 \omega_n^{2j,\pm}(0,\psi)=\bar\omega_n^{2j,\pm}(\psi),
 \qquad 0\le j\le4 .
\end{equation}
It follows that \(\Sigma_{2j}^\pm(0,\psi)=\bar\Sigma_{2j}^\pm(\psi)\)
on each open branch. The next estimates justify passage to the limit
at the wall.

\begin{proposition}\label{prop:global-wall-residual}
On \(0\le\psi\le\psi_0<\nu_0/4\) the lower coefficients satisfy
\begin{equation}\label{eq:global-wall-factorization}
\begin{aligned}
 \omega_n^{0,-}&=\psi A_0,&
 \omega_n^{2,-}&=\psi^{3/2}A_2,&
 \omega_n^{4,-}&=\psi A_4,\\
 \omega_n^{6,-}&=\psi^{3/2}A_6,&
 \omega_n^{8,-}&=\psi A_8.
\end{aligned}
\end{equation}
Here \(A_0\ge c>0\) and \(A_{2j}\in C^{17-2j}\) jointly in
\((\xi,\psi)\), \(0\le j\le4\).
\end{proposition}

\begin{proof}
With the normal coordinate \(r\) as parameter, the characteristic
satisfies \(x'(r)=x(r)/(v_0(x(r))-r)\), \(x(\psi)=\xi\).
For a source \(F\) the solution with zero wall value is
\begin{equation}\label{eq:global-wall-characteristic}
 w(\xi,\psi)=\int_0^\psi
 \exp\left(-\int_r^\psi\frac{2\,\mathrm ds}{v_0(x(s))-s}\right)
 \frac{F(x(r),r)}{v_0(x(r))-r}\,\mathrm dr .
\end{equation}
Since \(v_0-r\ge3\nu_0/4\), the substitution \(r=\psi u\)
gives a smooth characteristic with bounded derivatives through order
eighteen. A source \(\psi^p f\), \(p=0,1/2\), gives \(\psi^{p+1}\)
times a factor of the same regularity as \(f\), by integration
against \(u^p\,\mathrm du\). The leading source \(2VU_x\) is \(C^{17}\)
and bounded below by \(2\kappa_0^2\).
Now
\[
 (\psi A)_{\psi\psi}=2A_\psi+\psi A_{\psi\psi},\qquad
 (\psi^{3/2}A)_{\psi\psi}
 =\psi^{-1/2}\left(\tfrac34 A+3\psi A_\psi+\psi^2 A_{\psi\psi}\right).
\]
In \eqref{eq:global-outer-hierarchy}, \(\Sigma_0^-,\Sigma_2^-,
\Sigma_4^-,\Sigma_6^-\) successively have factors
\(\sqrt\psi,\psi,\sqrt\psi,\psi\), by Taylor expansion of the
square root after extracting \(\sqrt\psi\). The four sources
therefore have factors \(\sqrt\psi,1,\sqrt\psi,1\) with respective
regularities \(C^{15},C^{13},C^{11},C^9\) after division.
This proves \eqref{eq:global-wall-factorization}.
\end{proof}

Near the dividing streamline put \(s=-z>0\). Two derivatives
of \(\omega_n^{0,-}\) give \(-K''(\xi s)\), constant along the
characteristic. We record the resulting expansion, proved in
Appendix~\ref{app:global-second-outer-remainder}.

\begin{proposition}\label{prop:global-second-outer-remainder}
The second coefficient is
\begin{equation}\label{eq:global-second-exact-Abel}
 \omega_n^{2,-}(\xi,\psi^\ast(\xi)-s)
 =-\frac{K''(\xi s)}{\xi^2}
   \int_{A^{-1}(\xi s)}^\xi
       \sqrt{U(\rho)^2-K(\xi s)}\,\mathrm d\rho .
\end{equation}
For a fixed sufficiently small \(s_0>0\), it has the expansion
\begin{equation}\label{eq:global-second-finite-remainder}
\begin{aligned}
 \omega_n^{2,-}(\xi,\psi^\ast(\xi)-s)
 &=\sum_{n=0}^6 b_n(\xi)s^n
       +\log s\sum_{n=2}^6\ell_n(\xi)s^n+E_2(\xi,s),\\
 |\partial_\xi^i\partial_s^kE_2(\xi,s)|
 &\le Cs^{7-k}(1+|\log s|),
 \qquad i\le6,\quad k\le10,\quad 0<s\le s_0 .
\end{aligned}
\end{equation}
The coefficients are bounded in \(C^6([0,X])\), and
\[
 b_0=c_2\Theta,\qquad b_1=-3c_3\Theta,\qquad
 \ell_2=-\frac{c_2^2}{a},\qquad c_3=\frac{K'''(0)}6\,\xi .
\]
The formula extends to \(\xi=0\) by continuity.
\end{proposition}

As in \eqref{eq:Lout-monomial}, transport of
\(d(\xi)s^p(\log s)^k\) replaces \(d\) by
\(\xi d'+(2-p)d\) and adds \(-kd(\xi)s^p(\log s)^{k-1}\).
In particular, two normal derivatives of \(s^2\log s\) and
\(s^3\log s\) at order two produce \(\log s\) and \(s\log s\)
terms at order four.
Since \((\log s)''=-s^{-2}\) and \((s\log s)''=s^{-1}\),
both poles can occur at order six.

\Needspace{19\baselineskip}
\begin{proposition}\label{prop:global-outer-finite-remainders}
As \(s\to 0\), the lower outer profiles admit expansions in
powers of \(s\) and \(\log s\) as in \eqref{eq:global-matching-table}.
At order zero we subtract \(V^2\). A power \(p\) at order \(2j\)
contributes to inner order \(2j+p\). The remainder \(E_{2j}\) satisfies
\[
 |\partial_\xi^i\partial_s^k E_{2j}|
 \le Cs^{m-k}(1+|\log s|)^q
\]
where \(\partial_\xi\) is taken at fixed \(s\) and the last column
gives the upper bounds on \(i,k\).
\begin{equation}\label{eq:global-matching-table}
\begin{array}{c|c|c|c|c|c}
 2j & p &\text{inner orders}&\text{max. log degree}&(m,q)&
       (i_{\max},k_{\max})\\ \hline
 0&2,\ldots,8&2,\ldots,8&0&(9,0)&(6,10)\\
 2&0,\ldots,6&2,\ldots,8&1&(7,1)&(6,10)\\
 4&0,\ldots,4&4,\ldots,8&2&(5,2)&(3,8)\\
 6&-2,\ldots,2&4,\ldots,8&3&(3,3)&(2,6)\\
 8&-4,\ldots,0&4,\ldots,8&3&(1,3)&(2,4)
\end{array}
\end{equation}
The coefficients have the stated tangential regularity up to
\(\xi=0\). At powers zero and one the logarithmic degrees at
orders four and six are at most one and two, respectively.
In signed powers of \(z\), the singular terms are
\begin{equation}\label{eq:global-pole-blocks}
\begin{aligned}
 \omega_n^{6,-}(\xi,\psi)
 ={}&p_{6,2}(\xi)z^{-2}+p_{6,1}(\xi)z^{-1}
 +O((1+|\log(-z)|)^2),\\
 \omega_n^{8,-}(\xi,\psi)
 ={}&p_{8,4}(\xi)z^{-4}+p_{8,3}(\xi)z^{-3}
 +p_{8,2,1}(\xi)z^{-2}\log(-z)
 +p_{8,2,0}(\xi)z^{-2}\\
 &+p_{8,1,1}(\xi)z^{-1}\log(-z)+p_{8,1,0}(\xi)z^{-1}\\
 &+O((1+|\log(-z)|)^3)
 \qquad(z\to0^-).
\end{aligned}
\end{equation}
At \(\xi=0\) the odd poles vanish, \(p_{6,2}(0)=a^5/(4b^4)\) and
\(p_{8,4}(0)=\bar p_{8,4}\), \(p_{8,2,k}(0)=\bar p_{8,2,k}\)
for \(k=0,1\), by \eqref{eq:six-pole-absorption} and
\eqref{eq:w8-pole-coefficients}.
\end{proposition}

\begin{proof}
The first two rows follow from the Taylor expansion of \(K(-\xi z)\)
and \eqref{eq:global-second-finite-remainder}. We derive the last
three rows in Appendix~\ref{app:global-outer-finite-remainders}.
Here we justify differentiation at the moving endpoint of the
integrals in that calculation.

We average the splitting point against a smooth probability density
supported in \((s_0/2,s_0)\). This leaves the sum unchanged and yields
an integral of the form
\[
 \int_0^1 u\,\zeta(s/u)S(\xi u,s/u)\,\mathrm du,
\]
where \(S\) is the source in distance coordinates and \(\zeta\)
equals one below \(s_0/2\) and zero above \(s_0\).
The complementary part is \(s^2 H(\xi s)\), with \(H\) of class
\(C^{13},C^{11},C^9\), respectively, by
\eqref{eq:global-wall-characteristic} and smooth dependence away
from the interface. These orders exceed \(i+k\) in the last three rows.

% Deferred (major comment 1): isolate the m=5 mixed derivative estimate for the fourth outer profile.
For \(m=5\) and \(m=3\) we subtract the Taylor polynomial in the first argument
through degree \(m-3\), as in Appendix~\ref{app:global-outer-finite-remainders}.
The Taylor terms integrate explicitly after \(r=s/u\). In the
remainder, \(i\) derivatives in \(\xi\) preserve the factor \(u^{m-2}\)
since each derivative supplies \(u\). We then differentiate \(k\) times
in \(s\) at fixed \(u\). Derivatives of \(\zeta\) are supported on \(u\asymp s\).
For a source error of order \(s^m(1+|\log s|)^{q-1}\) the resulting
bound is
\[
 Cs^{m-k}\int_{s/s_0}^1(1+|\log(s/u)|)^{q-1}\,\frac{\mathrm du}{u}
 \le Cs^{m-k}(1+|\log s|)^q .
\]
For each retained power \(p\le m-1\), the part removed from the
coefficient integral by \(1-\zeta\) is bounded after differentiation by
\[
 Cs^{p-k}\int_0^{2s/s_0}u^{m-1-p}(1+|\log(s/u)|)^q\,\mathrm du
 \le Cs^{m-k}.
\]
For \(m=1\) no Taylor subtraction is needed. The source error
contributes at most \(Cs^{1-k}(1+|\log s|)^3\) by direct integration,
and the last estimate holds with \(u^{1-p}\) in the integrand.
\end{proof}

\subsection{The inner profiles}

With \(\eta=z/\varepsilon\), \eqref{eq:T-adapted} and
\(\xi(V^2)'+2V^2=2UU_x/\xi\) give the equation for the correction
\(q\) to \(V^2\),
\[
 \mathcal L_\xi q=(\sqrt{V^2+q}-V)q_{\eta\eta},\qquad
 \mathcal L_\xi=\xi\partial_\xi-\eta\partial_\eta+2-V\partial_{\eta\eta}.
\]
We write the inner expansion as
\begin{equation}\label{eq:global-inner-series}
 W_0^{[8]}=V^2+\sum_{j=2}^8\varepsilon^j W_j,\qquad
 W_j=\sum_{k=0}^{\lfloor j/2\rfloor-1}
       (\log\varepsilon)^k\omega_p^{j,k}(\xi,\eta).
\end{equation}
For \(j=2,3\) we write \(W_j=\omega_p^j=\omega_p^{j,0}\)
and use \(\bar\omega_p^{2,0}=\bar\omega_p^2\) for the trace at order two.
Both profiles solve
\(\mathcal L_\xi W_j=0\). Since \(s=-z\), the first two terms
in \eqref{eq:global-second-finite-remainder} are
\(c_2\Theta+3c_3\Theta z\). Combining them with
\eqref{eq:global-cubic-coefficient} at \(z=\varepsilon\eta\)
gives the lower matching data
\[
 \varepsilon^2 c_2(\eta^2+\Theta)
 +\varepsilon^3 c_3(\eta^3+3\Theta\eta).
\]
Both profiles tend to zero as \(\eta\to+\infty\). We obtain
\begin{equation}\label{eq:global-wp3}
 W_2=c_2\int_\eta^\infty (y-\eta)^2\gamma_\Theta(y)\,\mathrm dy,\qquad
 W_3=-c_3\int_\eta^\infty (y-\eta)^3\gamma_\Theta(y)\,\mathrm dy .
\end{equation}
Indeed, in \(r=\xi\eta\), the equation \(\mathcal L_\xi W_j=0\)
becomes \(Q_\xi=\xi V Q_{rr}\) for \(Q=\xi^2 W_j\).
We convolve \(c_2 r^2\mathbf1_{\{r<0\}}\) and
\((c_3/\xi)r^3\mathbf1_{\{r<0\}}\) with the Gaussian of variance
\(\xi^2\Theta=2\int_0^\xi sV(s)\,\mathrm ds\). Here \(c_3/\xi\) is constant.
Rescaling yields \eqref{eq:global-wp3}, and the Gaussian moments
give the stated left tails up to exponentially small errors.
At \(\xi=0\) we recover \(\bar\omega_p^2\) and zero.

To determine the next five profiles, we expand \(\sqrt{V^2+q}-V\)
through \(q^3/(16V^5)\). In the following five equations
primes denote differentiation with respect to \(\eta\).
\begin{align}
 \mathcal L_\xi W_4&=\frac{W_2W_2''}{2V},\label{eq:global-wp4}\\
 \mathcal L_\xi W_5&=\frac{W_2W_3''+W_3W_2''}{2V},\label{eq:global-wp5}\\
 \mathcal L_\xi W_6&=\frac{W_2W_4''+W_3W_3''+W_4W_2''}{2V}
                 -\frac{W_2^2W_2''}{8V^3},\label{eq:global-wp6}\\
 \mathcal L_\xi W_7&=\frac{W_2W_5''+W_3W_4''+W_4W_3''+W_5W_2''}{2V}
 \notag\\*
 &\quad-\frac{W_2^2W_3''+2W_2W_3W_2''}{8V^3},\label{eq:global-wp7}\\
 \mathcal L_\xi W_8&=\frac{W_2W_6''+W_3W_5''+W_4W_4''+W_5W_3''+W_6W_2''}{2V}
 \notag\\*
 &\quad-\frac{W_2^2W_4''+2W_2W_3W_3''+(2W_2W_4+W_3^2)W_2''}{8V^3}
 +\frac{W_2^3W_2''}{16V^5}.\label{eq:global-wp8}
\end{align}
These identities hold coefficient by coefficient in \(\log\varepsilon\).
The highest logarithmic coefficient at each order solves a homogeneous
equation. Its left tail, including the constant term, is fixed by the
outer expansion. In fact, for every entry of \eqref{eq:global-matching-table},
\begin{equation}\label{eq:global-regular-transfer}
 \varepsilon^{2j}z^i(\log(-z))^k
 =\varepsilon^{2j+i}\eta^i
 \sum_{\ell=0}^k\binom{k}{\ell}
 (\log\varepsilon)^\ell(\log(-\eta))^{k-\ell}.
\end{equation}
Thus the odd powers \(z^5,z^3,z\) at outer orders \(0,2,4\)
enter \(W_5\), and \(z^7,z^5,z^3,z\) at orders \(0,2,4,6\)
enter \(W_7\). The even poles enter \(W_4,W_6\) as in
\eqref{eq:six-pole-absorption} and \eqref{eq:order8-pole-transfer},
with the coefficients of \eqref{eq:global-pole-blocks}. The odd poles give
\begin{equation}\label{eq:global-odd-pole-transfer}
\begin{aligned}
 W_5 &: \quad p_{6,1}\eta^{-1}+p_{8,3}\eta^{-3},\\
 W_7 &: \quad \eta^{-1}
 [p_{8,1,1}(\log\varepsilon+\log(-\eta))+p_{8,1,0}] .
\end{aligned}
\end{equation}

\begin{proposition}\label{prop:global-inner}
Let \(W_2,W_3\) be given by \eqref{eq:global-wp3}.
Equations \eqref{eq:global-wp4}--\eqref{eq:global-wp8} admit solutions
\(W_4,\ldots,W_8\) with the prescribed expansions
\eqref{eq:global-regular-transfer} as \(\eta\to-\infty\) and
Gaussian decay as \(\eta\to+\infty\). The coefficients satisfy
\begin{gather}
\label{eq:global-inner-exact-trace}
 \omega_p^{2j,k}(0,\eta)=\bar\omega_p^{2j,k}(\eta),
 \quad 1\le j\le4,\quad 0\le k\le j-1,\\
\label{eq:global-inner-odd-trace}
 \omega_p^3(0,\eta)=\omega_p^{5,k}(0,\eta)
 =\omega_p^{7,\ell}(0,\eta)=0,
 \qquad 0\le k\le1,\quad0\le\ell\le2.
\end{gather}
As \(\eta\to-\infty\), the last retained and first omitted powers of
\(\eta\) are given in the following table.
\[
\begin{array}{c|ccccc}
 \text{order}&4&5&6&7&8\\ \hline
 \text{lowest retained power}&-14&-13&-12&-11&-10\\
 \text{remainder power}&-16&-15&-14&-13&-12
\end{array}
\]
Only powers of the same parity as the order occur. The total degrees
in \(\log\varepsilon\) and \(\log(-\eta)\) are at most \(1,1,2,2,3\),
respectively. For each coefficient the remainder with exponent \(p\)
is bounded, after \(i\le2\) tangential and \(k\le7\) normal derivatives,
by \(C|\eta|^{p-k}(1+\log|\eta|)^3\) for \(\eta<-2\).
The same derivatives of the profiles are bounded on compact
sets and decay at a Gaussian rate for \(\eta>1\).
\end{proposition}

\begin{proof}
Fix a coefficient \(\omega_p^{j,k}\) in
\eqref{eq:global-wp4}--\eqref{eq:global-wp8} and denote its source by \(F\).
For the nonnegative powers we use the coefficients obtained from
\eqref{eq:outer-characteristic-formula}, including the Taylor terms
of \(V^2-K(-\xi z)/\xi^2\) at order zero. This fixes even the
homogeneous multiples of \(\xi^{p-2}\) for \(p\ge2\). Substitution
of \(z=\varepsilon\eta\) in \eqref{eq:global-outer-hierarchy} gives
the coefficient equations, since \(\varepsilon^2\partial_{\psi\psi}\)
preserves the total order \(2j+p\).

Let \(d_{n,\ell}\) and \(f_{n,\ell}\) denote the coefficients of
\(\eta^n(\log(-\eta))^\ell\) in \(\omega_p^{j,k}\) and \(F\), respectively.
For \(n<0\), comparison of coefficients gives
\begin{equation}\label{eq:global-finite-tail-equations}
\begin{aligned}
 \xi d_{n,\ell}'+(2-n)d_{n,\ell}
 ={}&f_{n,\ell}+(\ell+1)d_{n,\ell+1}\\
 &+V\bigl[(n+2)(n+1)d_{n+2,\ell}\\
 &\qquad{}+(2n+3)(\ell+1)d_{n+2,\ell+1}\\
 &\qquad{}+(\ell+2)(\ell+1)d_{n+2,\ell+2}\bigr].
\end{aligned}
\end{equation}
We start at \(n=-2\) for even orders and \(n=-1\) for odd orders,
decreasing \(n\) by two at each step. For each \(n\) we start with
the highest power of \(\log(-\eta)\). If \(g\) denotes the right-hand
side of \eqref{eq:global-finite-tail-equations}, the bounded solution is
\begin{equation}\label{eq:global-negative-tail-integral}
 d_{n,\ell}(\xi)=\int_0^1 u^{1-n}g(\xi u)\,\mathrm du.
\end{equation}
This preserves two tangential derivatives. The outer poles at orders
six and eight satisfy the same equations. Consider \(\omega_p^{5,0}\).
Here \(d_{1,1}\) is the coefficient of \(z\log(-z)\)
in \(\omega_n^{4,-}\) by \eqref{eq:global-regular-transfer}.
The source in \eqref{eq:global-wp5} has no negative powers as
\(\eta\to-\infty\), so \eqref{eq:global-finite-tail-equations} gives
\[
 \xi d_{-1,0}'+3d_{-1,0}=Vd_{1,1},\qquad
 \xi d_{-3,0}'+5d_{-3,0}=2Vd_{-1,0}.
\]
In \eqref{eq:global-outer-hierarchy}, differentiating \(z\log(-z)\)
and \(z^{-1}\) twice gives \(z^{-1}\) and \(2z^{-3}\), respectively.
Thus \(p_{6,1},p_{8,3}\) solve the same two equations, and
\eqref{eq:global-negative-tail-integral} gives the first line of
\eqref{eq:global-odd-pole-transfer}.

Let \(P\) be a smooth extension of the finite expansion on
\(\eta\le-2\) which vanishes for \(\eta\ge-1\), and put
\(G=F-\mathcal L_\xi P\). At orders four and five,
\eqref{eq:global-wp3} gives a polynomial left tail for \(F\) up to
a Gaussian error. In \(G\), however, \(VP_{\eta\eta}\) contributes
the powers \(-16\) and \(-15\), respectively, from the last retained
terms of \(P\).

At orders six through eight, \(F\) itself has inverse powers.
By \eqref{eq:global-finite-tail-equations} all powers through the
last retained one cancel in \(G\). Terms containing a lower-order
remainder have power at most \(-16\) at order six, \(-15\) at
order seven and \(-14\) at order eight. Indeed, the pairs
\((2,4)\), then \((2,5),(3,4)\), then \((2,6),(3,5),(4,4)\)
and the triple \((2,2,4)\) each carry two normal derivatives.
The next possible powers in \(G\) are therefore \(-14,-13,-12\),
respectively, by parity. For two tangential derivatives of \(G\), eliminate
\(\xi\partial_\xi P\) first by the coefficient equations.

With \(r=\xi\eta\) the analogue of \eqref{eq:reduced-Gaussian-inverse} is
\begin{equation}\label{eq:global-finite-profile-formula}
\begin{aligned}
 \omega_p^{j,k}(\xi,\eta)
 &=P(\xi,\eta)+\int_0^1 u\int_{\mathbb R}
 G\left(\xi u,\frac{\eta+y}{u}\right)\gamma_{h}(y)\,\mathrm dy\,\mathrm du,\\
 h&=\Theta(\xi)-u^2\Theta(\xi u)=2\int_u^1 rV(\xi r)\,\mathrm dr .
\end{aligned}
\end{equation}
Indeed, \(Q=\xi^2(\omega_p^{j,k}-P)(\xi,r/\xi)\) satisfies
\(Q_\xi-\xi VQ_{rr}=\xi G(\xi,r/\xi)\).
Start with zero data at \(\xi=d>0\). Since \(G\) is bounded and
the heat kernel has mass one, moving the starting time from \(d\)
to any \(d'\in(0,d)\) changes \(Q\) by at most
\(\|G\|_\infty d^2/2\) for \(\xi\ge d\).
Letting \(d\to 0\) and dividing by \(\xi^2\) gives
\eqref{eq:global-finite-profile-formula}. Changing the extension of
\(P\) changes the initial contribution by \(O(d^2)\), so the
profile is independent of the extension.

Since \(V\ge\kappa_0\), \(h\asymp 1-u^2\) and
\(|h_\xi|+|h_{\xi\xi}|\le Ch\), so
\(|\partial_\xi^i\gamma_h|\le C\gamma_{2h}\) for \(i\le2\).
The proof of \eqref{eq:reduced-Gaussian-inverse} now applies to each
differentiated integral. For a left remainder of power \(p<0\),
the region \(|y|\le|\eta|/2\) gives
\(u^{-k}|(\eta+y)/u|^{p-k}\le C u^{-p}|\eta|^{p-k}\)
up to logarithms. On the complement we use Gaussian decay, transferring
the normal derivatives to the kernel for \(u<1/2\).
Seven normal derivatives of the source in \eqref{eq:global-wp8}
require up to nine derivatives of \(W_6\) because of \(W_2W_6''\).
In turn, \eqref{eq:global-wp6} and \eqref{eq:global-wp7} contain
\(W_4''\) and \(W_5''\). We therefore apply these bounds through
normal order eleven for \(W_4,W_5\), nine for \(W_6,W_7\) and
seven for \(W_8\).

At \(\xi=0\) the variance becomes \(a(1-u^2)\).
The even equations and tails then give the profiles of
Section~\ref{sec:reduced} by \eqref{eq:reduced-Gaussian-inverse}.
Every odd source contains an earlier odd profile and the odd
matching data vanish there. This proves the trace identities.
\end{proof}

At order four the coefficient of \(s^0\log s\) solves \(\xi d'+2d=2V\ell_2\), by
\eqref{eq:global-outer-hierarchy}. Hence \(d=\ell_2\Theta\).
It follows from \eqref{eq:global-wp3} and \eqref{eq:global-regular-transfer}
that \(\omega_p^{4,1}=(\ell_2/c_2)W_2\). The logarithmic part of the
left tail of \(\omega_p^{4,0}\) is
\(\ell_2(\eta^2+\Theta)\log(-\eta)\). Using
\(\xi\Theta'+2\Theta=2V\) in \eqref{eq:global-finite-tail-equations}
gives the first three inverse powers
\begin{equation}\label{eq:global-fourth-inverse-tail}
 -\frac{\ell_2\Theta^2}{4}\eta^{-2}
 -\frac{\ell_2\Theta^3}{4}\eta^{-4}
 -\frac{5\ell_2\Theta^4}{8}\eta^{-6}.
\end{equation}
The coefficient of \(\eta^{-6}\) contains no logarithm. The first two
terms agree with the poles of the sixth- and eighth-order outer
profiles, respectively.

\subsection{Matching and the composite profile}

The first power of \(z\) omitted from the inviscid expansion is
\(z^9\), by \eqref{eq:global-matching-table}. The first inner term
missing from the outer expansion comes from \eqref{eq:global-fourth-inverse-tail}
and equals
\[
 -\frac{5\ell_2\Theta^4}{8}\varepsilon^4\eta^{-6}
 =-\frac{5\ell_2\Theta^4}{8}\varepsilon^{10}z^{-6}.
\]
Both terms are free of logarithms. To bound each by \(C\varepsilon^6\)
on \(|z|\asymp\varepsilon^\alpha\) for general data, we need
\(9\alpha\ge6\) and \(10-6\alpha\ge6\). Hence \(\alpha=2/3\).
Use \eqref{eq:trace-partition} with \(b\) replaced by \(\psi^\ast(\xi)\).
In particular, \(\chi_0=\chi(z/\delta_\varepsilon)=\chi(\varepsilon^{1/3}\eta)\)
as in \eqref{eq:second-composite-intro}. Put
\begin{equation}\label{eq:global-outer-sums-eight}
 W_-^{[8]}(\xi,\psi)
 :=\sum_{j=0}^4\varepsilon^{2j}\omega_n^{2j,-}(\xi,\psi),
 \qquad
 W_+^{[8]}(\xi,\psi):=V^2(\xi).
\end{equation}
With \(W_0^{[8]}\) given by \eqref{eq:global-inner-series}, set
\begin{equation}\label{eq:wa-def}
 \omega_{\mathrm{app}}^\varepsilon
 =\chi_- W_-^{[8]}(\xi,\psi)
 +\chi_0 W_0^{[8]}\left(\xi,\frac{z}{\varepsilon};\varepsilon\right)
 +\chi_+ W_+^{[8]}(\xi,\psi).
\end{equation}
The wall and far-field conditions hold exactly. By
\eqref{eq:global-outer-exact-trace} and
\eqref{eq:global-inner-exact-trace}--\eqref{eq:global-inner-odd-trace},
the three profiles and the partition reduce at \(\xi=0\) to those
of \eqref{eq:wba-def}. Hence
\begin{equation}\label{eq:global-composite-exact-trace}
 \omega_{\mathrm{app}}^\varepsilon(0,\psi)
 =\bar\omega_{\mathrm{app}}^\varepsilon(\psi).
\end{equation}

\begin{lemma}\label{lem:overlap-matching}
On \(\delta_\varepsilon\le\pm z\le2\delta_\varepsilon\),
\begin{equation}\label{eq:overlap-match-adapted}
 \left|\mathscr D_\xi^\alpha\partial_\psi^\beta
       (W_\pm^{[8]}-W_0^{[8]})\right|
 \le C\varepsilon^6\delta_\varepsilon^{-\beta},
 \qquad \alpha\le2,\quad\beta\le4,\quad\alpha+\beta\le4.
\end{equation}
\end{lemma}

\begin{proof}
On the lower strip the terms in \eqref{eq:global-matching-table}
cancel by \eqref{eq:global-regular-transfer}. The first omitted
outer terms are
\[
 \begin{array}{c|ccccc}
 \text{outer order}&0&2&4&6&8\\ \hline
 \text{first omitted power}&z^9&\varepsilon^2z^7&
          \varepsilon^4z^5&\varepsilon^6z^3&\varepsilon^8z
 \end{array}
\]
with logarithmic degrees at most \(0,1,2,3,3\), respectively.
On the strip their algebraic orders are
\[
 6,\quad 20/3,\quad22/3,\quad8,\quad26/3.
\]
By \eqref{eq:global-fourth-inverse-tail} and
\eqref{eq:global-odd-pole-transfer}, the first unmatched inverse
powers in \(W_4,\ldots,W_8\) give, respectively,
\[
 \varepsilon^{10}s^{-6},\quad
 \varepsilon^{10}s^{-5},\quad
 \varepsilon^{10}s^{-4},\quad
 \varepsilon^{10}s^{-3},\quad
 \varepsilon^{10}s^{-2},
\]
up to logarithms of degree at most three. These have the same
five orders as the regular terms above. Both terms of order six,
\(z^9\) and \(\varepsilon^4\eta^{-6}\), are free of logarithms.
Since \(|\eta|\asymp\varepsilon^{-1/3}\), each further decrease of
the power of \(\eta\) by two gains \(\varepsilon^{2/3}\).
By Proposition~\ref{prop:global-inner}, the remainders are of order
\(\varepsilon^{28/3}\) or smaller, up to logarithmic factors. Each normal
derivative introduces at most a factor \(C/\delta_\varepsilon\), and
\(\mathscr D_\xi\) differentiates at fixed \(z\). This proves
\eqref{eq:overlap-match-adapted} on the lower strip.
On the upper strip the corrections are Gaussian.
\end{proof}

In the stability estimates we use
\begin{equation}\label{eq:log-coordinate}
 t=\log\xi,\qquad
 \partial_t=\xi\partial_\xi,\qquad
 \Omega_X^{\log}:=(-\infty,\log X]\times(0,\infty).
\end{equation}
Consequently,
\begin{equation}\label{eq:log-adapted}
 \partial_t
 =\xi\mathscr D_\xi-\xi(\psi^\ast)'(\xi)\partial_\psi.
\end{equation}
For comparison with \eqref{eq:main-w2} write
\(\mathfrak G(\xi,\eta)=\int_\eta^\infty\gamma_{\Theta(\xi)}(y)\,\mathrm dy\)
and set
\begin{equation}\label{eq:Dmix-def}
 D_{\mathrm{mix}}^\varepsilon
 =\sqrt{\omega_n^0}\,\partial_{\psi\psi}\omega_n^0
 +\frac{2a^2V}{b^2}
   \left(\mathbf1_{\{z<0\}}-\mathfrak G(\xi,\eta)\right).
\end{equation}
By \eqref{eq:intro-Bpm} the sum extends continuously to \(z=0\)
with value \(-a^2V/b^2\).

\begin{lemma}[Structure and leading comparisons of the composite]
\label{lem:wa-struct}
Under Assumption~\ref{ass:main}, the composite \eqref{eq:wa-def}
satisfies, uniformly for sufficiently small \(\varepsilon\),
\begin{gather}
\label{eq:wa-struct1}
 c_0\psi\le\omega_{\mathrm{app}}^\varepsilon\le C_0\psi,
 \qquad 0<\psi<1,\\
\label{eq:wa-struct2}
 c_1\le\omega_{\mathrm{app}}^\varepsilon\le C_1,
 \qquad \psi\ge1.
\end{gather}
On any fixed region \(\psi\ge\psi_0>0\), for \(0\le i\le2\),
\begin{equation}\label{eq:wa-struct3}
 \|\mathscr D_\xi^i\omega_{\mathrm{app}}^\varepsilon\|_\infty
 +\|\mathscr D_\xi^i(\omega_{\mathrm{app}}^\varepsilon)_\psi\|_\infty
 +\|\sqrt{\omega_{\mathrm{app}}^\varepsilon}
      \mathscr D_\xi^i(\omega_{\mathrm{app}}^\varepsilon)_{\psi\psi}
                                                   \|_\infty\le C.
\end{equation}
On the full half-strip, with \(t=\log\xi\) differentiated at fixed
\(\psi\),
\begin{gather}
\label{eq:wa-ordinary-struct}
 \sum_{i=0}^2\varepsilon^i\left(
 \|\partial_t^i\omega_{\mathrm{app}}^\varepsilon\|_\infty
 +\|\partial_t^i(\omega_{\mathrm{app}}^\varepsilon)_\psi\|_\infty
 +\|\sqrt{\omega_{\mathrm{app}}^\varepsilon}
      \partial_t^i(\omega_{\mathrm{app}}^\varepsilon)_{\psi\psi}
                                      \|_\infty\right)\le C,\\
\label{eq:wa-struct4}
 \left\|\sqrt{\omega_{\mathrm{app}}^\varepsilon}\,\partial_\psi
 [\sqrt{\omega_{\mathrm{app}}^\varepsilon}
       (\omega_{\mathrm{app}}^\varepsilon)_{\psi\psi}]\right\|_\infty
 \le C\varepsilon^{-1}.
\end{gather}
The leading comparisons are
\begin{gather}
\label{eq:wa-leading-differences}
 \|\omega_{\mathrm{app}}^\varepsilon-\omega_n^0\|_\infty
 \le C\varepsilon^2,\qquad
 \|(\omega_{\mathrm{app}}^\varepsilon-\omega_n^0)_\psi\|_\infty
 +\|\partial_t(\omega_{\mathrm{app}}^\varepsilon-\omega_n^0)\|_\infty
 \le C\varepsilon,\\
\label{eq:wa-principal-second}
 \|\sqrt{\omega_{\mathrm{app}}^\varepsilon}
        (\omega_{\mathrm{app}}^\varepsilon)_{\psi\psi}
              -D_{\mathrm{mix}}^\varepsilon\|_\infty\le C\varepsilon.
\end{gather}
On a fixed wall interval, the first difference and its
derivative in \(t\) at fixed \(\psi\) are bounded by
\(C\varepsilon^2\psi\).
\end{lemma}

\begin{proof}
Near the wall, \eqref{eq:global-wall-factorization} gives
\(\omega_{\mathrm{app}}^\varepsilon=\psi B(\xi,\sqrt\psi)\),
where \(B\) is bounded below by a positive constant and
\(B-A_0=O(\varepsilon^2)\) with its first two
tangential derivatives and first three derivatives in \(r=\sqrt\psi\).
The identity
\[
 \sqrt{\omega_{\mathrm{app}}^\varepsilon}
 (\omega_{\mathrm{app}}^\varepsilon)_{\psi\psi}=\tfrac14\sqrt B(3B_r+rB_{rr})
\]
gives the wall bounds, including \eqref{eq:wa-struct4}. In this region
\(1-\mathfrak G\) is exponentially small.

Away from the wall, for \(\delta_\varepsilon\le s\le s_0\),
Proposition~\ref{prop:global-outer-finite-remainders} gives
\[
\begin{array}{c|cccc}
 j&2&4&6&8\\ \hline
 |\omega_n^{j,-}| & C & C(1+|\log s|)& Cs^{-2}& Cs^{-4}\\
 |\partial_\psi^2\omega_n^{j,-}|
 & C(1+|\log s|)&Cs^{-2}&Cs^{-4}&Cs^{-6}
\end{array}
\]
also after two derivatives at fixed \(s\). The first derivative of
\(\omega_n^{2,-}\) is bounded, and those of the other three
coefficients are \(O(s^{-1}),O(s^{-3}),O(s^{-5})\).
Each further normal derivative in the second row introduces at most a factor \(C/s\).
Multiplication by \(\varepsilon^j\) and summation give errors
\(O(\varepsilon^2),O(\varepsilon),O(\varepsilon)\) in the profile and
its first two normal derivatives. For \(s\ge s_0\) all corrections
are regular away from the wall. Above the layer \(W_+^{[8]}=V^2\).

For \(|z|\le2\delta_\varepsilon\), Proposition~\ref{prop:global-inner}
and \eqref{eq:global-wp3} yield, for \(i\le2,\ k\le4\),
\begin{equation}\label{eq:global-inner-local-size}
 |\partial_\xi^i\partial_\eta^k(W_0^{[8]}-V^2)|
 \le C\varepsilon^2\langle\eta\rangle^{2-k}.
\end{equation}
Indeed each order \(j\ge3\) contributes at most
\(C\varepsilon^j\langle\eta\rangle^{j-k}(1+|\log\varepsilon|)^3\)
and \(\varepsilon\langle\eta\rangle\le C\delta_\varepsilon\).
This proves positivity in the inner region. Together with the
outer estimates and the nonnegative partition it gives
\eqref{eq:wa-struct1}--\eqref{eq:wa-struct2}.

Subtract the Taylor terms of \(\omega_n^0\) in the layer.
The difference \(W_2-c_2\eta^2\mathbf1_{\{\eta<0\}}\) and its
first derivative are bounded. Subtraction of
\(c_3\eta^3\mathbf1_{\{\eta<0\}}\) from \(W_3\) leaves at most
linear growth and bounded first and second derivatives.
For \(4\le j\le8\) the highest remaining power is \(j-2\), by
\eqref{eq:global-matching-table}. Thus the error after \(k\le2\)
normal derivatives at order \(j\) is bounded by
\[
 C\varepsilon^{j-k}\langle\eta\rangle^{j-2-k}
 (1+|\log\varepsilon|)^3
 \le C\varepsilon^2\delta_\varepsilon^{j-2-k}(1+|\log\varepsilon|)^3 .
\]
The Taylor remainder is \(O(\delta_\varepsilon^{9-k})\).
These estimates hold at fixed \(z\) after a tangential derivative
as well. This proves \eqref{eq:wa-leading-differences} by
\eqref{eq:log-adapted}. In the second derivative the order-two
difference is \(2c_2(\mathfrak G-\mathbf1_{\{z<0\}})\).
By \eqref{eq:global-inner-local-size} and Gaussian decay, replacing
the factor \(\sqrt{\omega_{\mathrm{app}}^\varepsilon}\) in this term by
\(V\) introduces an error of order \(\varepsilon^2\).
The other errors are \(O(\varepsilon)\), giving \eqref{eq:wa-principal-second}.

On either strip, terms with a differentiated cutoff contain
a difference of profiles. After \(k\le4\) normal derivatives
they are bounded by \(C\varepsilon^6\delta_\varepsilon^{-k}\)
by \eqref{eq:overlap-match-adapted}, also with \(i\le2\)
derivatives at fixed \(z\) if \(i+k\le4\).
The comparisons therefore hold throughout the strips.
Off the wall the third and fourth normal derivatives of \(\omega_{\mathrm{app}}^\varepsilon\)
are \(O(\varepsilon^{-1})\) and \(O(\varepsilon^{-2})\) by
\eqref{eq:global-inner-local-size} and the outer bounds.
These estimates, with \eqref{eq:log-adapted}, give
\eqref{eq:wa-struct3}--\eqref{eq:wa-struct4}.
\end{proof}

\subsection{The residual}

The residual is
\begin{equation}\label{eq:global-residual-def}
 \mathcal R_{\mathrm{app}}
 =(\xi\partial_\xi+(v_0-\psi)\partial_\psi+2)\omega_{\mathrm{app}}^\varepsilon
 -\varepsilon^2\sqrt{\omega_{\mathrm{app}}^\varepsilon}
   (\omega_{\mathrm{app}}^\varepsilon)_{\psi\psi}-2UU_x/\xi .
\end{equation}
Its trace is \(\bar{\mathcal R}_{\mathrm{app}}\) by
\eqref{eq:global-composite-exact-trace}.

\begin{lemma}\label{lem:global-log-translation}
The residual satisfies
\begin{equation}\label{eq:global-residual-pointwise}
 \|\mathcal R_{\mathrm{app}}\|_{L^\infty(\Omega_X)}
 \le C\varepsilon^6 .
\end{equation}
On the wall interval of Proposition~\ref{prop:global-wall-residual},
with \(0<\psi_0<\nu_0/4\),
\begin{equation}\label{eq:global-wall-residual-pointwise}
 |\partial_\xi^i\mathcal R_{\mathrm{app}}|\le C\varepsilon^{10},
 \qquad 0\le i\le2
\end{equation}
at fixed \(\psi\). Away from this interval, for \(i+k\le2\),
\begin{equation}\label{eq:global-log-translation-input}
 \sup_{0\le\xi\le X}
 \|\mathscr D_\xi^i\partial_\psi^k\mathcal R_{\mathrm{app}}\|_{L^2(\psi\ge\psi_0)}
 \le C\varepsilon^{19/3}\delta_\varepsilon^{-k}.
\end{equation}
\end{lemma}

\begin{proof}
Write \(R_\nu\) for the residual of \(W_\nu=W_\nu^{[8]}\),
\(\nu=-,0,+\). We first eliminate the transport terms by the
profile equations and then differentiate the resulting identities.
Thus two tangential derivatives of the residual require only two
tangential derivatives of the profiles.

\emph{Outer regions.}
We have \(R_+=0\). Summing
\eqref{eq:global-outer-hierarchy} gives
\[
 R_- = \varepsilon^2\left(
 \sum_{\substack{j,\ell\ge0\\j+\ell\le3}} \varepsilon^{2(j+\ell)}
 \Sigma_{2\ell}^-\partial_{\psi\psi}\omega_n^{2j,-}
 -\sqrt{W_-}(W_-)_{\psi\psi}\right).
\]
The sum is the Taylor polynomial of degree three in \(\varepsilon^2\)
of \(\sqrt{W_-}(W_-)_{\psi\psi}\). Near the wall \(\chi_-=1\) since \(\psi^\ast\ge\nu_0\).
By \eqref{eq:global-wall-factorization},
\[
 W_-=\psi B,\qquad
 B=A_0+\varepsilon^2\sqrt\psi A_2+\varepsilon^4 A_4+\varepsilon^6\sqrt\psi A_6+\varepsilon^8 A_8 .
\]
For small \(\varepsilon^2\), \(B\ge c>0\). The identity
\(\sqrt{W_-}(W_-)_{\psi\psi}=\sqrt B(3B_r+rB_{rr})/4\),
\(r=\sqrt\psi\), bounds the first four derivatives of this product
with respect to \(\varepsilon^2\), even after two \(\xi\)-derivatives.
Taylor's formula gives \eqref{eq:global-wall-residual-pointwise}.
Away from both the
wall and the interface the same Taylor expansion gives
\(O(\varepsilon^{10})\) with all derivatives of total order at most two.

On \(\delta_\varepsilon\le s\le s_0\) we expand in \(\varepsilon^2/s^2\) as in
\eqref{eq:lower-outer-pure-residual}. By \eqref{eq:global-matching-table},
for \(1\le j\le4\) the coefficients \(s^{2j}\omega_n^{2j,-}\)
are \(O(s^2)\), while \(s^{2j}\partial_{\psi\psi}\omega_n^{2j,-}\)
are bounded. For \(j=4\) the latter is \(O(s^2)\) as well,
since the \(z^{-4}\) pole in \eqref{eq:global-pole-blocks} has no
logarithm. After \(i\) derivatives at fixed \(s\) and \(k\) normal
derivatives these bounds hold with an additional factor \(Cs^{-k}\)
for \(i+k\le2\). Since \(\varepsilon^2/s^2\le\varepsilon^{2/3}\), the terms
of degree four and higher sum to \(O(s^2(\varepsilon^2/s^2)^4)\) with the same derivative
bounds. Thus \(|\mathscr D_\xi^i\partial_\psi^k(\chi_-R_-)|
\le C\varepsilon^{10}s^{-6-k}\), and
\[
 \varepsilon^{10}\delta_\varepsilon^{-6}=\varepsilon^6,\qquad
 \varepsilon^{10}\left(\int_{\delta_\varepsilon}^{s_0}s^{-12}\,\mathrm ds\right)^{1/2}
 \le C\varepsilon^{19/3}.
\]

\emph{Inner region.}
For \(q=W_0-V^2\), the profiles \eqref{eq:global-wp3} and
equations \eqref{eq:global-wp4}--\eqref{eq:global-wp8} cancel
all terms through order eight in
\(\mathcal L_\xi q-(q/(2V)-q^2/(8V^3)+q^3/(16V^5))q_{\eta\eta}\).
Each remaining product of
degree \(n\ge9\) contains at most four factors and already has
two \(\eta\)-derivatives. For \(i+k\le2\) its
\(\mathscr D_\xi^i\partial_\psi^k\) derivative is bounded by
\[
 C\varepsilon^{n-k}\langle\eta\rangle^{n-2-k}
 (1+|\log\varepsilon|)^{12}
 \le C\varepsilon^{20/3}\delta_\varepsilon^{-k}
 (1+|\log\varepsilon|)^{12}.
\]
Here \(\langle\eta\rangle\le C\varepsilon^{-1/3}\) and each factor
has logarithmic degree at most three.
The Taylor remainder is \(q^4 h(V,q)q_{\eta\eta}\) with \(h\) smooth
for \(|q|\le V^2/2\). By \eqref{eq:global-inner-local-size} the same derivatives of this remainder are bounded by
\(C\varepsilon^{10-k}\langle\eta\rangle^{8-k}
\le C\varepsilon^{22/3}\delta_\varepsilon^{-k}\).
Multiplication by \(\chi_0\) preserves these bounds. The support
has length \(4\delta_\varepsilon\), so the spatial norm is at most
\(C\varepsilon^7(1+|\log\varepsilon|)^{12}\delta_\varepsilon^{-k}\).

\emph{Transition strips.}
On either strip put \(\Delta_\pm=W_\pm-W_0\).
Since \(\mathscr D_\xi\chi_\pm=0\), \eqref{eq:T-adapted} gives
\((\xi\partial_\xi+(v_0-\psi)\partial_\psi)\chi_\pm=-z(\chi_\pm)_\psi\).
As in \eqref{eq:trace-residual-decomposition},
\begin{equation}\label{eq:global-gluing-commutator}
\begin{aligned}
 \mathcal R_{\mathrm{app}}-\sum_\nu\chi_\nu R_\nu
 ={}&-z(\chi_\pm)_\psi\Delta_\pm\\
 &-\varepsilon^2\sqrt{\omega_{\mathrm{app}}^\varepsilon}\,[2(\chi_\pm)_\psi(\Delta_\pm)_\psi
                         +(\chi_\pm)_{\psi\psi}\Delta_\pm]\\
 &-\varepsilon^2\sum_\nu\chi_\nu
       \frac{\omega_{\mathrm{app}}^\varepsilon-W_\nu}
            {\sqrt{\omega_{\mathrm{app}}^\varepsilon}+\sqrt{W_\nu}}(W_\nu)_{\psi\psi}.
\end{aligned}
\end{equation}
The denominators are bounded below. On the strips,
\(|\mathscr D_\xi^i\partial_\psi^k(W_\nu)_{\psi\psi}|
\le C\delta_\varepsilon^{-k}\) by the differentiated outer bounds and
\eqref{eq:global-inner-local-size}, since
\(\varepsilon\langle\eta\rangle\asymp\delta_\varepsilon\).
By \eqref{eq:overlap-match-adapted}, the three terms on the right of
\eqref{eq:global-gluing-commutator} are bounded after differentiation by
\[
 C\delta_\varepsilon^{-k}
 \bigl(\varepsilon^6,\ \varepsilon^8\delta_\varepsilon^{-2},\ \varepsilon^8\bigr),
 \qquad i+k\le2,
\]
respectively. Multiplying by \(\delta_\varepsilon^{1/2}\) gives
\eqref{eq:global-log-translation-input}, since
\(\varepsilon^6\delta_\varepsilon^{1/2}=\varepsilon^{19/3}\).
\end{proof}

\begin{proposition}\label{prop:global-residual}
The composite \eqref{eq:wa-def} satisfies
\begin{equation}\label{eq:global-residual}
\begin{aligned}
 &\sum_{j=0}^3
 \left\|(\bar\omega_{\mathrm{app}}^\varepsilon)^{-1/4}
 \bar{\mathcal R}_{\mathrm{app}}\langle\psi\rangle^j\right\|_{L^2_\psi}\\
 &+\sum_{m=0}^2\sum_{j=0}^{3-m}\varepsilon^m
 \left\|(\omega_{\mathrm{app}}^\varepsilon)^{-1/4}
 \partial_t^m(\mathcal R_{\mathrm{app}}-\bar{\mathcal R}_{\mathrm{app}})
 \langle\psi\rangle^j\right\|_{L^2_{t,\psi}(\Omega_X^{\log})}
 \le C\varepsilon^6.
\end{aligned}
\end{equation}
The first sum is bounded by \(C\varepsilon^{19/3}\) and the full
left-hand side by \(C\varepsilon^{19/3}\sqrt{1+|\log\varepsilon|}\).
\end{proposition}

\begin{proof}
The estimate of the first sum follows from the proof of
Proposition~\ref{prop:reduced-residual}. To estimate the difference
from the stagnation trace, write \(R=\mathcal R_{\mathrm{app}}\). Near the wall,
\eqref{eq:global-wall-residual-pointwise} gives
\(|\partial_t^m(R-\bar R)|\le C_X\xi\varepsilon^{10}\) for \(m\le2\).
Since \(\xi^2\psi^{-1/2}\) is integrable against \(\mathrm d\psi\,\mathrm d\xi/\xi\)
there, the wall contributes \(O(\varepsilon^{10})\).

On \(\psi\ge\psi_0\) the weights are bounded on the support.
At fixed \(\psi\), \eqref{eq:log-adapted} and
\eqref{eq:global-log-translation-input} give
\[
 \|\partial_\xi^i R\|_{L^2(\psi\ge\psi_0)}
 \le C\varepsilon^{19/3}\delta_\varepsilon^{-i},\qquad i=0,1,2 .
\]
In particular, the second derivative contains
\(-2(\psi^\ast)'\mathscr D_\xi R_\psi-(\psi^\ast)''R_\psi+
((\psi^\ast)')^2 R_{\psi\psi}\) in addition to \(\mathscr D_\xi^2R\).
For \(\xi\le\delta_\varepsilon\), integrate the first derivative
from zero at fixed \(\psi\) and use
\(\partial_t^2=\xi\partial_\xi+\xi^2\partial_{\xi\xi}\). All three
terms in the time norm then have spatial bound
\(C\varepsilon^{19/3}\xi/\delta_\varepsilon\).
For \(\xi\ge\delta_\varepsilon\), use
\(\varepsilon/\delta_\varepsilon\le1\) and the factors \(\varepsilon^m\).
The squared norm is therefore at most
\[
 C\varepsilon^{38/3}\left(
 \int_0^{\delta_\varepsilon}\frac{\xi^2}{\delta_\varepsilon^2}\,
                   \frac{\mathrm d\xi}{\xi}
 +\int_{\delta_\varepsilon}^X\frac{\mathrm d\xi}{\xi}\right)
 \le C_X\varepsilon^{38/3}(1+|\log\varepsilon|).
\]
Taking the square root proves \eqref{eq:global-residual}.
\end{proof}

\section{Stability for general data}
\label{sec:stability}

Set \(t=\log\xi\) at fixed \(\psi\) and write \(R=\mathcal R_{\mathrm{app}}\).
By \eqref{eq:global-composite-exact-trace}, the remainder
\(r=r^\varepsilon=\omega^\varepsilon-\omega_{\mathrm{app}}^\varepsilon\) must
tend to the remainder \(\bar r\) of Proposition~\ref{thm:reduced-main}
as \(t\to-\infty\). Subtracting the equation for the approximate
solution from \eqref{eq:omega}, we obtain
\begin{equation}\label{eq:error-full}
 r_t+(v_0-\psi)r_\psi+2r-\varepsilon^2\sqrt{\omega_{\mathrm{app}}^\varepsilon}\,r_{\psi\psi}
 -\varepsilon^2\frac{(\omega_{\mathrm{app}}^\varepsilon)_{\psi\psi}}{2\sqrt{\omega_{\mathrm{app}}^\varepsilon}}r=F(r)
\end{equation}
with \(r(t,0)=r(t,\infty)=0\). The expression for \(F\) is
\eqref{eq:reduced-F} with \(\bar\omega_{\mathrm{app}}^\varepsilon,\bar R\)
replaced by \(\omega_{\mathrm{app}}^\varepsilon,R\). Denote the spatial
terms on the left by \(L(t)r\). A bar denotes evaluation at \(\xi=0\),
so \(\bar L\bar r=\bar F(\bar r)\) by \eqref{eq:reduced-error}.

We use the spatial norms \(X_j\) of \eqref{eq:X-def} and set
\(\|G\|_{Z_j}=\|\rho^{-1/4}G\langle\psi\rangle^j\|_{L^2_\psi}\).
By \eqref{eq:wa-struct1}--\eqref{eq:wa-struct2}, \(\omega_{\mathrm{app}}^\varepsilon\) and \(\rho\)
are uniformly comparable. On a time interval \(I\) set
\begin{equation}\label{eq:Y-def}
 \|u\|_{\mathcal Y(I)}=\sum_{m=0}^2\sum_{j=0}^{3-m}
 \varepsilon^m\|\partial_t^m u\|_{L^2(I;X_j)},\qquad
 \|G\|_{\mathcal Z(I)}=\sum_{m=0}^2\sum_{j=0}^{3-m}
 \varepsilon^m\|\partial_t^m G\|_{L^2(I;Z_j)}.
\end{equation}
Write \(I_T=(T-1,T]\) for \(T\le\log X\). We shall use
\begin{equation}\label{eq:global-energy-time-coefficients}
 \|\partial_\xi^i(\omega_{\mathrm{app}}^\varepsilon/\rho)\|_\infty+
 \varepsilon^i\|\sqrt\rho\,\partial_\xi^i (\omega_{\mathrm{app}}^\varepsilon)_{\psi\psi}\|_\infty
 \le C,\qquad 0\le i\le2 ,
\end{equation}
at fixed \(\psi\). Near zero this follows from
\eqref{eq:global-wall-factorization}. Elsewhere we use
\(\partial_\xi=\mathscr D_\xi-(\psi^\ast)'\partial_\psi\) as in
Lemma~\ref{lem:wa-struct}. By \eqref{eq:global-inner-local-size}
and the outer estimates, each normal derivative beyond the second
introduces at most a factor \(C/\varepsilon\). Derivatives of the cutoff
contribute at most \(C\varepsilon^6\delta_\varepsilon^{-2-i}\) to
\(\partial_\xi^i (\omega_{\mathrm{app}}^\varepsilon)_{\psi\psi}\) by \eqref{eq:overlap-match-adapted}.

\begin{proposition}\label{prop:global-spatial-graph}
Let \(u\) solve \(u_t+L(t)u=G\) with \(u(t,0)=u(t,\infty)=0\).
Suppose that \(u\in\mathcal Y(I)\) for every bounded time interval
\(I\subset(-\infty,\log X]\) and that \(u\) is independent of \(t\)
for \(t\le-M\). Then, uniformly in \(M\) and \(T\le\log X\),
\begin{equation}\label{eq:global-spatial-graph}
 \sup_{S\le T}\|u\|_{\mathcal Y(I_S)}
 \le C\sup_{S\le T}\|G\|_{\mathcal Z(I_S)} .
\end{equation}
\end{proposition}

\begin{proof}
Fix \(S\le T\). We use the multipliers of Proposition~\ref{prop:reduced-linear}
with the time weight \(e^{2c(t-S)}\) on \((-\infty,S]\), for small \(c>0\).
The time boundary terms at \(-\infty\) vanish since \(u\) is constant
in time there.

For \(H=u/\omega_{\mathrm{app}}^\varepsilon\), the analogue of \eqref{eq:reduced-H} is
\begin{equation}\label{eq:H-full}
\begin{aligned}
 &\omega_{\mathrm{app}}^\varepsilon H_t+
 \bigl((v_0-\psi)\omega_{\mathrm{app}}^\varepsilon
 -2\varepsilon^2\sqrt{\omega_{\mathrm{app}}^\varepsilon}\,
 (\omega_{\mathrm{app}}^\varepsilon)_\psi\bigr)H_\psi\\
 &\quad{}-\varepsilon^2(\omega_{\mathrm{app}}^\varepsilon)^{3/2}H_{\psi\psi}
 +\left(\frac{2UU_x}{\xi}+R-\frac{\varepsilon^2}2
 \sqrt{\omega_{\mathrm{app}}^\varepsilon}\,
 (\omega_{\mathrm{app}}^\varepsilon)_{\psi\psi}\right)H=G .
\end{aligned}
\end{equation}
We multiply \eqref{eq:H-full} by \(\mu H\), with \(\mu\) as in
Section~\ref{sec:reduced-stability}, and integrate in \(\psi\).
The time derivative contributes
\[
 \int\mu \omega_{\mathrm{app}}^\varepsilon H_tH=\tfrac12\frac{\mathrm d}{\mathrm dt}\int\mu \omega_{\mathrm{app}}^\varepsilon H^2
                    -\tfrac12\int\mu (\omega_{\mathrm{app}}^\varepsilon)_t H^2 .
\]
After integration by parts in \(\psi\), the last term combines
with the derivative of the profile in the transport term. In the
coefficient of \(\mu H^2\) we thus obtain
\[
 -\tfrac12\bigl((\omega_{\mathrm{app}}^\varepsilon)_t
 +(v_0-\psi)(\omega_{\mathrm{app}}^\varepsilon)_\psi\bigr)
 =\omega_{\mathrm{app}}^\varepsilon-\frac{UU_x}{\xi}
 -\frac{R}{2}-\frac{\varepsilon^2}{2}\sqrt{\omega_{\mathrm{app}}^\varepsilon}
 (\omega_{\mathrm{app}}^\varepsilon)_{\psi\psi}
\]
by \eqref{eq:global-residual-def}. We recover the coefficient in
\eqref{eq:reduced-energy-coefficient} with the stagnation profiles
and \(a^2,b\) replaced by their counterparts at \(\xi\) and
\(UU_x/\xi,v_0\), respectively. Integration against the time weight
subtracts \(c\omega_{\mathrm{app}}^\varepsilon\) from this coefficient.
By \(UU_x/\xi\ge\kappa_0^2\), \eqref{eq:wa-ordinary-struct} and
\eqref{eq:global-residual-pointwise}, the resulting coefficient is at least
\[
 \tfrac12\kappa_0^2+\varepsilon^2|(\omega_{\mathrm{app}}^\varepsilon)_\psi|^2/(8\sqrt{\omega_{\mathrm{app}}^\varepsilon})
\]
for large \(L_0\) and small \(c,\varepsilon\).
Writing \(\|\cdot\|_*\) for the \(L^2\) norm with measure
\(e^{2c(t-S)}\mu\,\mathrm dt\,\mathrm d\psi\) on \(t\le S\), we obtain
\begin{equation}\label{eq:global-ratio-energy}
 \|H\|_*+\varepsilon\|(\omega_{\mathrm{app}}^\varepsilon)^{-1/4}(\omega_{\mathrm{app}}^\varepsilon)_\psi H\|_*
 +\varepsilon\|(\omega_{\mathrm{app}}^\varepsilon)^{-1/4}u_\psi\|_*\le C\|(\omega_{\mathrm{app}}^\varepsilon)^{-1/4}G\|_* .
\end{equation}

For the second multiplier, \(-\varepsilon^2(\mu u_\psi)_\psi\), the
only term in addition to those in \eqref{eq:reduced-second-energy} is
\[
 -\varepsilon^2\int u_t(\mu u_\psi)_\psi
 =\tfrac{\varepsilon^2}2\frac{\mathrm d}{\mathrm dt}\int\mu u_\psi^2 .
\]
The coefficient of \(\varepsilon^2\mu u_\psi^2\) becomes
\(3/2-j(v_0-\psi)/(L_0+\psi)-c\ge1/2\).
The wall term is \(\varepsilon^2v_0|u_\psi(t,0)|^2/2\ge0\).
Since \((\omega_{\mathrm{app}}^\varepsilon)_\psi\) is uniformly positive near zero by
\eqref{eq:global-wall-factorization}, we use \eqref{eq:global-ratio-energy}
to estimate \(Q\) as in Proposition~\ref{prop:reduced-linear}. Hence
\(\varepsilon^2\|(\omega_{\mathrm{app}}^\varepsilon)^{1/4}u_{\psi\psi}\|_*\le C\|(\omega_{\mathrm{app}}^\varepsilon)^{-1/4}G\|_*\).

For \(u_t\) and \(u_{tt}\) the respective right-hand sides are
\[
 G_t-L_tu,\qquad G_{tt}-2L_tu_t-L_{tt}u .
\]
By \eqref{eq:global-energy-time-coefficients}, for \(k=1,2\),
\[
 (\omega_{\mathrm{app}}^\varepsilon)^{-1/4}|\varepsilon^k(\partial_t^k L)f|
 \le C\bigl(\varepsilon\rho^{-1/4}|f_\psi|
 +\varepsilon^2\rho^{1/4}|f_{\psi\psi}|
 +\varepsilon^2\rho^{-5/4}|f|\bigr).
\]
Hardy's inequality \eqref{eq:hardy-app} controls the last term.
Thus, when we apply the preceding two estimates successively to
\(\varepsilon u_t\) and \(\varepsilon^2u_{tt}\), the commutators are
controlled by lower time derivatives with the same spatial weight.
Backward time differences justify these calculations, since the
coefficient differences obey the same bounds and a shift by \(\tau\)
enlarges the weighted norm by at most \(e^{c\tau}\).
Restricting the left-hand sides to \(I_S\) and summing over \(m,j\)
as in \eqref{eq:Y-def} gives
\[
 \|u\|_{\mathcal Y(I_S)}^2\le C\sum_{k\ge0} e^{-2ck}\|G\|_{\mathcal Z(I_{S-k})}^2 .
\]
Since the geometric series converges, taking the supremum over \(S\le T\) proves \eqref{eq:global-spatial-graph}.
\end{proof}

For Hilbert-valued \(g\) on a unit interval \(I\), integrate
\((\|g\|^2)'=2(g,g_t)\) from a point where \(\|g\|^2\) is at most
its mean to obtain
\begin{equation}\label{eq:time-interpolation}
 \sup_I\|g\|\le C\varepsilon^{-1/2}
 \bigl(\|g\|_{L^2(I)}+\varepsilon\|g_t\|_{L^2(I)}\bigr).
\end{equation}
We apply \eqref{eq:time-interpolation} to \(\varepsilon^m\partial_t^m u\)
in \(X_1\) with the equivalent Hilbert norm. By
\eqref{eq:reduced-H-pointwise}, taking the suprema over
\(I\times(0,\infty)\), we obtain
\begin{equation}\label{eq:global-pointwise}
 \varepsilon^m\left(\|\partial_t^m u/\rho\|_\infty+
 \|(1+\psi)\partial_t^m u_\psi\|_\infty\right)
 \le C\varepsilon^{-2}\|u\|_{\mathcal Y(I)},\qquad m=0,1 .
\end{equation}
For \(\|u\|_{\mathcal Y(I)}+\|v\|_{\mathcal Y(I)}\le C_*\varepsilon^6\) we claim that
\begin{equation}\label{eq:global-nonlinear-Lipschitz}
 \|F(u)-F(v)\|_{\mathcal Z(I)}
 \le C\varepsilon^{-5}(\|u\|_{\mathcal Y(I)}+\|v\|_{\mathcal Y(I)})\|u-v\|_{\mathcal Y(I)}.
\end{equation}

As in \eqref{eq:reduced-rational}, we rationalize the square roots
in \(F(u)\) and write \(H_u=u/\omega_{\mathrm{app}}^\varepsilon\).
By \eqref{eq:global-energy-time-coefficients}, the first two scaled
time derivatives of \((\omega_{\mathrm{app}}^\varepsilon/\rho)^{\pm1}\)
and \(\sqrt{\omega_{\mathrm{app}}^\varepsilon}(\omega_{\mathrm{app}}^\varepsilon)_{\psi\psi}\)
are bounded. Thus \eqref{eq:global-pointwise} and
\eqref{eq:reduced-H-pointwise} applied to \(\varepsilon^2u_{tt}\) give
\[
 \|H_u\|_\infty+\|\varepsilon\partial_t H_u\|_\infty
 +\|\varepsilon^2\partial_t^2 H_u\|_{L^2_tL^\infty_\psi}
 \le C\varepsilon^{-2}\|u\|_{\mathcal Y(I)} .
\]
For \(P(h)=h/(1+\sqrt{1+h})^k\), \(k=1,2\),
\[
 \varepsilon^2\partial_t^2 P(H_u)
 =P'(H_u)\varepsilon^2\partial_t^2H_u
  +P''(H_u)(\varepsilon\partial_t H_u)^2 .
\]
In comparing the first terms for \(u\) and \(v\), we use
\[
\begin{aligned}
 &\|[P'(H_u)-P'(H_v)]\varepsilon^2\partial_t^2H_v\|_{L^2_tL^\infty_\psi}\\
 &\qquad\le C\varepsilon^{-4}\|u-v\|_{\mathcal Y(I)}\|v\|_{\mathcal Y(I)}
 \le C\varepsilon^2\|u-v\|_{\mathcal Y(I)} .
\end{aligned}
\]
For the second terms we factor the difference of squares and use
the bounds on \(P''\) and \(P'''\) on \([-1/2,1/2]\). Thus the same
three norms as for \(H_u\), applied to \(P(H_u)-P(H_v)\), are bounded
by \(C\varepsilon^{-2}\|u-v\|_{\mathcal Y(I)}\). Taking \(v=0\) gives
the corresponding bounds for \(P(H_u)\).

The linear factors are
\(\varepsilon^2(\omega_{\mathrm{app}}^\varepsilon)^{1/4}u_{\psi\psi}\)
and \(\varepsilon(\omega_{\mathrm{app}}^\varepsilon)^{-1/4}H_u\).
By \eqref{eq:hardy-app} and \eqref{eq:global-energy-time-coefficients},
after applying \(\langle\psi\rangle^j\varepsilon^m\partial_t^m\) their
\(L^2_{t,\psi}\) norms are bounded by \(C\|u\|_{\mathcal Y(I)}\)
for \(m+j\le3,\ m\le2\).
When both derivatives fall on \(P\), we have \(j\le1\), so
\eqref{eq:time-interpolation} bounds the other weighted factor in
\(L^\infty_t L^2_\psi\) by \(C\varepsilon^{-1/2}\|u\|_{\mathcal Y(I)}\).
Pairing it with the \(L^2_tL^\infty_\psi\) bound above gives
\eqref{eq:global-nonlinear-Lipschitz} by the product rule.

\begin{theorem}\label{thm:global-main}
Under Assumption~\ref{ass:main}, for sufficiently small \(\varepsilon\),
problem \eqref{eq:omega}--\eqref{eq:omega-bc} admits a solution
\(\omega^\varepsilon=\omega_{\mathrm{app}}^\varepsilon+r^\varepsilon\) with stagnation trace
\(\bar\omega^\varepsilon\) from Proposition~\ref{thm:reduced-main}.
The solution is positive for \(\psi>0\) and classical in the open
half-strip. Moreover,
\begin{equation}\label{eq:Y-bound-main}
 \|r^\varepsilon\|_{\mathcal Y_\varepsilon}
 :=\|\bar r\|_{\mathcal X_\varepsilon}
 +\|r^\varepsilon-\bar r\|_{\mathcal Y((-\infty,\log X])}\le C\varepsilon^6,
\end{equation}
and, uniformly for \(t\le\log X\),
\begin{gather}
\label{eq:omega-linfty-main}
 \|r^\varepsilon/\omega_{\mathrm{app}}^\varepsilon\|_{L^\infty(0<\psi<1)}\le C\varepsilon^4,\qquad
 \|(1+\psi)r^\varepsilon_\psi\|_\infty\le C\varepsilon^3,\\
\label{eq:omega-derivative-main}
 \|\sqrt{\omega_{\mathrm{app}}^\varepsilon}\,r^\varepsilon_{\psi\psi}\|_\infty\le C\varepsilon .
\end{gather}
\end{theorem}

\begin{proof}
We first estimate the source \(F(\bar r)-L(t)\bar r\)
in the equation for \(r-\bar r\).
By \eqref{eq:reduced-linear}, \eqref{eq:reduced-nonlinear},
\eqref{eq:reduced-bound} and Proposition~\ref{prop:global-residual},
\begin{equation}\label{eq:global-residual-margin}
 \|\bar r\|_{\mathcal X_\varepsilon}\le C(\varepsilon^{19/3}+\varepsilon^8),
 \qquad
 \sup_T\|R\|_{\mathcal Z(I_T)}\le C\varepsilon^{19/3}\sqrt{1+|\log\varepsilon|}.
\end{equation}
For the second estimate write \(R=\bar R+(R-\bar R)\) on each \(I_T\).
For \(T\le\log\varepsilon\) we have in addition
\begin{equation}\label{eq:early-source}
 \|F(\bar r)-L(t)\bar r\|_{\mathcal Z(I_T)}
 \le C\varepsilon^{19/3}e^T/\varepsilon .
\end{equation}
Indeed, \(F(\bar r)-L(t)\bar r=F(\bar r)-\bar F(\bar r)-(L(t)-\bar L)\bar r\).
Since \(e^T\le\varepsilon\le\delta_\varepsilon\), the proof of
Proposition~\ref{prop:global-residual} bounds \(R-\bar R\) in this
norm by \(C\varepsilon^{19/3}e^T/\delta_\varepsilon\).
By \eqref{eq:global-energy-time-coefficients} and
\(\partial_t=\xi\partial_\xi\), the differences from the traces of
\(v_0,\omega_{\mathrm{app}}^\varepsilon/\rho,\varepsilon\sqrt\rho\,(\omega_{\mathrm{app}}^\varepsilon)_{\psi\psi}\), including their first
two scaled time derivatives, are \(O(e^T)\) on \(I_T\).
The drift term is therefore bounded by
\(C(e^T/\varepsilon)\|\bar r\|_{\mathcal X_\varepsilon}\).
By \eqref{eq:hardy-app}, the diffusion and potential terms are
bounded by \(Ce^T\|\bar r\|_{\mathcal X_\varepsilon}\).
In \eqref{eq:reduced-rational} the coefficient differences contribute
at most \(C(e^T/\varepsilon)\varepsilon^{-5}\|\bar r\|_{\mathcal X_\varepsilon}^2\).
This proves \eqref{eq:early-source}.

Take \(-M+2\le\log\varepsilon\) and let \(\beta_M(t)=\beta(t+M)\),
where \(\beta\) is smooth, zero for \(t\le1/4\) and one for \(t\ge1\).
For compatibility at \(t=-M\) we solve
\begin{equation}\label{eq:finite-start}
 (\partial_t+L(t))(r_M-\bar r)=\beta_M[F(r_M)-L(t)\bar r],
 \qquad r_M=\bar r\quad(t\le-M).
\end{equation}
We replace \(r_M\) on the right by a given function \(u\). On \((d,N)\), with
\(0<d<\min v_0\) and \(N>\max v_0\), the equation for \(r_M-\bar r\)
is uniformly parabolic for fixed \(\varepsilon,d,N\).
We approximate the source in \(\mathcal Z([-M,\log X])\) by smooth functions
vanishing near \(-M\), as does \(\beta_M\). With zero initial and
Dirichlet data the solutions then vanish near \(-M\), so both time
differences in Proposition~\ref{prop:global-spatial-graph} have zero
initial data. The boundary factors \(v_0-d\) and \(N-v_0\) in the
second multiplier are positive. Thus \eqref{eq:global-spatial-graph}
holds uniformly and passes to the limit in the source.
As \(d\to 0\), \(N\to\infty\), a local weak limit inherits
the bound by lower semicontinuity and has zero traces at both ends
by \eqref{eq:X-def}.
Adding back \(\bar r\) gives the source \(\beta_M F(u)+(1-\beta_M)L(t)\bar r\).
On intervals meeting the support of \(1-\beta_M\), the preceding
bounds and the trace equation give
\(\|L(t)\bar r\|_{\mathcal Z(I_T)}\le C\varepsilon^{19/3}\).
Since \(F(0)=-R\) and the derivatives of \(\beta_M\) are uniformly
bounded, applying \eqref{eq:global-spatial-graph} to the remainder
and to differences of two iterates, with
\eqref{eq:global-nonlinear-Lipschitz} and \eqref{eq:global-residual-margin},
gives a contraction on
\[
 \sup_T\|u\|_{\mathcal Y(I_T)}\le C_*\varepsilon^{19/3}\sqrt{1+|\log\varepsilon|},
 \qquad u=\bar r\quad(t\le-M),
\]
for \(C_*\) large and \(\varepsilon\) small. The contraction constant
is \(O(\varepsilon)\), uniformly in \(M\).

For \(T\le\log\varepsilon\), apply \eqref{eq:global-spatial-graph} to
\eqref{eq:finite-start} and absorb \(F(r_M)-F(\bar r)\) using
\eqref{eq:global-nonlinear-Lipschitz}. By \eqref{eq:early-source},
\begin{equation}\label{eq:early-trace}
 \sup_{S\le T}\|r_M-\bar r\|_{\mathcal Y(I_S)}
 \le C\varepsilon^{19/3}e^T/\varepsilon .
\end{equation}
For \(M'>M\) the extra source
\((\beta_{M'}-\beta_M)[F(r_M)-L(t)\bar r]\) vanishes for \(t\ge-M+1\).
By \eqref{eq:early-source} and \eqref{eq:early-trace}, absorbing the
difference of the nonlinear terms as above, we obtain
\(\sup_T\|r_{M'}-r_M\|_{\mathcal Y(I_T)}\le C\varepsilon^{19/3}e^{-M+2}/\varepsilon\).
On every compact time interval \(\beta_M=1\) for all sufficiently
large \(M\). Hence the limit \(r\) solves \eqref{eq:error-full}.
Passing to the limit in \eqref{eq:early-trace} and taking
\(T=\log\varepsilon-k\), we obtain
\[
 \sum_{k=0}^\infty
 \|r-\bar r\|_{\mathcal Y(I_{\log\varepsilon-k})}^2
 \le C\varepsilon^{38/3}\sum_{k=0}^\infty e^{-2k}
 \le C\varepsilon^{38/3}.
\]
On each of the \(O_X(1+|\log\varepsilon|)\) unit intervals covering
\((\log\varepsilon,\log X]\), the contraction ball and
\eqref{eq:global-residual-margin} give the bound
\(C\varepsilon^{19/3}\sqrt{1+|\log\varepsilon|}\) for \(r-\bar r\).
Summing the squares of the \(L^2\) norms in \eqref{eq:Y-def} yields
\[
 \|r-\bar r\|_{\mathcal Y((-\infty,\log X])}
 \le C\varepsilon^{19/3}(1+|\log\varepsilon|)\le C\varepsilon^6 .
\]

By \eqref{eq:global-pointwise} we obtain \eqref{eq:omega-linfty-main},
\(\omega^\varepsilon\ge \omega_{\mathrm{app}}^\varepsilon/2\) and \(\|r_t\|_\infty\le C\varepsilon^3\).
The same embeddings give \(r,r_t\in C_tC^1_\psi\) locally, the wall
and far-field values, and, by \eqref{eq:early-trace},
\(r\to\bar r,\ r_t\to0\) as \(t\to-\infty\).
As in Proposition~\ref{thm:reduced-main},
\[
 \varepsilon^2\sqrt{\omega^\varepsilon}\,r_{\psi\psi}
 =r_t+(v_0-\psi)r_\psi+2r+R
 -\varepsilon^2(\sqrt{\omega^\varepsilon}-\sqrt{\omega_{\mathrm{app}}^\varepsilon})(\omega_{\mathrm{app}}^\varepsilon)_{\psi\psi}.
\]
The right-hand side is continuous in the interior and \(O(\varepsilon^3)\)
by \eqref{eq:global-residual-pointwise} and
\eqref{eq:global-energy-time-coefficients}. This proves
\eqref{eq:omega-derivative-main} and classical solvability.
The one-sided limits of \(\sqrt{\omega^\varepsilon}\,\omega^\varepsilon_{\psi\psi}\)
at the wall and at \(\xi=0\) follow from \eqref{eq:omega}.
\end{proof}

\section{Recovery in the original coordinates}
\label{sec:recovery}

\subsection{Exact and approximate coordinate maps}

At a given physical height the exact and approximate velocities are
evaluated at different flux coordinates. For the solution of
Theorem~\ref{thm:global-main} and its eighth-order approximation the
height maps are
\begin{equation}\label{eq:Y-exact-approx}
 Y^\varepsilon(\xi,\psi)=\int_0^\psi
 \frac{\mathrm dq}{\sqrt{\omega^\varepsilon(\xi,q)}},
 \qquad
 Y_{\mathrm{app}}^\varepsilon(\xi,\psi)=\int_0^\psi
 \frac{\mathrm dq}{\sqrt{\omega_{\mathrm{app}}^\varepsilon(\xi,q)}}.
\end{equation}
Let their inverses be \(\Psi^\varepsilon\) and \(\Psi_{\mathrm{app}}^\varepsilon\).
For the second-order approximation, also write
\begin{equation}\label{eq:second-map-recovery}
 Y_{\mathrm{app},2}^\varepsilon(\xi,\psi)
 =\int_0^\psi\frac{\mathrm dq}{\sqrt{\omega_{\mathrm{app},2}^\varepsilon(\xi,q)}},
 \qquad
 \Psi_{\mathrm{app},2}^\varepsilon
       =(Y_{\mathrm{app},2}^\varepsilon)^{-1}.
\end{equation}
Thus \eqref{eq:second-map-intro} gives
\(\psi=\Psi_{\mathrm{app},2}^\varepsilon(x,\varepsilon y)\).
As in Section~\ref{sec:reduced-stability}, \(\rho(\psi)=\min\{\psi,1\}\).
We take \(\partial_t=\xi\partial_\xi\) at fixed \(\psi\) for the
height maps and at fixed \(\tilde y\) for their inverses.

\begin{lemma}[Estimates for the inverse von Mises transformation]
\label{lem:inverse-von-mises}
For sufficiently small \(\varepsilon\),
\begin{gather}
\label{eq:Y-map-difference}
 \left\lVert Y^\varepsilon-Y_{\mathrm{app}}^\varepsilon\right\rVert_{L^\infty([0,X]\times\mathbb{R}_+)}
 \le C\varepsilon^4,\\
\label{eq:Psi-map-difference}
 \left|\Psi^\varepsilon(\xi,\tilde y)-\Psi_{\mathrm{app}}^\varepsilon(\xi,\tilde y)\right|
 \le C\varepsilon^4\min\{1,\Psi_{\mathrm{app}}^\varepsilon(\xi,\tilde y)\}.
\end{gather}
Moreover, for every \(L>0\),
\begin{equation}\label{eq:Psi-map-xi-difference}
 \sup_{0\le\xi\le X,\ 0\le\tilde y\le L}
 \left|\xi\partial_\xi
 [\Psi^\varepsilon-\Psi_{\mathrm{app}}^\varepsilon](\xi,\tilde y)\right|
 \le C_L\varepsilon^3.
\end{equation}
\end{lemma}

\begin{proof}
The exact and approximate profiles are comparable.  Hence
\[
 \left|\frac1{\sqrt{\omega^\varepsilon}}-
 \frac1{\sqrt{\omega_{\mathrm{app}}^\varepsilon}}\right|
 \le C\frac{|r^\varepsilon|}{(\omega_{\mathrm{app}}^\varepsilon)^{3/2}}.
\]
Near the wall, \(\omega_{\mathrm{app}}^\varepsilon\asymp\psi\) and
\(|r^\varepsilon|/\omega_{\mathrm{app}}^\varepsilon\le C\varepsilon^4\), so the integrand is bounded by
\(C\varepsilon^4\psi^{-1/2}\). For the far field, the Hilbert-valued
time estimate \eqref{eq:time-interpolation} applied to \(r^\varepsilon-\bar r^\varepsilon\) gives
\[
 \sup_t\|(1+\psi)r^\varepsilon(t,\cdot)\|_{L^2(\psi\ge1)}
 \le C\varepsilon^{-1/2}\|r^\varepsilon\|_{\mathcal Y_\varepsilon}
       +C\|\bar r^\varepsilon\|_{\mathcal X_\varepsilon}
 \le C\varepsilon^{11/2}.
\]
By Cauchy--Schwarz on \((1,\infty)\) we obtain
\(|Y^\varepsilon-Y_{\mathrm{app}}^\varepsilon|\le C\varepsilon^4\sqrt{\rho(\psi)}\).
At fixed \((\xi,\tilde y)\) put \(p=\Psi^\varepsilon\), \(q=\Psi_{\mathrm{app}}^\varepsilon\).
Suppressing the argument \(\xi\), we use
\(Y^\varepsilon(p)=Y_{\mathrm{app}}^\varepsilon(q)\) and
\(\omega^\varepsilon\asymp\rho\) to obtain
\[
 \left|\int_q^p\frac{\mathrm ds}{\sqrt{\rho(s)}}\right|
 \le C|Y^\varepsilon(q)-Y_{\mathrm{app}}^\varepsilon(q)|
 \le C\varepsilon^4\sqrt{\rho(q)} .
\]
For \(q\le1\) the left side dominates \(2|\sqrt p-\sqrt q|\),
so \(|p-q|\le C\varepsilon^4q\). For \(q\ge1\) it dominates \(|p-q|\).
This proves \eqref{eq:Y-map-difference}--\eqref{eq:Psi-map-difference}.

For the streamwise derivative we have
\[
 \partial_t Y^\varepsilon(\xi,\psi)
 =-\frac12\int_0^\psi
 (\omega^\varepsilon)^{-3/2}(\xi,q)
 \partial_t\omega^\varepsilon(\xi,q)\,\mathrm dq,
\]
and likewise for \(Y_{\mathrm{app}}^\varepsilon\). By \eqref{eq:global-pointwise},
\eqref{eq:Y-bound-main} and \eqref{eq:global-energy-time-coefficients},
\[
 |r^\varepsilon|+\varepsilon|\partial_t r^\varepsilon|\le C\varepsilon^4\rho,
 \qquad |\partial_t\omega_{\mathrm{app}}^\varepsilon|\le C\rho .
\]
Thus the integrands are \(O(\rho^{-1/2})\) and their difference
is \(O(\varepsilon^3\rho^{-1/2})\). This justifies differentiation
under the integral and gives
\begin{equation}\label{eq:Y-exact-approx-time-difference}
 |\partial_t(Y^\varepsilon-Y_{\mathrm{app}}^\varepsilon)|\le C_L\varepsilon^3,
 \qquad 0\le\psi\le L,
\end{equation}
with the sharper bound \(C\varepsilon^3\sqrt\psi\) at the wall.
Differentiating the inverse identities gives
\[
 \partial_t p=-\sqrt{\omega^\varepsilon(p)}\,\partial_tY^\varepsilon(p),
 \qquad
 \partial_t q=-\sqrt{\omega_{\mathrm{app}}^\varepsilon(q)}\,
                    \partial_tY_{\mathrm{app}}^\varepsilon(q).
\]
For bounded \(\tilde y\), both \(p,q\) are bounded. At \(p\) the
products differ by \(O_L(\varepsilon^3)\) by the preceding estimates.
The second product is uniformly Lipschitz in its argument on bounded
intervals. At the wall both factors are \(O(\sqrt\psi)\) and their
derivatives are \(O(\psi^{-1/2})\). Hence replacing \(p\) by \(q\)
changes the second product by \(O_L(\varepsilon^4)\).
This proves \eqref{eq:Psi-map-xi-difference}.
\end{proof}

Let
\[
 Y^0(\xi,\psi)=\int_0^\psi
 \frac{\mathrm dq}{\sqrt{\omega_n^0(\xi,q)}}.
\]

\begin{lemma}[Comparison with the limiting coordinate transformation]
\label{lem:approx-inviscid-map}
Uniformly for \(0\le\xi\le X\) and \(\psi\ge0\),
\begin{equation}\label{eq:Ya-Y0}
 |Y_{\mathrm{app}}^\varepsilon(\xi,\psi)-Y^0(\xi,\psi)|
 \le C\varepsilon^2\sqrt{\rho(\psi)} .
\end{equation}
In particular, with \(\Psi^0=(Y^0)^{-1}\), for every \(\tilde y\ge0\),
\begin{equation}\label{eq:ystar-a-0}
 \left|Y_{\mathrm{app}}^\varepsilon(\xi,\psi^\ast)-Y^0(\xi,\psi^\ast)\right|
 \le C\varepsilon^2,\qquad
 |\Psi_{\mathrm{app}}^\varepsilon-\Psi^0|\le C\varepsilon^2\rho(\Psi^0).
\end{equation}
For every \(L>0\),
\begin{equation}\label{eq:Psi-a-0}
 \sup_{0\le\xi\le X,\ 0\le\tilde y\le L}
 \left(
 \left|\Psi_{\mathrm{app}}^\varepsilon-\Psi^0\right|
 +\left|\xi\partial_\xi(\Psi_{\mathrm{app}}^\varepsilon-\Psi^0)\right|
 \right)
 \le C_L\varepsilon.
\end{equation}
\end{lemma}

\begin{proof}
Fix \(P>\max_{[0,X]}\psi^\ast+2\). On the wall interval
Lemma~\ref{lem:wa-struct} gives
\[
 |\omega_{\mathrm{app}}^\varepsilon-\omega_n^0|
 +|\partial_t(\omega_{\mathrm{app}}^\varepsilon-\omega_n^0)|
 \le C\varepsilon^2\psi .
\]
Both profiles are comparable to \(\psi\) there and their time
derivatives are \(O(\psi)\). Thus the reciprocal square roots and
their time derivatives differ by \(O(\varepsilon^2\psi^{-1/2})\).
Away from the wall the respective differences are \(O(\varepsilon^2)\)
and \(O(\varepsilon)\) by \eqref{eq:wa-leading-differences}.
Integration gives
\begin{equation}\label{eq:Ya-Y0-direct-derivative}
 \sup_{0\le\psi\le P}|Y_{\mathrm{app}}^\varepsilon-Y^0|\le C_P\varepsilon^2,
 \qquad
 \sup_{0\le\psi\le P}|\partial_t(Y_{\mathrm{app}}^\varepsilon-Y^0)|
                                                   \le C_P\varepsilon.
\end{equation}
Both bounds improve to \(C\varepsilon^2\sqrt\psi\) near zero.
Since both profiles equal \(V^2\) for \(\psi\ge P\), the height
difference is constant there. This proves \eqref{eq:Ya-Y0}.
Lemma~\ref{lem:inverse-von-mises} gives \eqref{eq:ystar-a-0} by the same inversion argument.
For \(0\le\tilde y\le L\) the inverse images stay bounded.
At a common argument the products
\(\sqrt{\omega_{\mathrm{app}}^\varepsilon}\,\partial_tY_{\mathrm{app}}^\varepsilon\)
and \(\sqrt{\omega_n^0}\,\partial_tY^0\) differ by \(O_L(\varepsilon)\)
by \eqref{eq:Ya-Y0-direct-derivative}. The second product is Lipschitz
on bounded intervals by the same wall calculation as above.
By \eqref{eq:ystar-a-0}, the change in its argument thus contributes
\(O_L(\varepsilon^2)\), proving \eqref{eq:Psi-a-0}.
\end{proof}

\subsection{Velocity estimates and proof of the main results}

At a fixed physical point,
\begin{equation}\label{eq:tildeu-exact}
 \tilde u^\varepsilon(\xi,\tilde y)
 =\xi\sqrt{\omega^\varepsilon(\xi,\Psi^\varepsilon(\xi,\tilde y))}.
\end{equation}
The same formula and \eqref{eq:intro-recovery} apply to the
eighth-order approximation with its own inverse \(\Psi_{\mathrm{app}}^\varepsilon\).
The suprema below are taken over \(0\le x\le X\) and the full normal
half-line in the indicated coordinates.

\begin{theorem}[Velocity estimates for the eighth-order approximation]
\label{thm:velocity-recovery}
The corresponding velocity \(\tilde u_{\mathrm{app}}^\varepsilon\) satisfies
\begin{gather}
\label{eq:tildeu-main}
 \left\lVert \tilde u^\varepsilon-\tilde u_{\mathrm{app}}^\varepsilon\right\rVert_{L^\infty}
 +\left\lVert \partial_{\tilde y}(\tilde u^\varepsilon-\tilde u_{\mathrm{app}}^\varepsilon)\right\rVert_{L^\infty}
 \le C\varepsilon^3,\\
\label{eq:tildeu-second-main}
 \left\lVert \partial_{\tilde y\tilde y}
 (\tilde u^\varepsilon-\tilde u_{\mathrm{app}}^\varepsilon)\right\rVert_{L^\infty}
 \le C\varepsilon.
\end{gather}
In original variables, with
\(u_{\mathrm{app}}^\varepsilon(x,y)=\tilde u_{\mathrm{app}}^\varepsilon(x,\varepsilon y)\),
\begin{gather}
\label{eq:u-main}
 \left\lVert u^\varepsilon-u_{\mathrm{app}}^\varepsilon\right\rVert_{L^\infty}
 +\varepsilon^{-1}\left\lVert u_y^\varepsilon-(u_{\mathrm{app}}^\varepsilon)_y\right\rVert_{L^\infty}
 \le C\varepsilon^3,\\
\label{eq:u-second-main}
 \varepsilon^{-2}\left\lVert u_{yy}^\varepsilon-(u_{\mathrm{app}}^\varepsilon)_{yy}\right\rVert_{L^\infty}
 \le C\varepsilon.
\end{gather}
\end{theorem}

\begin{proof}
At a common flux coordinate, \(r^\varepsilon/\omega_{\mathrm{app}}^\varepsilon
=O(\varepsilon^4)\) by \eqref{eq:global-pointwise} and \eqref{eq:Y-bound-main}.
Thus the square roots differ by \(O(\varepsilon^4)\) and the first
derivatives of the profiles by \(O(\varepsilon^3)\) by
\eqref{eq:omega-linfty-main}. For the curvature we have
\[
 \left|\sqrt{\omega^\varepsilon}\,(\omega^\varepsilon)_{\psi\psi}
 -\sqrt{\omega_{\mathrm{app}}^\varepsilon}
          (\omega_{\mathrm{app}}^\varepsilon)_{\psi\psi}\right|
 \le \sqrt{\omega^\varepsilon}\,|r^\varepsilon_{\psi\psi}|
 +C\varepsilon^4\sqrt{\omega_{\mathrm{app}}^\varepsilon}\,
                 |(\omega_{\mathrm{app}}^\varepsilon)_{\psi\psi}|
 \le C\varepsilon
\]
by \eqref{eq:omega-derivative-main} and \eqref{eq:wa-ordinary-struct}.
It remains to move the three approximate quantities from
\(\Psi^\varepsilon\) to \(\Psi_{\mathrm{app}}^\varepsilon\). Their \(\psi\)-derivatives
are bounded respectively by \(C\rho^{-1/2}\), \(C\rho^{-1/2}\)
and \(C\varepsilon^{-1}\rho^{-1/2}\) by Lemma~\ref{lem:wa-struct}.
The integral estimate in the proof of Lemma~\ref{lem:inverse-von-mises}
therefore gives errors \(O(\varepsilon^4),O(\varepsilon^4),O(\varepsilon^3)\).
Apply \eqref{eq:intro-recovery} and \(\partial_y=\varepsilon\partial_{\tilde y}\).
\end{proof}

\begin{lemma}[Comparison with the second-order profile]
\label{lem:second-composite-comparison}
The profile \eqref{eq:second-composite-intro} is positive for \(\psi>0\)
and comparable to \(\min\{\psi,1\}\), uniformly for small \(\varepsilon\).
It satisfies
\begin{equation}\label{eq:second-composite-bounds}
\begin{aligned}
 \|\omega_{\mathrm{app},2}^\varepsilon-\omega_n^0\|_\infty
 &\le C\varepsilon^2,\\
 \|\partial_\psi(\omega_{\mathrm{app},2}^\varepsilon-\omega_n^0)\|_\infty
 &\le C\varepsilon,\\
 \|\sqrt{\omega_{\mathrm{app},2}^\varepsilon}
             \,\partial_{\psi\psi}\omega_{\mathrm{app},2}^\varepsilon
                  -D_{\mathrm{mix}}^\varepsilon\|_\infty
 &\le C\varepsilon .
\end{aligned}
\end{equation}
Moreover, for all \(\xi,\tilde y\),
\begin{equation}\label{eq:second-inverse-comparison}
 |\Psi^\varepsilon-\Psi_{\mathrm{app},2}^\varepsilon|
 \le C\varepsilon^2\min\{1,\Psi_{\mathrm{app},2}^\varepsilon\}.
\end{equation}
\end{lemma}

\begin{proof}
Write \(c_2=-a^2/b^2\), \(z=\psi-\psi^\ast(\xi)\) and
\(\eta_-= \max\{-\eta,0\}\). For \(z<0\) near zero,
\eqref{eq:global-second-finite-remainder} gives
\begin{align*}
 \omega_n^{2,-}&=c_2\Theta+3c_3\Theta z+O(z^2(1+|\log|z||)),\\
 \partial_\psi\omega_n^{2,-}&=O(1+|z\log|z||),\\
 \partial_{\psi\psi}\omega_n^{2,-}&=O(1+|\log|z||).
\end{align*}
By \eqref{eq:wf2-explicit-intro},
\(\omega_p^2-c_2\eta_-^2\) and its first derivative are bounded.
It approaches \(c_2\Theta\) on the left and zero on the right with
Gaussian errors, also after differentiation.

On \(|z|\le\delta_\varepsilon\), the composite is exactly
\(\omega_n^0+\varepsilon^2(\omega_p^2-c_2\eta_-^2)\).
Its value and first derivative therefore have the first two bounds
in \eqref{eq:second-composite-bounds}. Since
\(\omega_n^0-c_2\varepsilon^2\eta_-^2\) has matching second derivatives at \(z=0\),
this expression is \(C^2\) across the dividing streamline.
By \eqref{eq:wf2-second-explicit-intro} and \eqref{eq:Dmix-def},
its weighted second derivative differs from \(D_{\mathrm{mix}}^\varepsilon\) by
\[
 (\sqrt{\omega_{\mathrm{app},2}^\varepsilon}-\sqrt{\omega_n^0})
                         \partial_{\psi\psi}\omega_n^0
 +(\sqrt{\omega_{\mathrm{app},2}^\varepsilon}-V)
       \bigl(\partial_{\eta\eta}\omega_p^2
                          -2c_2\mathbf1_{\{\eta<0\}}\bigr).
\]
The first is \(O(\varepsilon^2)\). The Gaussian decay in the second,
together with
\(|\sqrt{\omega_{\mathrm{app},2}^\varepsilon}-V|
 \le C(z^2+\varepsilon^2)\), gives the same bound.

On either transition strip the \(k\)-th \(\psi\)-derivative of
the difference of the two corrections is bounded for \(k\le2\) by
\[
 C\varepsilon^2\left[
 \delta_\varepsilon^{1-k}
 +\delta_\varepsilon^{2-k}(1+|\log\delta_\varepsilon|)
 \right]+O(\varepsilon^N)
\]
for any fixed \(N\), including the differentiated Gaussian tails.
Thus the terms with derivatives of the cutoff are bounded by
\(C\varepsilon^2\delta_\varepsilon^{-1}
 +C\varepsilon^2(1+|\log\delta_\varepsilon|)=O(\varepsilon)\).
Below the strips the outer correction has the same bound away
from the wall. At the wall \eqref{eq:global-wall-factorization}
gives \(\omega_n^{2,-}=\psi^{3/2}A_2(\xi,\psi)\), so the square-root
weight cancels the \(O(\psi^{-1/2})\) singularity of its second
derivative. Above the strips the profile equals \(V^2\).
This proves positivity and \eqref{eq:second-composite-bounds}.

By Lemma~\ref{lem:wa-struct} the two approximations differ by
\(O(\varepsilon^2\rho)\) and coincide above the upper strip. Integration
of the reciprocal square roots therefore gives
\[
 |Y_{\mathrm{app},2}^\varepsilon-Y_{\mathrm{app}}^\varepsilon|
 \le C\varepsilon^2\sqrt{\rho(\psi)} .
\]
Adding the bound for \(Y_{\mathrm{app}}^\varepsilon-Y^\varepsilon\) and inverting as
in Lemma~\ref{lem:inverse-von-mises} gives \eqref{eq:second-inverse-comparison}.
\end{proof}

\begin{proof}[Proof of Theorem~\ref{thm:main-omega-leading}]
At fixed \(\psi\), the estimates in the proof of
Theorem~\ref{thm:velocity-recovery} and
\eqref{eq:wa-leading-differences}--\eqref{eq:wa-principal-second}
give \eqref{eq:main-w0}--\eqref{eq:main-w2}. The interface value
follows from \(\mathfrak G(\xi,0)=1/2\). Comparing both profiles
with the same quantities in \eqref{eq:second-composite-bounds}
proves \eqref{eq:main-second-composite}.

To recover the velocity from \(\omega^\varepsilon\), set
\[
 \tilde u^\varepsilon=\xi\sqrt{\omega^\varepsilon(\xi,\Psi^\varepsilon)},
 \qquad
 \widetilde{\mathscr S}^\varepsilon(\xi,\tilde y)
 =\xi\Psi^\varepsilon(\xi,\tilde y)-A(\xi),
 \qquad
 \tilde v^\varepsilon=-\partial_\xi\widetilde{\mathscr S}^\varepsilon.
\]
Since \(\omega^\varepsilon\asymp\rho\), the inverse is classical in the
interior and continuous at the wall. From
\(\partial_{\tilde y}\Psi^\varepsilon=\sqrt{\omega^\varepsilon(\xi,\Psi^\varepsilon)}\),
we get \(\partial_{\tilde y}\widetilde{\mathscr S}^\varepsilon
=\tilde u^\varepsilon\), hence
\(\partial_\xi\tilde u^\varepsilon+\partial_{\tilde y}\tilde v^\varepsilon=0\).
Differentiating the streamfunction at fixed \(\tilde y\) gives
\eqref{eq:psi-y}, so \eqref{eq:omega} recovers the momentum equation.
At the wall \(\Psi^\varepsilon=0\), giving
\((\tilde u^\varepsilon,\tilde v^\varepsilon)=(0,v_0)\).
The far-field and stagnation values follow from
\eqref{eq:omega-bc} and \eqref{eq:tildeu-exact}.
\end{proof}

\begin{proof}[Proof of Theorem~\ref{cor:physical-main}]
At fixed \((x,y)\) put \(p=\Psi^\varepsilon(x,\varepsilon y)\) and
\(q=\Psi_{\mathrm{app},2}^\varepsilon(x,\varepsilon y)\). By \eqref{eq:second-inverse-comparison},
\[
 |p-q|\le C\varepsilon^2\rho(q),\qquad
 |\sqrt p-\sqrt q|\le C\varepsilon^2\sqrt{\rho(q)} .
\]
At a common argument both profiles differ from \(\omega_n^0\) by
\(O(\varepsilon^2\rho)\), by \eqref{eq:wa-leading-differences},
\eqref{eq:omega-linfty-main} and the wall estimates in
Lemma~\ref{lem:second-composite-comparison}. Their square roots
therefore differ from \(\sqrt{\omega_n^0}\) by \(O(\varepsilon^2)\).
Since \(\omega_n^0\) is uniformly Lipschitz, we obtain
\[
 |u^\varepsilon-u_{\mathrm{app},2}^\varepsilon|
 \le C\varepsilon^2+x\left|\sqrt{\omega_n^0(p)}-\sqrt{\omega_n^0(q)}\right|
 \le C(\varepsilon^2+|p-q|^{1/2})\le C\varepsilon .
\]
The derivative \((\omega_n^0)_\psi\) is continuous at \(\psi^\ast\)
and has bounded slope on each side. By \eqref{eq:main-w1},
\eqref{eq:second-composite-bounds} and the recovery formulas
\eqref{eq:intro-recovery} and \eqref{eq:second-physical-derivatives-intro},
\[
 |\partial_y(u^\varepsilon-u_{\mathrm{app},2}^\varepsilon)|
 \le \frac{\varepsilon x}{2}
 \left(C\varepsilon+|(\omega_n^0)_\psi(p)-(\omega_n^0)_\psi(q)|\right)
 \le C\varepsilon^2 .
\]
On each side of \(\psi^\ast\), \eqref{eq:Dmix-def} gives
\(|\partial_\psi D_{\mathrm{mix}}^\varepsilon|\le C(\psi^{-1/2}+\varepsilon^{-1})\)
from the square root at the wall and the Gaussian, respectively.
By continuity at \(\psi^\ast\), integration gives
\[
 |D_{\mathrm{mix}}^\varepsilon(p)-D_{\mathrm{mix}}^\varepsilon(q)|
 \le C\left(|\sqrt p-\sqrt q|+\varepsilon^{-1}|p-q|\right)
 \le C\varepsilon .
\]
Thus \eqref{eq:main-w2} and \eqref{eq:second-composite-bounds} yield
\[
 |\partial_{yy}(u^\varepsilon-u_{\mathrm{app},2}^\varepsilon)|
 \le \frac{\varepsilon^2 x}{2}
 \left(C\varepsilon+
 |D_{\mathrm{mix}}^\varepsilon(p)-D_{\mathrm{mix}}^\varepsilon(q)|\right)
 \le C\varepsilon^3 .
\]
The wall values follow by one-sided limits.
\end{proof}

\subsection{The exact dividing streamline}

The physical streamfunction is
\begin{equation}\label{eq:physical-streamfunction-original}
 \mathscr S^\varepsilon(x,y)
 =\int_0^yu^\varepsilon(x,s)\,\mathrm ds-\varepsilon^{-1}A(x),
 \qquad
 \mathscr S^\varepsilon(x,y_*^\varepsilon(x))=0.
\end{equation}
For \(x>0\), positivity determines the zero level uniquely.
The identities \(\mathscr S_y^\varepsilon=u^\varepsilon\) and
\(-\mathscr S_x^\varepsilon=v^\varepsilon\) show that it is a streamline.
Its compressed height satisfies
\begin{equation}\label{eq:exact-compressed-separatrix}
 \tilde y_*^\varepsilon(x)=\varepsilon y_*^\varepsilon(x),
 \qquad
 \int_0^{\tilde y_*^\varepsilon(x)}
 \tilde u^\varepsilon(x,s)\,\mathrm ds=A(x).
\end{equation}
For \(\xi>0\) the zero level corresponds to \(\psi=\psi^\ast(\xi)\).
We extend its height to \(\xi=0\) by continuity and write
\begin{equation}\label{eq:ystar-exact}
 \tilde y_*^\varepsilon(\xi)=Y^\varepsilon(\xi,\psi^{\ast}(\xi)),
 \qquad
 \tilde y_*^0(\xi)=Y^0(\xi,\psi^{\ast}(\xi)).
\end{equation}

\begin{proposition}[Height of the dividing streamline]
\label{prop:separatrix}
The inviscid dividing streamline is given by
\eqref{eq:ystar-inviscid-intro}.
The height and its derivative with respect to \(\log\xi\) satisfy
\begin{equation}\label{eq:ystar-convergence}
 \left\lVert \tilde y_*^\varepsilon-\tilde y_*^0\right\rVert_{L^\infty(0,X)}
 \le C\varepsilon^2,\qquad
 \left\lVert \xi\partial_\xi
 (\tilde y_*^\varepsilon-\tilde y_*^0)\right\rVert_{L^\infty(0,X)}
 \le C\varepsilon.
\end{equation}
For \(\xi>0\) this zero level of \(\widetilde{\mathscr S}^\varepsilon\)
satisfies the kinematic condition
\begin{equation}\label{eq:kinematic}
 \tilde v^\varepsilon(\xi,\tilde y_*^\varepsilon)
 =\tilde u^\varepsilon(\xi,\tilde y_*^\varepsilon)
 (\tilde y_*^\varepsilon)'(\xi).
\end{equation}
\end{proposition}

\begin{proof}
On the lower inviscid branch, use \(\alpha=\xi^\ast(\xi,\psi)\).  From
\eqref{eq:xistar},
\[
 \mathrm d\psi=-\frac{v_0(\alpha)}{\xi}\,\mathrm d\alpha,
 \qquad
 \sqrt{\omega_n^0}=\frac{\sqrt{U^2(\xi)-U^2(\alpha)}}{\xi}.
\]
The limits are \(\alpha=\xi\) at the wall and \(\alpha=0\) at the dividing
streamline, which proves \eqref{eq:ystar-inviscid-intro}. Substitution
\(\alpha=\xi t\) gives the limit \(\pi b/(2a)\) at \(\xi=0\)
by dominated convergence, since \(U(\xi)^2-U(\xi t)^2
\ge\kappa_0^2\xi^2(1-t^2)\).
At \(\psi^\ast\), \eqref{eq:Y-map-difference} and \eqref{eq:Ya-Y0} give
\(|\tilde y_*^\varepsilon-\tilde y_*^0|\le C\varepsilon^4+C\varepsilon^2\),
hence the height in Remark~\ref{rem:mixing-layer}. Along the streamline,
\(\xi\partial_\xi\) acts on each height map as
\(\xi Y_\xi+\xi(\psi^\ast)'Y_\psi\). For the first term use
\eqref{eq:Y-exact-approx-time-difference} and
\eqref{eq:Ya-Y0-direct-derivative} at fixed \(\psi\). For the second
use the interface values \(V^2(\xi)+O(\varepsilon)\) of the three profiles.
This proves \eqref{eq:ystar-convergence}. Differentiating
\(\widetilde{\mathscr S}^\varepsilon(\xi,\tilde y_*^\varepsilon(\xi))=0\)
gives \eqref{eq:kinematic} since the streamfunction gradient is
\((-\tilde v^\varepsilon,\tilde u^\varepsilon)\).
\end{proof}

By \eqref{eq:Dmix-def} and \eqref{eq:main-w2},
\begin{equation}\label{eq:main-w2-explicit}
 \sqrt{\omega^\varepsilon}\,\partial_{\psi\psi}\omega^\varepsilon
 =
 \sqrt{\omega_n^0}\,\partial_{\psi\psi}\omega_n^0
 -\frac{2a^2V(\xi)}{b^2}
 \left[
 \mathfrak G(\xi,\eta)-\mathbf1_{\{\psi<\psi^\ast(\xi)\}}
 \right]
 +O_{L^\infty}(\varepsilon),
\end{equation}
with the continuous extension at \(\psi=\psi^\ast(\xi)\). In particular,
\begin{equation}\label{eq:main-w2-interface}
 \sqrt{\omega^\varepsilon}\,\partial_{\psi\psi}\omega^\varepsilon
 \bigl(\xi,\psi^{\ast}(\xi)\bigr)
 =
 -\frac{a^2V(\xi)}{b^2}+O(\varepsilon)
\end{equation}
uniformly for \(0\le\xi\le X\).
\begin{corollary}[The mixing layer and the normal velocity]
\label{cor:physical-exact}
Let \(\Psi^\varepsilon\) be the inverse of \(Y^\varepsilon\) in
\eqref{eq:Y-exact-approx}. Set
\begin{equation}\label{eq:physical-Dmix-def}
 \eta^\varepsilon(\xi,\tilde y)
 =\frac{\Psi^\varepsilon(\xi,\tilde y)-\psi^\ast(\xi)}{\varepsilon},
 \qquad
 U_{\mathrm{mix}}^\varepsilon(\xi,\tilde y)
 =\frac{\xi}{2}D_{\mathrm{mix}}^\varepsilon
                       (\xi,\Psi^\varepsilon(\xi,\tilde y)).
\end{equation}
Then
\begin{align}
 \|\tilde u^\varepsilon-\tilde u^0\|_\infty
 &\le C\varepsilon, \label{eq:physical-C1-intro}\\
 \|\partial_{\tilde y}\tilde u^\varepsilon
               -\partial_{\tilde y}\tilde u^0\|_\infty
 &\le C\varepsilon, \label{eq:physical-first-intro}\\
 \|\partial_{\tilde y\tilde y}\tilde u^\varepsilon
                    -U_{\mathrm{mix}}^\varepsilon\|_\infty
 &\le C\varepsilon. \label{eq:physical-second-intro}
\end{align}
These are also the original-coordinate estimates after substituting
\(\tilde y=\varepsilon y\) and
\(\partial_y=\varepsilon\partial_{\tilde y}\).
At the exact dividing streamline,
\begin{equation}\label{eq:physical-second-interface-intro}
 \partial_{\tilde y\tilde y}\tilde u^\varepsilon
       (\xi,\tilde y_*^\varepsilon(\xi))
 =-\frac{a^2U(\xi)}{2b^2}+O(\varepsilon).
\end{equation}
The exact inverse in \eqref{eq:physical-Dmix-def} may be replaced by
\(\Psi_{\mathrm{app}}^\varepsilon\) without changing the displayed error order.

Define
\begin{equation}\label{eq:physical-normal-limit-intro}
 \tilde v^0(x,\tilde y)
 =v_0(x)-\int_0^{\tilde y}\partial_x\tilde u^0(x,s)\,\mathrm ds .
\end{equation}
For every \(L>0\),
\begin{equation}\label{eq:v-convergence-intro}
 \sup_{0\le x\le X,\ 0\le\tilde y\le L}
 |\tilde v^\varepsilon(x,\tilde y)-\tilde v^0(x,\tilde y)|
 \le C_L\varepsilon.
\end{equation}
For \(y=\tilde y_*^0(x)/\varepsilon+\sigma\) and \(|\sigma|\le L\),
\begin{equation}\label{eq:eta-sigma-intro}
 \eta^\varepsilon(x,\varepsilon y)=V(x)\sigma+O_L(\varepsilon).
\end{equation}
The second normal derivative then satisfies
\eqref{eq:gaussian-transition} in Remark~\ref{rem:mixing-layer}.
\end{corollary}

\begin{proof}
Put \(p=\Psi^\varepsilon(\xi,\tilde y)\) and \(q=\Psi^0(\xi,\tilde y)\).
By \eqref{eq:Psi-map-difference} and \eqref{eq:ystar-a-0},
\(|p-q|\le C\varepsilon^2\rho(q)\) for every \(\tilde y\ge0\).
Since \(\tilde u^0=\xi\sqrt{\omega_n^0(\xi,q)}\), the velocity
and shear comparisons in the proof of Theorem~\ref{cor:physical-main}
give \eqref{eq:physical-C1-intro}--\eqref{eq:physical-first-intro}
with the inviscid profile at \(q\) and derivatives in \(\tilde y\).
For the second derivative, evaluate \eqref{eq:main-w2-explicit} at
\(\psi=p\) and use \eqref{eq:intro-recovery}.
At the dividing streamline \eqref{eq:main-w2-interface} gives
\eqref{eq:physical-second-interface-intro}.
By \eqref{eq:Psi-map-difference} and the bound on
\(\partial_\psi D_{\mathrm{mix}}^\varepsilon\) in the proof of
Theorem~\ref{cor:physical-main}, replacing \(\Psi^\varepsilon\) by
\(\Psi_{\mathrm{app}}^\varepsilon\) changes the curvature comparison
by \(O(\varepsilon^3)\).

For the normal velocity, the streamfunction identity gives
\[
 \tilde v^\varepsilon
 =v_0(\xi)-\Psi^\varepsilon
             -\xi\partial_\xi\Psi^\varepsilon\big|_{\tilde y}.
\]
The identity \(\xi\Psi^0=\int_0^{\tilde y}\tilde u^0(\xi,s)\,\mathrm ds\)
gives the same formula for \eqref{eq:physical-normal-limit-intro}.
On \(0\le\tilde y\le L\), \eqref{eq:Psi-map-xi-difference} and \eqref{eq:Psi-a-0} give
\eqref{eq:v-convergence-intro}.

Finally, by \eqref{eq:ystar-convergence} and \eqref{eq:Y-exact-approx},
\[
 \sigma+O(\varepsilon)=y-y_*^\varepsilon(x)
 =\int_0^{\eta^\varepsilon(x,\varepsilon y)}
 \frac{\mathrm dq}{\sqrt{\omega^\varepsilon
              (x,\psi^\ast(x)+\varepsilon q)}}.
\]
Since \(\omega^\varepsilon\) is uniformly bounded above,
\(|\eta^\varepsilon|\le C_L\). By \eqref{eq:main-w0} and
\eqref{eq:global-cubic-coefficient} the integrand is
\(V(x)^{-1}+O_L(\varepsilon)\), proving \eqref{eq:eta-sigma-intro}.
For \(|\psi-\psi^\ast|\le C_L\varepsilon\), the same expansion gives
\[
 \sqrt{\omega_n^0}\,\partial_{\psi\psi}\omega_n^0
 =-\frac{2a^2V(x)}{b^2}\mathbf1_{\{\psi<\psi^\ast\}}+O_L(\varepsilon)
\]
on either side. The indicator terms in
\eqref{eq:main-w2-explicit} thus cancel. Since \(\Theta\) is bounded
below, replacing \(\eta^\varepsilon\) by \(V(x)\sigma\) in the Gaussian
tail introduces an error of order \(\varepsilon\) uniformly for
\(|\sigma|\le L\). By \eqref{eq:intro-recovery},
\(\varepsilon^{-2}\partial_{yy}u^\varepsilon
=(x/2)\sqrt{\omega^\varepsilon}\,\partial_{\psi\psi}\omega^\varepsilon\)
at the corresponding flux coordinate. Since \(xV(x)=U(x)\), this
proves the first formula in \eqref{eq:gaussian-transition}, with
the value at the interface understood by continuity. Taking
\(\sigma=y_*^\varepsilon(x)-\tilde y_*^0(x)/\varepsilon=O(\varepsilon)\)
gives the second formula.
\end{proof}

\appendix

\section{Asymptotic expansions of the outer profiles}
\label{app:outer-profiles}

\subsection{The second-order outer profile}
\label{app:global-second-outer-remainder}

We prove Proposition~\ref{prop:global-second-outer-remainder}.
Along a lower characteristic \(r=\xi s\) is constant, and its wall
footpoint is \(\alpha=A^{-1}(r)\). The identities
\[
 \omega_n^{0,-}=V^2-\frac{K(r)}{\xi^2},\qquad
 \partial_{\psi\psi}\omega_n^{0,-}=-K''(r)
\]
reduce the order-\(\varepsilon^2\) outer equation to
\[
 \frac{\mathrm d}{\mathrm d\xi}
       \bigl(\xi^2\omega_n^{2,-}\bigr)
       =-K''(r)\sqrt{U(\xi)^2-K(r)}.
\]
The zero wall value gives \eqref{eq:global-second-exact-Abel}.

Put \(J(r)=U(A^{-1}(r))/r\), \(J(0)=a/b\), and \(g=(U^{-1})'\).
Set \(u=sJ(\xi s)\) and
\(f(\xi,v)=g(\xi v)\). The substitutions \(y=U(\rho)\) and
\(y=\xi v\) give the exact normalized formula
\begin{equation}\label{eq:global-second-normalized-Abel}
 \omega_n^{2,-}=-K''(\xi s)I(\xi,u),\qquad
 I(\xi,u)=\int_u^V\sqrt{v^2-u^2}\,f(\xi,v)\,\mathrm dv .
\end{equation}
Here \(K\in C^{18}\), \(J,V,g\in C^{17}\), and \(V,J\) are
uniformly positive. Choose \(s_0\) so that \(u\le V/4\) for \(s\le s_0\).

Let
\[
 f_j(\xi)=\frac{\partial_v^jf(\xi,0)}{j!}\quad(0\le j\le5),
 \qquad E(\xi,v)=f(\xi,v)-\sum_{j=0}^5 f_j(\xi)v^j .
\]
Taylor's formula, applied after differentiation, gives
\begin{equation}\label{eq:global-second-density-remainder}
 |\partial_\xi^i\partial_v^j E(\xi,v)|
       \le Cv^{6-j},\qquad i\le6,\quad i+j\le16 .
\end{equation}
For \(j\le5\) this uses at most \(i+6\le12\) derivatives of
\(g\). For \(j\ge6\) bounded derivatives of order \(i+j\) suffice.

With \(D=(V^2-u^2)^{1/2}\), integration by parts gives
\(I_j=\int_u^V v^j\sqrt{v^2-u^2}\,\mathrm dv\) in the form
\begin{equation}\label{eq:global-second-six-primitives}
\begin{aligned}
 I_0&=\tfrac12\left[VD-u^2\log\frac{V+D}{u}\right],
 &I_1&=\tfrac13D^3,\\
 I_2&=\tfrac14(VD^3+u^2I_0),
 &I_3&=\tfrac15(V^2D^3+2u^2I_1),\\
 I_4&=\tfrac16(V^3D^3+3u^2I_2),
 &I_5&=\tfrac17(V^4D^3+4u^2I_3).
\end{aligned}
\end{equation}
The logarithmic part of \(\sum_{j=0}^5f_jI_j\) through degree six is
\[
 \left(\frac{f_0u^2}{2}
       +\frac{f_2u^4}{8}
       +\frac{f_4u^6}{16}\right)\log u .
\]
Let \(P_j\) denote the coefficient of \(u^j\) without a logarithm
in this sum. Set
\begin{equation}\label{eq:global-second-Abel-finite-parts}
\begin{aligned}
 B_0&=P_0+\int_0^V vE(\xi,v)\,\mathrm dv,
 &B_2&=P_2-\frac12\int_0^V\frac{E(\xi,v)}v\,\mathrm dv,\\
 B_4&=P_4-\frac18\int_0^V\frac{E(\xi,v)}{v^3}\,\mathrm dv,
 &B_6&=P_6-\frac1{16}\int_0^V\frac{E(\xi,v)}{v^5}\,\mathrm dv .
\end{aligned}
\end{equation}
By \eqref{eq:global-second-density-remainder} the four integrals
and their first six tangential derivatives converge uniformly. Also
\(B_0=\int_0^V vf(\xi,v)\,\mathrm dv=\Theta/2\).
We claim that
\begin{equation}\label{eq:global-second-Abel-remainder}
\begin{aligned}
 I(\xi,u)={}&B_0
       +u^2\left(\frac{f_0}{2}\log u+B_2\right)
       +u^4\left(\frac{f_2}{8}\log u+B_4\right)\\
       &+u^6\left(\frac{f_4}{16}\log u+B_6\right)+E_I(\xi,u),\\
 |\partial_\xi^i\partial_u^kE_I|
       &\le Cu^{8-k}(1+|\log u|),
       \qquad i\le6,\quad i+k\le16 .
\end{aligned}
\end{equation}
For the polynomial density this follows directly from
\eqref{eq:global-second-six-primitives}. For \(E\), subtract
the kernel polynomial
\[
 v-\frac{u^2}{2v}-\frac{u^4}{8v^3}-\frac{u^6}{16v^5}.
\]
Split the integral with a smooth function of \(v/u\) equal to one
below two and zero above three. Near the lower limit put \(v=ut\).
On \(1\le t\le3\), the factor \(u^2\sqrt{t^2-1}\) from the kernel
and measure combines with \(E(\xi,ut)=O(u^6)\) to give
\(O(u^{8-k})\) after differentiation by
\eqref{eq:global-second-density-remainder}. The integrals subtracted
on \(0<v<u\) satisfy the same bound since the rescaled powers
\(t^{7-2j}\), \(0\le j\le3\), are integrable at zero.

For \(v\ge2u\), the kernel remainder and its \(k\)-th
\(u\)-derivative are bounded by \(Cu^{8-k}v^{-7}\).
Multiplication by \(E=O(v^6)\) and integration gives
\(Cu^{8-k}(1+|\log u|)\). Derivatives of the cutoff
are confined to \(v\asymp u\), already treated above.
Since \(V(\xi)\ge4u\) and \(V\ge\kappa_0\), the differentiated
upper endpoint terms are \(O(u^{8-k})\). This proves
\eqref{eq:global-second-Abel-remainder}.

Substitute \(u=sJ(\xi s)\) and separate \(\log u=\log s+\log J\).
With \(J=J(\xi s)\), the regular and logarithmic coefficients
in \(-K''(\xi s)(I-E_I)\) are
\begin{equation}\label{eq:global-second-distance-coefficients}
\begin{aligned}
 B_{\rm reg}(\xi,s)={}&-K''(\xi s)\left[
 B_0+s^2J^2\left(B_2+\frac{f_0}2\log J\right)\right.\\
 &\left.\hspace{22mm}
 +s^4J^4\left(B_4+\frac{f_2}8\log J\right)
 +s^6J^6\left(B_6+\frac{f_4}{16}\log J\right)\right],\\
 L(\xi,s)={}&-K''(\xi s)
       \left(\frac{f_0s^2J^2}{2}
             +\frac{f_2s^4J^4}{8}
             +\frac{f_4s^6J^6}{16}\right),\\
 b_n(\xi)={}&\frac{\partial_s^nB_{\rm reg}(\xi,0)}{n!}\quad(0\le n\le6),
 \qquad
 \ell_n(\xi)=\frac{\partial_s^nL(\xi,0)}{n!}\quad(2\le n\le6).
\end{aligned}
\end{equation}
Taylor expansion of \(B_{\rm reg},L\) through degree six gives remainders
bounded by \(Cs^{7-k}\) after \(i\le6\) tangential and
\(k\le10\) normal derivatives. For \(k\le7\), apply Taylor's
formula after differentiation, using at most \(i+7\le13\)
derivatives on \(K''\) and \(J\). For \(k>7\), bounded
derivatives of total order \(i+k\le16\) give the stated,
weaker negative-power estimate. The highest data derivative
is therefore \(K^{(18)}\).

Substituting \(u=sJ(\xi s)\) in \(E_I\) preserves the bound
\(Cs^{8-k}(1+|\log s|)\): each tangential derivative of \(u\)
supplies \(O(u)\), compensating for the extra \(u\)-derivative on \(E_I\).
Multiplying the remainder of \(L\) by \(\log s\) gives
\eqref{eq:global-second-finite-remainder}. Substituting
\(K''(0)=-2c_2\), \(\xi K'''(0)=6c_3\), \(J(0)=a/b\) and
\(f_0=1/a\) in \eqref{eq:global-second-distance-coefficients} yields
\[
 b_0=c_2\Theta,\qquad b_1=-3c_3\Theta,\qquad \ell_2=-c_2^2/a .
\]
Since \(J\) stays positive, \(\log J(\xi s)\) is regular at \(\xi=0\).

\subsection{The higher-order outer profiles}
\label{app:global-outer-finite-remainders}

We prove the last three rows of \eqref{eq:global-matching-table}.
Tangential derivatives in this subsection are taken at fixed
\(s=\psi^\ast-\psi\). At orders four, six and eight,
\eqref{eq:outer-characteristic-formula} reads
\[
 w(\xi,s)=\int_{u_w}^1 uS(\xi u,s/u)\,\mathrm du,
 \qquad u_w=\frac{A^{-1}(\xi s)}{\xi}.
\]
For \(0<s\le s_0<\tfrac12\min_{[0,X]}\psi^\ast\), split at \(u=s/s_0\).
On the lower interval \(u=sv\) gives
\[
 s^2 H(\xi s),\qquad
 H(r)=\int_{A^{-1}(r)/r}^{1/s_0}vS(rv,1/v)\,\mathrm dv.
\]
The ratio \(A^{-1}(r)/r\) extends to \(1/b\) at zero.
At orders four, six and eight, \(H\) has respectively
thirteen, eleven and nine bounded derivatives.
Indeed, the corresponding wall sources are a \(C^{13}\)
function, \(\sqrt\psi\) times a \(C^{11}\) function, and a
\(C^9\) function, by Proposition~\ref{prop:global-wall-residual}.
Near the wall solve \(A(\xi)-\xi\psi=r\) for \(\xi=\xi(r,\psi)\).
Since \(v_0(\xi)-\psi\ge\nu_0/2\), \(v=\xi/r\) extends in \(C^{17}\)
to \(r=0\). Differentiation at fixed \(r\) gives
\[
 (v_0(\xi)-\psi)\partial_\psi\xi=\xi,
 \qquad v\,\mathrm dv=\frac{v^2}{v_0(\xi)-\psi}\,\mathrm d\psi .
\]
On \(0\le\psi\le\psi_0\) the Jacobian factor has bounded
\(r\)-derivatives through order thirteen, and the factor
\(\sqrt{\psi}\) is independent of \(r\). The rest of the integral stays
away from both the wall and the dividing streamline.

The second part of the characteristic integral is
\[
 \int_{s/s_0}^1uS(\xi u,s/u)\,\mathrm du.
\]
At orders four and six the respective source remainders
\(F=O(s^m(1+|\log s|)^q)\) have \((m,q)=(5,1),(3,2)\).
Expand \(F\) in its first argument through degree \(m-3\).
Writing \(F_j(s)=\partial_\xi^jF(0,s)/j!\), each Taylor term gives
\[
 \xi^js^{j+2}\int_s^{s_0}\rho^{-j-3}F_j(\rho)\,\mathrm d\rho,
 \qquad 0\le j\le m-3.
\]
Extending the integral to zero fixes the coefficient of
\(\xi^js^{j+2}\) with an error \(O(s^m(1+|\log s|)^q)\).
The tangential Taylor remainder, with its factor
\((\xi u)^{m-2}\), is bounded after integration by
\[
 Cs^m\int_{s/s_0}^1u^{-1}(1+|\log(s/u)|)^q\,\mathrm du
 \le Cs^m(1+|\log s|)^{q+1}.
\]
For \(i\le m-2\), the factor \(u^i\) from differentiating at
\(\xi u\) combines with the Taylor remainder of order \(m-2-i\)
to retain \(u^{m-2}\). For \(i>m-2\), \(u^i\le u^{m-2}\) suffices.
The proof of Proposition~\ref{prop:global-outer-finite-remainders}
controls simultaneous normal derivatives at the moving endpoint.

For each retained source monomial
\(a_{p,\ell}(\xi)s^p(\log s)^\ell\), its tangential Taylor terms
give the finite elementary integrals
\[
 \frac{a_{p,\ell}^{(j)}(0)}{j!}\xi^js^p
 \int_{s/s_0}^1u^{1-p+j}(\log(s/u))^\ell\,\mathrm du.
\]
Only \(j=p-2\) raises the logarithmic degree, from \(\ell\)
to \(\ell+1\), since the resulting weight is \(u^{-1}\).
After subtracting the tangential Taylor polynomial from
\(a_{p,\ell}\), write its remainder as \(a_{\mathrm{res}}\).
The remaining coefficients are the convergent integrals
\[
 \binom{\ell}{k}\int_0^1
 u^{1-p}a_{\mathrm{res}}(\xi u)(-\log u)^{\ell-k}\,\mathrm du,
 \qquad 0\le k\le\ell.
\]
Here \(a_{\mathrm{res}}(\xi u)=O(u^{m-2})\) and \(p\le m-1\).
The omitted integral over \(0<u<s/s_0\), including the factor
\(s^p(\log(s/u))^\ell\) before expanding the logarithm,
is \(O(s^m)\) by \(u=sv\). Together with the Taylor coefficients
of \(s^2H(\xi s)\), these formulas specify all retained coefficients.

At order eight, \(m=1,q=3\) and all retained source powers
satisfy \(p\le0\), so the last coefficient integrals converge
without any tangential subtraction. Their lower deficits are
\(O(s^2(1+|\log s|)^\ell)\). The source remainder itself obeys
\[
 \int_{s/s_0}^1u\,O\!\left((s/u)(1+|\log(s/u)|)^3\right)\,\mathrm du
       =O\!\left(s(1+|\log s|)^3\right).
\]
There is no resonance at these powers.

We verify the source bounds in \eqref{eq:global-outer-hierarchy}.
At order four, differentiating the second-order remainder twice
gives \(O(s^5(1+|\log s|))\).
The source has retained degrees zero through four, with at most one
logarithm. Its six tangential and eight normal derivatives use
the second profile's six tangential and ten normal derivatives.
The \(m=5\) calculation gives the asserted fourth remainder
with three tangential and eight normal derivatives.
The wall coefficient requires only eleven derivatives.

At order six, twice differentiating the fourth-order remainder gives
\(O(s^3(1+|\log s|)^2)\). The constant and linear terms in the
fourth-order profile contain at most one power of \(\log s\), since
neither exponent is resonant in the preceding integral. Their second
derivatives give poles \(s^{-2},s^{-1}\) without logarithmic factors.
The other two source products have no negative powers.
Only spatial degree two can resonate in the \(m=3\) calculation.
Hence degrees zero and one retain at most two logarithms.
Two tangential and six normal derivatives of the sixth remainder
require three tangential and eight normal derivatives of the
fourth profile. The wall coefficient needs only eight derivatives.

At order eight the second derivative of the sixth-order profile
has poles \(s^{-4},s^{-3}\) without logarithmic factors. The constant
and linear terms of this profile contain at most two powers of \(\log s\).
Their second derivatives give \(s^{-2},s^{-1}\) with at most one
power of \(\log s\).
Multiplication by \(\sqrt{\omega_n^{0,-}}\) preserves these restrictions
because its first nonconstant power is \(s^2\). Among the other source
products, \(\Sigma_2^-(\omega_n^{4,-})_{\psi\psi}\) and
\(\Sigma_6^-(\omega_n^{0,-})_{\psi\psi}\) contribute only poles
\(s^{-2},s^{-1}\) without logarithmic factors, while \(\Sigma_4^-(\omega_n^{2,-})_{\psi\psi}\)
has no negative powers. The discarded products obey the differentiated
remainder bounds of order \(s(1+|\log s|)^3\).
With \(m=1\), two tangential and six normal derivatives of the sixth
profile give two tangential and four normal derivatives of the eighth
remainder. Six derivatives suffice for the wall coefficient.
All inviscid factors are obtained from
\[
 \frac{K(\xi s)}{\xi^2}
       =s^2\int_0^1(1-t)K''(t\xi s)\,\mathrm dt.
\]
The largest derivative count is sixteen on \(K''\), so the
entire finite argument uses only the original \(C^{18}\) data.


\begin{thebibliography}{99}

\bibitem{FeiGaoLinTao}
M. Fei, C. Gao, Z. Lin, and T. Tao,
\href{https://doi.org/10.1007/s00220-022-04520-9}{\textit{Prandtl--Batchelor flows on a disk}},
Comm. Math. Phys. 397 (2023), 1103--1161.

\bibitem{Filimonov1967}
V. N. Filimonov,
\href{https://doi.org/10.1007/BF01387047}{\textit{Asymptotic solution of incompressible boundary layer equations
with negative pressure gradient and large injection rates}},
Fluid Dyn. 2 (1967), 29--31.

\bibitem{Filimonov1972}
V. N. Filimonov,
\href{https://doi.org/10.1016/0021-8928(72)90108-6}{\textit{Certain solutions of the equations of laminar boundary layer
with large blowing}},
J. Appl. Math. Mech. 36 (1972), 610--621.

\bibitem{GaoXin}
C. Gao and Z. Xin,
\href{https://doi.org/10.1007/s00220-025-05526-9}{\textit{Prandtl boundary layers in an infinitely long convergent channel}},
Comm. Math. Phys. 407 (2026), Paper No.~26.

\bibitem{GaoZhangZhao}
C. Gao, L. Zhang, and C. Zhao,
\textit{Symmetric stationary boundary layer},
\href{https://arxiv.org/abs/2303.17781}{arXiv:2303.17781} (2023).

\bibitem{GerstenGross1974}
K. Gersten and J. F. Gross,
\textit{The flow over a porous body---a singular perturbation problem
with two parameters},
L'Aerotecnica Missili e Spazio (1974), 238--250.

\bibitem{Oleinik1968}
O. A. Oleinik,
\href{https://doi.org/10.1070/RM1968v023n03ABEH003781}{\textit{Mathematical problems of boundary layer theory}},
Russian Math. Surveys 23 (1968), no.~3, 1--66.

\bibitem{OleinikSamokhin}
O. A. Oleinik and V. N. Samokhin,
\textit{Mathematical models in boundary layer theory},
Applied Mathematics and Mathematical Computation, vol.~15,
Chapman \& Hall/CRC, Boca Raton, FL, 1999.

\bibitem{Schlichting}
H. Schlichting and K. Gersten,
\href{https://doi.org/10.1007/978-3-662-52919-5}{\textit{Boundary-Layer Theory}},
9th ed., Springer, Berlin, Heidelberg, 2017.

\bibitem{WangZhang}
Y. Wang and Z. Zhang,
\href{https://doi.org/10.1016/j.anihpc.2021.02.007}{\textit{Global \(C^\infty\) regularity of the steady Prandtl equation with favorable
pressure gradient}},
Ann. Inst. H. Poincar\'e Anal. Non Lin\'eaire 38 (2021), 1989--2004.

\end{thebibliography}
\end{document}